# Vanishing forces and vortex concentration in the three-dimensional Navier–Stokes equations

A Preprint

**José Luis Díaz Palencia**

Centro de Estudios Matemáticos, Universidad a Distancia de Madrid, Spain

## Abstract

The aim of the present article is to determine when circulation persists as the external force vanishes and when the forced velocities converge to the unforced flow from the same initial datum. For the three-dimensional Navier–Stokes equations on $\mathbb{R}^3$, we consider forces tending to zero in $L^{10/7}$ and bounded in $L^{5/3}$ in space and time. If the unforced flow remains regular, we prove that strong convergence of the velocities in $L^5$ holds if and only if every weak limit of the parabolically rescaled forces has zero spatial curl. Under this curl condition, regularity of the unforced flow through the observation interval is equivalent to an $L^5$ bound along a subsequence of regular forced solutions. For flows from rest that break down at time one, we find shrinking circles on which the circulations of the velocity and of a restarted Stokes flow stay uniformly positive along a subsequence. For a prescribed exterior vortex profile we compute the circulation along material loops. On an inner annulus we reproduce the first two terms of the moving velocity and pressure expansions by global smooth unforced flows with scale-dependent initial data.

## 1 Introduction and main results

Consider the incompressible Navier–Stokes equations

$$\partial_t u + (u \cdot \nabla)u - \nu\Delta u + \nabla p = f, \qquad \operatorname{div} u = 0, \qquad u(0) = u_0 \tag{1.1}$$

on $D = \mathbb{R}^3$ or $\mathbb{T}^3 = \mathbb{R}^3/\mathbb{Z}^3$, with fixed $\nu > 0$. For a flow starting from rest in the whole space, the energy inequality bounds the velocity in $L_t^\infty L_x^2 \cap L_t^2 \dot{H}_x^1$ by the $L_{t,x}^{10/7}$ norm of the force. As this norm tends to zero, the vorticity converges strongly to zero in $L_{t,x}^2$. Circulation, however, measures the velocity along a curve at a prescribed time. The energy bound alone gives no control of this trace on shrinking curves.

To see the difficulty, compress a flow from rest by a factor $\varepsilon$ in space and $\varepsilon^2$ in time. The velocity acquires a factor $\varepsilon^{-1}$ and the force a factor $\varepsilon^{-3}$. Thus the $L^{10/7}$ norm of the force decreases by a factor $\varepsilon^{1/2}$, whereas both the circulation on the corresponding curve and the $L^{5/3}$ norm of the force are unchanged. The force may still contribute to the observed circulation. To assess its contribution one must specify the scale and the time of observation.

We study two consequences of this calculation. For sequences that lose regularity from rest, Theorem 1.4 locates a scale at which the velocity and the linear response to the force both exhibit vorticity. Corollary 4.5 converts this information into a lower bound for circulation on a common family of circles. When the exterior profile is known, Corollary 1.5 gives the circulation on a prescribed circle.

For a fixed, possibly nonzero, initial velocity, Theorem 1.6 characterizes strong approximation to a regular unforced flow. The relevant condition on the force is the vanishing of the spatial curl of every weak limit obtained by parabolic rescaling. This condition distinguishes the compressed examples from sequences that converge strongly in the critical velocity space despite carrying a fixed amount of $L^{5/3}$ force. We begin by determining in which norms a force producing a regular flow can be approximated by forces that lead to breakdown.

## 1.1 Data and force spaces

Fix $T > 0$. We use $H^m = H^m(D)$ with the inhomogeneous norm and set

$$\mathcal{X}_D = \bigcap_{m \geq 0} H^m(D; \mathbb{R}^3) \cap \ker \operatorname{div}, \qquad \mathcal{F}_D = C_c^\infty(D \times (0, \infty); \mathbb{R}^3).$$

Here and below the intersection over $m$ can be taken over the integers. Forces may have a gradient part. We consider the classical solution in $C([0, S]; H^m)$ for every $m$ and every $S$ below its maximal lifetime $T_{\max}$. The pressure gradient is $(I - \mathbb{P})(f - \operatorname{div}(u \otimes u))$, where $\mathbb{P}$ is the Leray projection, acting as the identity on the zero Fourier mode on the torus. This choice excludes spatially constant accelerations generated by an unspecified pressure at infinity. Local well-posedness and continuation in this class follow from classical theory [7, 16, 29]. Define

$$\mathcal{B}_T(u_0) = \{f \in \mathcal{F}_D : T_{\max}(u_0, f) \leq T\}.$$

A force is called regular through $T$ if its solution extends to some $T + \zeta$, $\zeta > 0$. Density refers to the relative norm topology of $\mathcal{F}_D$, with time integrals over $(0, \infty)$. Only the restriction to $(0, T)$ enters the stability estimates. For the energy norm we use

$$\mathcal{E}_T(v) = \sup_{0<t<T} \|v(t)\|_{L^2(D)} + \|\nabla v\|_{L^2(D \times (0,T))}.$$

We isolate the existence input used to construct the approximating sequences.

**Hypothesis 1.1** (Compact breakdown example)**.** At the viscosity under consideration there exists a triple $(u, p, f)$ on $\mathbb{R}^3$ solving (1.1) from rest, with $f \in \mathcal{F}_{\mathbb{R}^3}$, smooth $u, p$ on $[0, 1)$ supported in one fixed spatial compact set, and

$$\sup_{t<1} \|u(t)\|_2 < \infty, \qquad \limsup_{t \uparrow 1} \|u(t)\|_\infty = \infty.$$

This is the input from [25, Theorem 1.1]. Only the construction of examples uses it. No specific geometry is assumed in the classification of force norms. The computations for an individual vortex will require separate local hypotheses.

## 1.2 Density and stability in force space

**Theorem 1.2** (Mixed Lebesgue norms)**.** *Let $1 \leq a, b \leq \infty$, set $\sigma = 2/a + 3/b - 3$ and fix $u_0 \in \mathcal{X}_D$.*

*(i) If $\sigma > 0$, Hypothesis 1.1 implies that $\mathcal{B}_T(u_0)$ is dense in $\mathcal{F}_D$ for $L_t^a L_x^b$. For each regular force $g$ with solution $v$ one can take approximants $f_n$ with $T_{\max}(u_0, f_n) = T$ and $\mathcal{E}_T(u_n - v) \to 0$.*

*(ii) If $\sigma \leq 0$ and either $D = \mathbb{T}^3$ or $b < \infty$, every regular force has a relative $L_t^a L_x^b$ neighborhood of regular forces. Such forces exist for every $u_0$. Hence $\mathcal{B}_T(u_0)$ is not dense.*

*(iii) If $D = \mathbb{R}^3$, $b = \infty$ and $u_0 = 0$, there exists $\eta_{\nu,T} > 0$ such that every $f \in \mathcal{F}_{\mathbb{R}^3}$ with $\|f\|_{L^1(0,T;L^\infty)} < \eta_{\nu,T}$ is regular through $T$. The constant is independent of the spatial support.*

*In particular, under Hypothesis 1.1 the condition $\sigma > 0$ is necessary and sufficient for density from rest on both domains.*

Cao, Chi and Nie [5, Corollary 3.10 and Section 4.2] prove the sufficient condition in (i). We recall their insertion argument in Section 2.3 to keep track of the two force terms. The converse in (ii) follows from a perturbation estimate about an arbitrary regular trajectory. At $b = \infty$ in the whole space the projected heat kernel has a nonintegrable tail. The proof of (iii) instead follows a particle and estimates velocity increments. For $D = \mathbb{R}^3$ and $b = \infty$ we make no assertion about stability at arbitrary nonzero reference flows.

**Theorem 1.3** (Sobolev norms for a fixed datum)**.** *Let $1 \leq q \leq \infty$, $s \in \mathbb{R}$ and $u_0 \in \mathcal{X}_D$. Set $s_q = 2/q - 3/2$. If $s < s_q$, Hypothesis 1.1 implies density of $\mathcal{B}_T(u_0)$ in the relative $L^q_t H^s_x$ topology. If $s \geq s_q$, regular forces form a nonempty relatively open set in that topology, independently of Hypothesis 1.1.*

The values $q = 1, 2, \infty$ give $s_q = 1/2, -1/2, -3/2$, respectively. Theorem 1.3 concerns the inhomogeneous norm, so the frequency zero matters. Lemma 2.2 estimates the approximation error, including the contribution from times after $T$. For the converse, a single estimate for the linear Stokes response suffices at all $q$. The critical cases in both theorems lie on the side of stability in the stated ranges.

### 1.3 A scale selected by the vorticity

We now work on $Q = \mathbb{R}^3 \times (0, 1)$ at viscosity one. A space-time norm with one index refers to $Q$ unless its domain is indicated. Denote the heat kernel by $G_s(x) = (4\pi s)^{-3/2} \exp(-|x|^2/(4s))$ and define the dimensionless average

$$\mathcal{V}_r(v; t, x) = r^2 \operatorname{curl}(G_{r^2} * v(t))(x).$$

We use the same observation point, time and radius for the nonlinear velocity and for a Stokes flow driven by the force.

**Theorem 1.4** (Simultaneous concentration)**.** *Let $u_n$ be classical whole-space solutions from rest with $f_n \in \mathcal{F}_{\mathbb{R}^3}$, smooth on $[0, 1)$ and with $\limsup_{t \uparrow 1} \|u_n(t)\|_\infty = \infty$ for each $n$. Suppose*

$$B = \max(1, \sup_n \|f_n\|_{5/3}) < \infty, \qquad e_n = \|f_n\|_{10/7} \longrightarrow 0.$$

*There exist absolute constants $c, C > 0$ such that, for every sufficiently large $n$, one can choose $0 < a_n < t_n < 1$, $x_n \in \mathbb{R}^3$ and $r_n > 0$ with*

$$1 - a_n \leq C B^8 e_n^4, \qquad r_n \leq C B^4 e_n^2, \qquad t_n - a_n \geq c B^{-15/2} r_n^2. \tag{1.2}$$

*For $z_n(t) = \int_{a_n}^t e^{(t-s)\Delta} \mathbb{P} f_n(s) \, \mathrm{d}s$ one has*

$$\min\{|\mathcal{V}_{r_n}(u_n; t_n, x_n)|, |\mathcal{V}_{r_n}(z_n; t_n, x_n)|\} \geq c B^{-2}.$$

*Along a subsequence the full rescalings on the past half-space*

$$\widetilde{F}_n(y, s) = r_n^3 f_n(x_n + r_n y, t_n + r_n^2 s), \qquad s < 0, \tag{1.3}$$

*with zero extension before time zero, converge weakly in $L^{5/3}$ to a field $\widetilde{F}$ with $\operatorname{curl}_y \widetilde{F} \neq 0$.*

The same $r_n, t_n, x_n$ detect the vorticity of $u_n$ and that of the Stokes response $z_n$. The observation time $t_n$ precedes the singularity. The weak force limit has a rotational part even if the original forces have large gradient components. Corollary 4.2 gives a complementary lower bound on $r_n$. Corollary 4.4 identifies the limiting equation on the observation interval and a nonzero $L^3$ velocity trace at its right endpoint.

Corollary 4.5 gives a geometric consequence without any assumption of axial symmetry. Along a subsequence one can choose an orientation and a compact set of rescaled radii and heights of positive Gaussian measure on which both circulations are uniformly positive. The circles are selected from the sequence. A prescribed family of circles requires additional information about the flow.

## 1.4 Circulation in the compressed family

For $0 < \varepsilon \leq 1$ let $s_\varepsilon(t) = 1 + (t-1)/\varepsilon^2$ and set

$$u_\varepsilon(x,t) = \varepsilon^{-1} u(x/\varepsilon, s_\varepsilon(t)), \qquad f_\varepsilon(x,t) = \varepsilon^{-3} f(x/\varepsilon, s_\varepsilon(t)).$$

Here $(u, p, f)$ is the example in Hypothesis 1.1, extended by zero to negative times. Write $\mathcal{C}_\varepsilon(r, z, t)$ for circulation of $u_\varepsilon$ around the horizontal circle of radius $r$ with center $(0, 0, z)$, oriented by the upward normal. We state the conclusion for a single circle in the exterior profile. Section 5 gives the coefficient explicitly and treats noncircular contours.

**Corollary 1.5** (Circulation at a prescribed radius and time)**.** *Assume Hypotheses 1.1 and 5.1 for the same flow at $\nu = 1$. Fix $R > \sqrt{2X_{\text{ext}}}$ and $0 < \tau_0 < \tau_R$, where $\tau_R$ and $C_R > 0$ are given in Proposition 5.2. Set $\varepsilon_n = 2^{-n}$. Then $f_{\varepsilon_n} \to 0$ in $L^p(Q)$ for $1 \leq p < 5/3$ and $\mathcal{E}_1(u_{\varepsilon_n}) \to 0$. For every fixed $\beta \geq 0$, let*

$$t_n^\circ = 1 - \tau_0 \varepsilon_n^{2+\beta}, \qquad r_n^\circ = R\sqrt{\tau_0}\, \varepsilon_n^{1+\beta/2}.$$

*The circulation satisfies*

$$\mathcal{C}_{\varepsilon_n}(r_n^\circ, 0, t_n^\circ) = C_R \tau_0^{-h}\, 2^{n\beta h}. \tag{1.4}$$

*On any circle of fixed positive radius about the axis at height zero the circulation is eventually zero for every $0 < t < 1$.*

For $\beta = 0$ the measured circulation is a positive constant. For $\beta > 0$ it diverges. The superscript $\circ$ distinguishes these prescribed observations from the ones selected in Theorem 1.4. Section 8 compares the two for the same sequence of forces. Once a circle has been selected, we can also follow it as a material loop. Formula (5.6a) gives the exact amplification over its remaining lifetime.

On an inner annulus, Theorem 6.3 follows a particle and identifies the velocity and pressure through the first correction to the affine flow. Theorem 7.1 realizes these coefficients with one family of smooth unforced solutions for an entire compact interval of radii. The data depend on the scale. Corollaries 7.3 and 7.4 quantify the cost in critical norms and the length of the interval on which the comparison holds.

## 1.5 The limit at a fixed initial velocity

We give a criterion for the forced sequence to approximate an unforced evolution in the critical velocity space. We retain $Q = \mathbb{R}^3 \times (0, 1)$ and $\nu = 1$. The initial velocity may now be nonzero. Assume only that

$$f_n \in \mathcal{F}_{\mathbb{R}^3}, \qquad e_n = \|f_n\|_{L^{10/7}(Q)} \to 0, \qquad B = \max\{1, \sup_n \|f_n\|_{L^{5/3}(Q)}\} < \infty. \tag{1.5}$$

Set $f_n^0 = \mathbf{1}_Q f_n$ on $\mathbb{R}^3 \times \mathbb{R}$. By a *rotational force profile* we mean a weak subsequential limit $F$ in $L^{5/3}(\mathbb{R}^3 \times \mathbb{R})$ of

$$r_n^3 f_n^0(x_n + r_n y, t_n + r_n^2 s), \qquad x_n \in \mathbb{R}^3, \quad t_n \in [0, 1], \quad r_n > 0, \quad r_n \to 0, \tag{1.6}$$

such that $\operatorname{curl}_y F \neq 0$ in distributions. All sequences of centers, times and scales are allowed. The restriction to $Q$ before rescaling removes any dependence on the force after time one. A gradient added to the force leaves the curl condition unchanged provided (1.5) still holds.

Write $Z_n$ for the Stokes response from time zero and set

$$Z_n(t) = \int_0^t e^{(t-s)\Delta} \mathbb{P} f_n(s)\, \mathrm{d}s, \qquad V_n = \sup_{\substack{r>0,\, x\in\mathbb{R}^3 \\ 0<t<1}} |\mathcal{V}_r(Z_n; t, x)|. \tag{1.7}$$

This starting time distinguishes $Z_n$ from the restarted response $z_n$ in Theorem 1.4. For a maximal classical solution $w$ with lifetime $T_w$ define

$$J(w) = \sup_{0<S<\min\{1,T_w\}} \|w\|_{L^5(\mathbb{R}^3\times(0,S))}.$$

Thus $J(w)$ is defined using only times at which the solution exists. If $T_w > 1$, then $J(w) = \|w\|_{L^5(Q)}$. If $T_w \leq 1$, the continuation argument following (4.2a) gives $J(w) = +\infty$.

**Theorem 1.6** (Passage to the unforced evolution)**.** *Suppose* (1.5) *holds. Fix* $u_0 \in \mathcal{X}_{\mathbb{R}^3}$*. Let* $u_n$ *and* $v$ *be the maximal classical solutions from* $u_0$ *with forces* $f_n$ *and zero, respectively.*

*(i)* *The following four statements are equivalent.*

   *(a)* *The sequence has no rotational force profile.*

   *(b)* $V_n \to 0$.

   *(c)* $\|Z_n\|_{L^5(Q)} \to 0$.

   *(d)* $\|Z_n\|_{C([0,1];L^3)} \to 0$.

*(ii)* *Suppose* $v$ *is regular through time one. Then* (a)–(d) *are also equivalent to each of the following assertions.*

   *(e)* $J(u_n) \to J(v)$.

   *(f)* *For all sufficiently large* $n$*,* $u_n$ *is regular through time one, and*

$$\|u_n - v\|_{L^5(Q)} + \|u_n - v\|_{C([0,1];L^3)} \longrightarrow 0. \tag{1.8}$$

*(iii)* *In the absence of a rotational force profile,*

$$T_{\max}(u_0, 0) > 1 \quad \Longleftrightarrow \quad \liminf_{n\to\infty} J(u_n) < \infty. \tag{1.9}$$

*The implication from right to left holds for the same smooth datum and smooth forces under the sole norm assumption* $e_n \to 0$*, without any condition on the profiles.*

Theorem 1.6 is independent of Hypothesis 1.1. It separates two issues in an approximation by vanishing forces. A uniform $L^5$ bound on a subsequence already gives regularity of the unforced solution. To infer breakdown from divergence of $J(u_n)$ one needs additional information. The absence of rotational force profiles suffices, and Proposition 8.1 identifies the profile that prevents this argument for a compressed example from rest. Section 8.3 exhibits smooth solutions for which $J$ tends to zero while the maximum speed tends to infinity.

## 1.6 Relation to previous work

The estimate of Leray [20] controls the energy over the whole domain. The local theory of Caffarelli, Kohn and Nirenberg [4] relates regularity to the behavior of rescaled integrals near a space-time point. For our purposes the critical velocity norm $L^5_{t,x}$ has two useful features. It is invariant under compression and its finiteness allows continuation by the Prodi–Serrin criterion [26, 27]. We give the needed continuation argument for smooth forces in Section 4. The endpoint space $L^\infty_t L^3_x$ is treated in [11]. The exclusion results for backward self-similar solutions in [22, 30] motivate specifying the spatial growth and the time horizon of a rescaled limit.

The forced construction in [25] concerns the alternatives with force in the formulation of Fefferman [12]. The distinction between estimates in the written construction and the statements checked in a formalization is discussed in [2]. We record each profile property explicitly. Lei and Ren [17] give a related forced construction. Restarting a solution with changed initial velocity falls outside a small-force result from rest. Alpöge and Buckmaster [1] have separately announced an unforced construction. The proof of Theorem 1.6 is independent of that manuscript. It characterizes the behavior of approximations to a prescribed datum and does not assume the existence of an unforced singularity.

Cao, Chi and Nie [5, Theorems 3.1 and 4.1, Corollary 4.5] obtain the Sobolev threshold from rest for $q = 1$ on both domains and for $q = 2$ on $\mathbb{R}^3$, including the compact force class. Their construction also provides the approximation at a regular center in Theorem 1.2(i). Our stability estimates deal with the converse for mixed norms and with fixed smooth data throughout the Sobolev scale. The perturbation argument uses the parabolic Morrey spaces of [18, 19]. We give a localized estimate with a time weight to handle reference velocities of arbitrary size.

Profile methods for Navier–Stokes evolutions are developed by Gallagher [13] for critical initial data and by Wu [31] for a problem with time-independent forcing. Here we consider weak limits of translated and rescaled time-dependent forces. The initial velocity is fixed. The equivalence in Theorem 1.6(i) follows from a refined Stokes estimate and a test of the rescaled equation against curls. This also accounts for observations approaching either end of the time interval.

Regularity under assumptions on angular structure and forcing is studied in [8, 15]. Newton, Gibbon and Sreenivasan [23, Section 9.2] distinguish relative smallness of the force curl in a vortex from an unforced terminal time interval. Local linear flows and their disturbances also occur in [9]. We use the theorem of Chemin and Gallagher [6] on slowly varying data to give a finite-energy realization of the first two terms of the moving expansion. Its initial data vary with the observation scale.

**Organization.** Section 2 proves the density assertions. Section 3 proves stability and a criterion for rearrangement-invariant force spaces. Section 4 establishes Theorem 1.4 without using a vortex profile. Section 5 proves Corollary 1.5 and evaluates deformation on the axis. Sections 6 and 7 study the moving frame. Section 8 compares the observation scales and proves Theorem 1.6. Appendix A gives an exact comparison on the axis with infinite energy. The numerical supplement tests the explicit formulas and a regular periodic control.

Throughout, $C$ denotes a positive constant that may change from line to line. Dependence on fixed parameters is indicated where it affects a limit. The Leray projection and all Riesz transforms act only in space. We use $(\operatorname{div} A)_i = \sum_j \partial_j A_{ij}$ and $1/\infty = 0$.

## 2 Compression and approximation of a regular flow

We establish the density assertions of Theorems 1.2 and 1.3. We first compress the example of Hypothesis 1.1 about the prescribed event. A solenoidal correction then makes the regular velocity vanish on the support of the compressed solution. In mixed Lebesgue norms the correction to the force gains one power of the compression parameter. Lemma 2.2 estimates the contribution of both terms at low frequencies.

### 2.1 The terminal rescaling

We begin on $\mathbb{R}^3$ with $T = 1$ and $u_0 = 0$. In Sections 2 and 3, the viscosity $\nu > 0$ is arbitrary unless otherwise stated. Let $(u, p, f)$ be as in Hypothesis 1.1, and let $K$ be a compact set containing the spatial supports of $u, p$. By compact support in positive time, $f = 0$ on $[0, t_0]$ for some $t_0 > 0$. The energy identity forces $u = 0$ there. Then $\nabla p = 0$ and spatial compactness forces $p = 0$. Extension by zero to negative time is smooth for all three fields. We use $s_\varepsilon(t) = 1 + (t - 1)/\varepsilon^2$. The following rescaling is the one in [5, Proposition 3.3 and (20)–(22)].

**Proposition 2.1** (Compression from rest)**.** *For every $0 < \varepsilon \leq 1$ define*

$$
\begin{aligned}
u_\varepsilon(x, t) &= \varepsilon^{-1} u(x/\varepsilon, s_\varepsilon(t)), \\
p_\varepsilon(x, t) &= \varepsilon^{-2} p(x/\varepsilon, s_\varepsilon(t)), \\
f_\varepsilon(x, t) &= \varepsilon^{-3} f(x/\varepsilon, s_\varepsilon(t)).
\end{aligned}
\tag{2.1}
$$

*Then Hypothesis 1.1 holds for each triple at the same viscosity, with the same initial datum and singular time. The spatial supports of $u_\varepsilon, p_\varepsilon$ lie in $\varepsilon K$. For $1 \leq a, b \leq \infty$ and integers $j, m \geq 0$,*

$$
\left\| \partial_t^j \nabla^m f_\varepsilon \right\|_{L_t^a L_x^b} = \varepsilon^{2/a + 3/b - 3 - 2j - m} \left\| \partial_t^j \nabla^m f \right\|_{L_t^a L_x^b}. \tag{2.2}
$$

*The identity holds either for the full forces or for their restrictions to times before one. In particular $f_\varepsilon \to 0$ strongly in $L^p(Q)$ for $1 \leq p < 5/3$, weakly in $L^{5/3}(Q)$, and*

$$
|f_\varepsilon|^{5/3} \, \mathrm{d}x \, \mathrm{d}t \overset{*}{\rightharpoonup} \|f\|_{L^{5/3}(Q)}^{5/3} \, \delta_{(0,1)} \tag{2.3}
$$

*as measures on $\mathbb{R}^3 \times [0, 1]$.*

*Proof.* The chain rule shows that each term of the momentum balance in (1.1) acquires the factor $\varepsilon^{-3}$, including the pressure gradient. The divergence of the velocity acquires $\varepsilon^{-2}$. The rescaled fields vanish up to $1 - \varepsilon^2(1 - t_0) > 0$. For $t < 1$ we have

$$
\|u_\varepsilon(t)\|_2^2 = \varepsilon \, \|u(s_\varepsilon(t))\|_2^2, \qquad \|u_\varepsilon(t)\|_\infty = \varepsilon^{-1} \, \|u(s_\varepsilon(t))\|_\infty.
$$

Since $s_\varepsilon(t) \uparrow 1$ as $t \uparrow 1$, the kinetic energy stays bounded and the supremum norm is unbounded. Uniqueness on every shorter interval and the embedding $H^2 \hookrightarrow L^\infty$ exclude continuation through time one in the stated classical class.

For the force in (2.1), each time derivative contributes $\varepsilon^{-2}$ and each space derivative $\varepsilon^{-1}$. The change $x = \varepsilon y$ in the spatial norm gives $\varepsilon^{3/b}$ and $t = 1 + \varepsilon^2(s - 1)$ in the time norm gives $\varepsilon^{2/a}$. The lower limit in $s$ is $1 - \varepsilon^{-2} \leq 0$, so no part of the positive-time support is lost. This proves (2.2), with essential suprema at infinite exponents. Taking $a = b = p$ gives the factor $\varepsilon^{5/p - 3}$, which tends to zero precisely when $p < 5/3$.

At $p = 5/3$, test the rescaled density against $\psi \in C_c(\mathbb{R}^3 \times [0, 1])$. The factors $\varepsilon^{-5}$ and $\varepsilon^5$ cancel, giving

$$
\int_Q \psi \, |f_\varepsilon|^{5/3} = \int_Q \psi(\varepsilon y, 1 + \varepsilon^2(s - 1)) \, |f(y, s)|^{5/3} \, \mathrm{d}y \, \mathrm{d}s.
$$

Dominated convergence gives (2.3). The forces themselves converge weakly to zero in $L^{5/3}(Q)$, since their norms are bounded and the $L^{5/2}$ norm of any dual test function on the shrinking support tends to zero. $\square$

The pointwise behavior of the force requires one further property at the event. If all derivatives of $f$, including $f$ itself, vanish at $(0,1)$, then each derivative of $f_\varepsilon$ is zero there for every $\varepsilon$. At every other fixed space-time point it is eventually zero by support. The vanishing property holds for the smooth extension of the force in [25, Lemmas 10.2–10.3 and (10.6)]. For every example of Hypothesis 1.1, (2.2) gives

$$\|f_\varepsilon\|_{L^\infty(Q)} = \varepsilon^{-3} \|f\|_{L^\infty(Q)} \longrightarrow \infty. \tag{2.4}$$

The right-hand norm is positive because an unforced compact smooth solution from rest would vanish by the energy identity.

## 2.2 Energy convergence and terminal measures

Write $\omega = \operatorname{curl} u$. An exponent on the norm of a time slice refers to the spatial variable alone. Consider a classical whole-space solution starting from rest. For $0 < t < T_{\max}$, testing the equation by $u$ gives

$$\tfrac{1}{2} \|u(t)\|_2^2 + \nu \int_0^t \|\nabla u(s)\|_2^2 \, \mathrm{d}s = \int_0^t \int_{\mathbb{R}^3} f \cdot u \, \mathrm{d}x \, \mathrm{d}s. \tag{2.5}$$

Incompressibility eliminates the transport and pressure terms. These integrations by parts follow from spatial Sobolev regularity and the prescribed pressure gradient. Fix $0 < S < T_{\max}$. Interpolation and the Sobolev inequality give $\|u(t)\|_{10/3} \leq \|u(t)\|_2^{2/5} \|u(t)\|_6^{3/5}$ and $\|u(t)\|_6 \leq C \|\nabla u(t)\|_2$. Hence

$$\int_0^S \|u(t)\|_{10/3}^{10/3} \, \mathrm{d}t \leq C \sup_{t<S} \|u(t)\|_2^{4/3} \int_0^S \|\nabla u(t)\|_2^2 \, \mathrm{d}t.$$

The right-hand side of (2.5) is therefore bounded in absolute value by $C \|f\|_{L^{10/7}(\mathbb{R}^3 \times (0,S))} \mathcal{E}_S(u)$ uniformly for $t < S$. Taking the supremum for the kinetic term and $t \uparrow S$ for the dissipation yields $\mathcal{E}_S(u)^2 \leq C_\nu \|f\|_{L^{10/7}(\mathbb{R}^3 \times (0,S))} \mathcal{E}_S(u)$. Dividing when $\mathcal{E}_S(u) > 0$ yields a bound independent of $S$ for $S < \min\{1, T_{\max}\}$. If $T_{\max} \geq 1$, passage to the limit $S \uparrow 1$ gives

$$\mathcal{E}_1(u) \leq C_\nu \|f\|_{10/7}. \tag{2.6}$$

For the scaled family, $\nabla u_\varepsilon$ and $\omega_\varepsilon$ have amplitude factor $\varepsilon^{-2}$ and the space-time Jacobian is $\varepsilon^5$. Hence

$$\begin{aligned}
\mathcal{E}_1(u_\varepsilon) &= \varepsilon^{1/2} \mathcal{E}_1(u), & \|\omega_\varepsilon\|_{L^2(Q)} &= \varepsilon^{1/2} \|\omega\|_{L^2(Q)}, \\
\|u_\varepsilon \otimes u_\varepsilon\|_{5/3} &= \varepsilon \|u \otimes u\|_{5/3}, & \|u_\varepsilon\|_{10/3} &= \varepsilon^{1/2} \|u\|_{10/3}.
\end{aligned} \tag{2.7}$$

Thus the physical limit has zero velocity, zero vorticity in $L^2(Q)$ and zero nonlinear stress in $L^{5/3}(Q)$. In the weak formulation against solenoidal tests, no residual stress remains at this normalization.

We next identify the limiting work and dissipation after normalization. Each density carries the factor $\varepsilon^{-4}$, leaving a factor $\varepsilon$ after integration. The change of variables in Proposition 2.1 therefore gives the following weak limits of measures on $\mathbb{R}^3 \times [0,1]$, with the densities integrated over $Q$.

$$\varepsilon^{-1} \nu |\nabla u_\varepsilon|^2 \, \mathrm{d}x \, \mathrm{d}t \overset{*}{\rightharpoonup} \nu \|\nabla u\|_{L^2(Q)}^2 \, \delta_{(0,1)}, \qquad \varepsilon^{-1} f_\varepsilon \cdot u_\varepsilon \, \mathrm{d}x \, \mathrm{d}t \overset{*}{\rightharpoonup} \left( \int_Q f \cdot u \right) \delta_{(0,1)}.$$

By Hölder's inequality and (2.6), both $f \cdot u$ and $|\nabla u|^2$ belong to $L^1(Q)$. Dominated convergence justifies both measure limits. Letting $t \uparrow 1$ in (2.5) shows that the second mass minus the first is $\lim_{t \uparrow 1} \frac{1}{2} \|u(t)\|_2^2$. This statement needs no assumption of strong continuity at the singular time. Measures on the open slab do not see the terminal atom.

### 2.3 Local insertion into a regular flow

We use the construction of Cao, Chi and Nie [5, Proposition 3.3, Lemmas 3.4–3.5 and Section 4.2]. We describe it on both domains since we will need bounds for the derivatives of the cutoff terms.

*Proof of Theorem 1.2*(i). It suffices to approximate $g \in \mathcal{F}_D \setminus \mathcal{B}_T(u_0)$, since every force in $\mathcal{B}_T(u_0)$ is its own approximation. Let $(v, \pi)$ be the corresponding solution, smooth through $T$. Choose a coordinate ball about $x_0$. Translate (2.1) to $(x_0, T)$, using $s = 1 + (t - T)/\varepsilon^2$ and spatial argument $(x - x_0)/\varepsilon$. Denote the resulting fields by $U_\varepsilon, P_\varepsilon, F_\varepsilon$. For small $\varepsilon$ their supports lie inside the ball. On the torus the translated fields are extended by zero off the chart. By spatial compactness of the seed and compact support of its force in positive time, fixed $L, M > 1$ can be chosen so that the supports of $U_\varepsilon, P_\varepsilon$ for $t < T$ and of $F_\varepsilon$ for all $t$ lie in

$$|x - x_0| < L\varepsilon, \qquad -1 < (t - T)/\varepsilon^2 < M.$$

Here we use the compactly supported representative of the inserted pressure.

We cancel the reference velocity on this cylinder by a divergence-free correction. For $y = x - x_0$ the vector potential

$$A(y, t) = -y \times \int_0^1 \alpha v(x_0 + \alpha y, t) \, \mathrm{d}\alpha$$

satisfies $\operatorname{curl} A = v(x_0 + y, t)$. Indeed, setting $v_\alpha = v(x_0 + \alpha y, t)$, incompressibility gives

$$\operatorname{curl}_y(-\alpha y \times v_\alpha) = 2\alpha v_\alpha + \alpha^2 (y \cdot \nabla) v(x_0 + \alpha y, t) = \partial_\alpha(\alpha^2 v_\alpha).$$

Integration in $\alpha$ proves the identity. Let $\theta, \eta$ be smooth cutoffs equal to one on neighborhoods of $\{|y| \leq L\}$ and $[-1, M]$, respectively. Take both cutoffs compactly supported, with $\eta = 0$ on $(-\infty, -2]$. Put

$$w_\varepsilon = -\operatorname{curl}\left[\eta((t - T)/\varepsilon^2)\theta(y/\varepsilon)A(y, t)\right], \tag{2.8}$$

$$H_\varepsilon = (\partial_t - \nu\Delta)w_\varepsilon + \operatorname{div}(v \otimes w_\varepsilon + w_\varepsilon \otimes v + w_\varepsilon \otimes w_\varepsilon). \tag{2.9}$$

Take $\varepsilon$ so small that $T - 2\varepsilon^2 > 0$ and the cutoff support stays inside the coordinate ball and the interval of smooth existence of $v$, including its part after $T$. Both expressions are extended by zero off that region. Thus $\operatorname{div} w_\varepsilon = 0$ and $H_\varepsilon \in \mathcal{F}_D$.

Both cutoffs are identically one near the support of $U_\varepsilon$ for $t < T$. There (2.8) gives $w_\varepsilon = -v$. Consequently

$$(v + w_\varepsilon) \otimes U_\varepsilon = U_\varepsilon \otimes (v + w_\varepsilon) = 0.$$

Adding the momentum equations and using (2.9) shows that the new velocity $v_\varepsilon = v + w_\varepsilon + U_\varepsilon$ solves (1.1) on $[0, T)$ with pressure $\pi + P_\varepsilon$ and force $g + H_\varepsilon + F_\varepsilon$. The pressure gradient is the prescribed one by projection of this equation. The solution agrees with $v$ until $T - 2\varepsilon^2$. Since $v_\varepsilon = U_\varepsilon$ wherever $U_\varepsilon \neq 0$, its supremum norm is unbounded as $t \uparrow T$. Uniqueness up to each time less than $T$ gives $T_{\max} = T$ for the new force.

To estimate the correction, set $z = y/\varepsilon$ and $\tau = (t - T)/\varepsilon^2$. The formula

$$\varepsilon^{-1} A(\varepsilon z, T + \varepsilon^2 \tau) = -z \times \int_0^1 \alpha v(x_0 + \alpha\varepsilon z, T + \varepsilon^2 \tau) \, \mathrm{d}\alpha$$

gives uniform bounds for every fixed derivative in $(z, \tau)$ on the cutoff support. The spatial curl in (2.8) cancels the prefactor $\varepsilon$ in $A$, so $w_\varepsilon$ satisfies the same bounds. In (2.9) the time derivative and the Laplacian contribute $\varepsilon^{-2}$ and the divergence contributes $\varepsilon^{-1}$. Thus $\varepsilon^2 H_\varepsilon$ and all its scaled derivatives are uniformly bounded. Its support has spatial volume $O(\varepsilon^3)$ and time length $O(\varepsilon^2)$. With $\sigma = 2/a + 3/b - 3$,

$$\|F_\varepsilon\|_{L_t^a L_x^b} = \varepsilon^\sigma \|f\|_{L_t^a L_x^b}, \qquad \|H_\varepsilon\|_{L_t^a L_x^b} \le C\varepsilon^{\sigma+1}. \tag{2.10}$$

The $L_t^\infty L_x^2$ norm of $w_\varepsilon$ is $O(\varepsilon^{3/2})$ by its spatial support. For the space-time $L^2$ norm of the gradient, the square root of the time length compensates for the factor $\varepsilon^{-1}$ from differentiation. By (2.7),

$$\mathcal{E}_T(v_\varepsilon - v) \le \mathcal{E}_T(w_\varepsilon) + \mathcal{E}_T(U_\varepsilon) \le C\varepsilon^{3/2} + \varepsilon^{1/2}\mathcal{E}_1(u).$$

Together with (2.10) this proves the claim for $\sigma > 0$. $\square$

## 2.4 Approximation in Sobolev norms

The force norm also includes times after $T$. For $q = \infty$ a nonzero spatial integral at any such time prevents convergence of the rescaled force to zero in $L_t^\infty H_x^s$. Indeed, the change of spatial variables in (2.1) preserves the spatial integral at corresponding times. On the torus this integral is the zero Fourier coefficient. On $\mathbb{R}^3$ the Fourier transform stays bounded away from zero on $|\xi| \le 1$ for small $\varepsilon$ at the corresponding times, by continuity at the origin. Smoothness makes these lower bounds valid on an interval of positive length for each $\varepsilon$, however short the interval becomes. We therefore choose one mean-zero extension for all $q$.

Since the velocity of Hypothesis 1.1 is compactly supported and divergence free,

$$\int_{\mathbb{R}^3} u_i(x,t)\,\mathrm{d}x = \int_{\mathbb{R}^3} \operatorname{div}(x_i u(x,t))\,\mathrm{d}x = 0 \qquad (0 \le t < 1).$$

Integrating (1.1) in space, using the common spatial support and the compactness of the pressure, gives $\int_{\mathbb{R}^3} f(x,t)\,\mathrm{d}x = 0$ before time one. Fix $\phi \in C_c^\infty(\mathbb{R}^3)$ of integral one supported in $\{|x| < L\}$, with $L$ as in Section 2.3, and set

$$f^\circ(x,t) = f(x,t) - \phi(x) \int_{\mathbb{R}^3} f(y,t)\,\mathrm{d}y.$$

This force is smooth, compactly supported and equal to $f$ for $t < 1$. Denote its translate and compression from Section 2.3 by $F_\varepsilon^\circ$. The inserted solution is unchanged on $[0, T)$. The other perturbation $H_\varepsilon$ also has zero spatial integral for every time. Indeed $w_\varepsilon$ is a curl of compact support in the chart, so its integral and the integral of its time derivative vanish. The remaining terms of (2.9) are spatial divergences.

**Lemma 2.2** (Sobolev size of the two force terms)**.** *For $s \in \mathbb{R}$ and $0 < \varepsilon < 1$, put*

$$\rho_s(\varepsilon) = \begin{cases} \varepsilon^{-s-3/2}, & s > -5/2, \\ \varepsilon\sqrt{\log(e/\varepsilon)}, & s = -5/2, \\ \varepsilon, & s < -5/2. \end{cases}$$

*On either domain, for $1 \le q \le \infty$ and all sufficiently small $\varepsilon$,*

$$\|F_\varepsilon^\circ\|_{L_t^q H_x^s} + \varepsilon^{-1} \|H_\varepsilon\|_{L_t^q H_x^s} \le C\varepsilon^{2/q}\rho_s(\varepsilon).$$

*If $s > -5/2$, the norm of $F_\varepsilon^\circ + H_\varepsilon$ is bounded below by $c\varepsilon^{2/q}\rho_s(\varepsilon)$ with $c > 0$ independent of $\varepsilon$. The same lower bound holds for $s \le -5/2$ if the matrix*

$$M_{ij}(t) = \int_{\mathbb{R}^3} x_j f_i^\circ(x,t)\,\mathrm{d}x$$

*is nonzero at some $0 < t < 1$.*

*Proof.* To treat the two perturbations on both domains, write each of them as

$$h_\varepsilon(x,t) = \varepsilon^{-m} Q_\varepsilon\big((x-x_0)/\varepsilon, (t-T)/\varepsilon^2\big)$$

with $m = 3$ for $F_\varepsilon^\circ$ and $m = 2$ for $H_\varepsilon$. The scaled profiles have uniformly bounded spatial derivatives of each fixed order and support in a fixed compact cylinder. The Fourier transform of $h_\varepsilon$ in space is, up to normalization, $\varepsilon^{3-m} e^{-ix_0\cdot\xi}$ times the transform of $Q_\varepsilon$ at $\varepsilon\xi$. This also holds for the Fourier coefficients on the torus because the physical support lies inside the chart. The zero mean allows subtraction of 1 from the exponential in the integral defining the profile transform. Using $|e^{-iz} - 1| \le |z|$ at low frequencies and integration by parts at high frequencies gives, for every integer $N > 0$,

$$|\widehat{h}_\varepsilon(\xi,t)| \le C_N \varepsilon^{3-m} \min\{\varepsilon|\xi|, 1\}(1+\varepsilon|\xi|)^{-N}, \qquad \xi \in \mathbb{R}^3 \text{ or } 2\pi\mathbb{Z}^3. \tag{2.11}$$

Let $2^J \le \varepsilon^{-1} < 2^{J+1}$ and choose $2N > 3 + 2s$. For $j \ge 0$ the shell $2^j \le |\xi| < 2^{j+1}$ has volume or lattice count at most $C2^{3j}$. Summing the contributions of these shells and the frequencies below one yields

$$\varepsilon^{-2(3-m)} \|h_\varepsilon(t)\|_{H^s}^2 \le C \left[ \varepsilon^2 \left( 1 + \sum_{j=0}^{J} 2^{(5+2s)j} \right) + \varepsilon^{-2N} \sum_{j>J} 2^{(3+2s-2N)j} \right].$$

The high-frequency sum including its prefactor is bounded by $C\varepsilon^{-2N} 2^{(3+2s-2N)J} \le C_s \varepsilon^{-3-2s}$, since $2^J \asymp \varepsilon^{-1}$. The first sum is controlled by its final term for $5 + 2s > 0$, has $J + 1$ equal terms for $5 + 2s = 0$, and stays bounded for $5 + 2s < 0$. These bounds give $C\rho_s(\varepsilon)^2$ for the entire bracket. Taking square roots and using the $O(\varepsilon^2)$ time support proves the upper bound, including $q = \infty$.

For the lower bound we use that $f^\circ$ is nonzero at some time before one by (2.4). Fourier injectivity and continuity give a bounded open cube $E$ whose closure avoids the origin and an interval $I \subset (0,1)$ of positive length such that $|\widehat{f^\circ}(\zeta, s')| \ge c_0 > 0$ on $E \times I$. The set of $\xi$ with $\varepsilon\xi \in E$ has volume at least $c\varepsilon^{-3}$. On the torus the same lower bound holds for its lattice count, since $E$ contains a product of three intervals, each of which contains at least $c/\varepsilon$ points of $2\pi\varepsilon\mathbb{Z}$ for small $\varepsilon$. Throughout this set $(1+|\xi|^2)^s \ge c_s \varepsilon^{-2s}$. Hence, for $1 + (t-T)/\varepsilon^2 \in I$,

$$\|F_\varepsilon^\circ(t)\|_{H^s}^2 \ge c\varepsilon^{-3-2s}.$$

The time interval has length $\varepsilon^2|I|$. If $s > -5/2$, the resulting lower bound for $F_\varepsilon^\circ$ exceeds the upper bound for $H_\varepsilon$ by a factor at least $c/\varepsilon$. The reverse triangle inequality proves the claim for this range of $s$.

When $s \le -5/2$, the preceding estimate misses the contribution of the low frequencies. Suppose $M(t_*) \ne 0$ for some $t_* \in (0,1)$. There is a unit vector $e$ with $M(t_*)e \ne 0$. By continuity, $|M(t)\omega|$ is bounded below for $t$ in a neighborhood $I_*$ of $t_*$ and $\omega$ in a spherical cap about $e$. The zero mean and a uniform bound for the second absolute moment give

$$\widehat{f^\circ}(\zeta,t) = -iM(t)\zeta + O(|\zeta|^2)$$

in the Fourier convention with phase $-ix\cdot\zeta$ and no prefactor. Hence $|\widehat{f^\circ}(\zeta,t)| \ge c|\zeta|$ for directions in that cap and $0 < |\zeta| < \eta$, with $\eta > 0$ uniform on $I_*$.

Choose a cube with closure in the corresponding cone and in $1 < |\xi| < 2$. Its dilates by $2^j$ are disjoint and have volume or lattice count at least $c2^{3j}$ for $j \ge j_0$ with $j_0$ fixed. For $1 + (t-T)/\varepsilon^2 \in I_*$ we obtain

$$\|F_\varepsilon^\circ(t)\|_{H^s}^2 \ge c\varepsilon^2 \sum_{\substack{j \ge j_0 \\ 2^{j+1}\varepsilon < \eta}} 2^{(5+2s)j}.$$

At $s = -5/2$ the number of terms is comparable to $\log(e/\varepsilon)$. For $s < -5/2$ the first term suffices. Taking the time norm and subtracting the bound for $H_\varepsilon$ proves the assertion. $\square$

The moment condition concerns the representative of the force. Given a smooth compactly supported $\psi$ of integral one and $\chi \in C_c^\infty(0,1)$, replace $(p, f)$ by $(p + \chi\psi, f + \chi\nabla\psi)$. This preserves the velocity, the spatial mean of the force and the assumptions of Hypothesis 1.1. Integration by parts changes $M$ to $M - \chi I$. We can therefore arrange a nonzero moment without changing the flow. Section S8 of the supplement illustrates the three rates using an explicit Fourier profile.

*Proof of Theorem 1.3 for* $s < s_q$. At a regular force $g$, take $g + F_\varepsilon^\circ + H_\varepsilon$ as above. If $s > -5/2$, Lemma 2.2 gives the rate $\varepsilon^{s_q - s}$. At $s \leq -5/2$ the factor $\varepsilon^{1+2/q}$ absorbs the possible square root of a logarithm. Thus in each case the perturbation tends to zero, and the solution for the perturbed force breaks down at $T$ by the construction in Section 2.3. The remaining forces already belong to $\mathcal{B}_T(u_0)$. $\square$

Lemma 2.2 concerns this particular family of approximations. The converse requires estimates for arbitrary perturbations of a regular force.

## 3 Stability in force space

Lemma 3.3 gives a sufficient condition for regularity near a given smooth flow in terms of the Stokes response to the perturbation. In Sections 3.3 and 3.4 we bound this response in the topologies of Theorems 1.2 and 1.3, including the critical indices. For $b = \infty$ in the whole space we estimate velocity increments along particles in Theorem 3.4. We conclude with a necessary concentration bound and a criterion for rearrangement-invariant spaces.

### 3.1 Continuation and a regular center

We recall why a classical solution on $[0, S)$, $S \leq T$, extends past $S$ whenever $\sup_{t<S} \|u(t)\|_\infty < \infty$. Fix an integer $m \geq 3$. The product estimate

$$\|u \otimes u\|_{H^m} \leq C_m \|u\|_\infty \|u\|_{H^m}$$

follows from the Leibniz rule and Gagliardo–Nirenberg interpolation. For a total of $k$ derivatives, $1 \leq k \leq m$, the factors with $j$ and $k - j$ derivatives use exponents $2k/j$ and $2k/(k - j)$. Indeed $\left\|\nabla^j u\right\|_{2k/j} \leq C_k \|u\|_\infty^{1-j/k} \|u\|_{H^k}^{j/k}$ for $0 \leq j \leq k$, with exponent $\infty$ at $j = 0$. Testing the projected equation in $H^m$, moving the tensor divergence to the test function and applying Young's inequality yield

$$\frac{\mathrm{d}}{\mathrm{d}t} \|u\|_{H^m}^2 + \nu \|\nabla u\|_{H^m}^2 \leq C_{m,\nu}(1 + \|u\|_\infty^2) \|u\|_{H^m}^2 + \|f\|_{H^m}^2 .$$

Thus $\|u\|_{H^m}$ stays bounded by Gronwall. Local Sobolev theory gives a lifespan bounded from below in terms of a fixed such bound, $\nu$ and the smooth force on $[0, S + 1]$. Higher regularity persists on the resulting interval. Restarting at times approaching $S$ proves continuation. See also [29, Section 5].

We now construct a regular force for each $u_0 \in \mathcal{X}_D$. Choose $\tau > 0$ so that $3\tau < T$ and the unforced solution $(V, P)$ from $u_0$ is smooth through $3\tau$. Fix a smooth cutoff $\chi$ equal to one up to $\tau$ and to zero after $2\tau$. The pair $(v, \pi) = (\chi V, \chi P)$, extended by zero, solves (1.1) with force

$$g = \chi' V + (\chi^2 - \chi)(V \cdot \nabla)V.$$

On the torus this already gives an admissible force. On $\mathbb{R}^3$ we have $g \in C_c^\infty((0, \infty); H^m)$ for every $m$, but the spatial support may be unbounded. Fix $m \geq 3$ and approximate $g$ in $L_t^2 H_x^m$ by $g_j \in C_c^\infty(\mathbb{R}^3 \times (\tau/2, 5\tau/2))$, for example by multiplying by expanding spatial cutoffs. The convergence follows from the product rule and dominated convergence. For solutions $v_j$ with force $g_j$ and the same datum, set $d_j = v_j - v$. On their common lifespan, as long as $\|d_j\|_{H^m} \leq 1$, we have

$$\frac{\mathrm{d}}{\mathrm{d}t} \|d_j\|_{H^m}^2 + \nu \|\nabla d_j\|_{H^m}^2 \leq C_{v,m,\nu} \|d_j\|_{H^m}^2 + \|g_j - g\|_{H^m}^2 .$$

Indeed, after moving the divergence to the test function, the three tensor products containing $d_j$ have combined $H^m$ norm bounded by $C_m(2\|v\|_{H^m} + \|d_j\|_{H^m})\|d_j\|_{H^m}$, since $H^m$ is an algebra. Since $d_j(0) = 0$, Gronwall gives

$$\|d_j(t)\|_{H^m}^2 \leq e^{C_{v,m,\nu}(T+1)} \|g_j - g\|_{L_t^2 H_x^m}^2$$

up to $T + 1$ or the first time the norm reaches one, within the common lifespan. For large $j$ the right-hand side is below $1/4$. The norm cannot reach one, and Sobolev embedding and continuation exclude any earlier endpoint. Thus every sufficiently large $j$ gives a regular $g_j \in \mathcal{F}_D$, irrespective of the topology subsequently used on the force space.

## 3.2 The local norm and the projected heat kernel

For a Euclidean space-time point $z = (x, t)$ put $d(z) = \max(|x|, \sqrt{|t|})$ and let $B_r(z)$ be its parabolic ball. In the estimates below we extend fields by zero outside their time intervals and lift periodic fields to $\mathbb{R}^3$. Define

$$\begin{aligned}
\mathcal{M}(g) &= \sup_{z \in \mathbb{R}^4,\, r > 0} r^{-2} \int_{B_r(z)} |g|, & X(v) &= \sup_{z \in \mathbb{R}^4,\, r > 0} r^{-1} \|v\|_{L^{5/2}(B_r(z))} , \\
\mathcal{M}_1(g) &= \sup_{z \in \mathbb{R}^4,\, 0 < r \leq 1} r^{-2} \int_{B_r(z)} |g|, & X_1(v) &= \sup_{z \in \mathbb{R}^4,\, 0 < r \leq 1} r^{-1} \|v\|_{L^{5/2}(B_r(z))} .
\end{aligned} \tag{3.1}$$

The centers are unrestricted. For periodic fields we use the local norms, which involve only balls of radius at most one. Since $|B_r| = c_5 r^5$ with $c_5 = 8\pi/3$, the unrestricted norms $\mathcal{M}$ and $X$ are invariant under the force and velocity scalings in (2.1), respectively. The local versions have the same scaling with a corresponding change of the upper radius. The space defined by $X$ on positive times is the parabolic Morrey space of [18, Proposition 4] with $p = 5/2$. That proposition gives the bilinear estimate in the full space. See also [19] for mixed norms. Here we need estimates on a finite slab, including a bound for the absolute mass of a general body force. We include the endpoint argument because the local force norm uses only $L^1$ integrals.

**Lemma 3.1** (Potential estimates)**.** *For fields on $\mathbb{R}^3 \times \mathbb{R}$ put $I_\alpha g(z) = \int d(z - \zeta)^{\alpha - 5} |g(\zeta)| \,\mathrm{d}\zeta$. Then*

$$X(I_2 g) \leq C\mathcal{M}(g), \qquad X(I_1(|v|^2)) \leq CX(v)^2.$$

*Proof.* Suppose $\int_{B_r(z)} |G| \leq Dr^{5-\beta}$ for all centers and radii, with $0 < \alpha < \beta < 5$. Denote by $M_*G(z)$ the supremum of the averages of $|G|$ over $B_r(z)$, $r > 0$. Decomposition into annuli inside and outside distance $a$ gives

$$I_\alpha G \leq C\bigl(a^\alpha M_*G + Da^{\alpha - \beta}\bigr),$$

with a constant independent of $a > 0$. Choosing $a^\beta = D/(M_*G)$ wherever $0 < M_*G < \infty$ and $D > 0$ gives

$$I_\alpha G \leq CD^{\alpha/\beta}(M_*G)^{1 - \alpha/\beta}.$$

The estimate also holds if $G = 0$ almost everywhere or if $M_*G(z) = \infty$. The two annular sums above are geometric with ratios $2^{-\alpha}$ and $2^{\alpha - \beta}$. We use the usual weak $(1, 1)$ and strong $(p, p)$ estimates for the maximal operator on these doubling balls [28].

Fix $B_R$ and split $G$ on $B_{2R}$ and its complement. The far contribution is bounded on $B_R$ by $CDR^{\alpha-\beta}$. For $G = g$, use $\beta = 3$, $\alpha = 2$, $D = \mathcal{M}(g)$. The weak $(1, 1)$ estimate applied to the restricted function gives

$$\|I_2(g\mathbf{1}_{B_{2R}})\|_{L^{3,\infty}} \leq CD^{2/3} \|g\,\mathbf{1}_{B_{2R}}\|_1^{1/3} \leq CDR^{2/3}.$$

Restriction from weak $L^3$ to $L^{5/2}(B_R)$ gives the factor $C|B_R|^{2/5-1/3} = C'R^{1/3}$. The far term has norm at most $CDR^{-1}|B_R|^{2/5} \leq C'DR$ on the same ball.

For $G = |v|^2$, Hölder gives $\int_{B_R} |G| \leq CR \|v\|_{L^{5/2}(B_R)}^2 \leq CX(v)^2R^3$. Take $\beta = 2$, $\alpha = 1$ and $D = CX(v)^2$. Now the strong $(5/4, 5/4)$ maximal estimate gives

$$\|I_1(G\mathbf{1}_{B_{2R}})\|_{5/2} \leq CD^{1/2} \|G\,\mathbf{1}_{B_{2R}}\|_{5/4}^{1/2} \leq CX(v)^2R.$$

The far contribution is bounded pointwise by $CD/R$. Division of the local norm estimates by $R$ and passage to the supremum prove the lemma. $\square$

We apply these estimates to the kernel $K_t$ of $e^{\nu t\Delta}\mathbb{P}$. Recall that $G_\sigma$ denotes the heat kernel. On $\mathbb{R}^3$ the Fourier multipliers give

$$(K_t)_{ij} = \delta_{ij}G_{\nu t} + \partial_i\partial_j \int_{\nu t}^{\infty} G_\sigma \,\mathrm{d}\sigma.$$

Gaussian derivative estimates yield, for $t > 0$ and $0 \leq j \leq 2$,

$$|\nabla^j K_t(x)| \leq C_{\nu,j}(\sqrt{t} + |x|)^{-3-j}. \tag{3.2}$$

Indeed, the spatial derivatives under the integral are bounded by $C_j\sigma^{-(5+j)/2}e^{-|x|^2/(8\sigma)}$. For $|x| \leq \sqrt{t}$ integrate the power alone. For $|x| > \sqrt{t}$ use $a = |x|^2/\sigma$ to obtain the bound

$$C_j|x|^{-3-j} \int_0^\infty a^{(1+j)/2}e^{-a/8} \,\mathrm{d}a.$$

The free heat kernel term satisfies the same estimate by scaling. On the unit torus the same bound holds for $0 < t \leq T$, with a constant depending also on $T$ and $|x|$ replaced by distance to the lattice. Indeed, use the periodic heat kernel, subtracting its constant mode inside the integral. The differentiated part for $\sigma \geq 1$ is bounded by the exponentially convergent Fourier series. For $\sigma < 1$, in the centered cell the noncentral Gaussian images have distance at least $1/2$ and their differentiated sum is integrable down to $\sigma = 0$. The constant velocity mode is retained in the first term. In particular $\|\nabla K_t\|_{L^1(D)} \leq C_{\nu,T}t^{-1/2}$.

For $\lambda \geq 0$ write

$$L_\lambda h(t) = \int_0^t e^{-\lambda(t-s)}K_{t-s} * h(s) \,\mathrm{d}s, \qquad \mathcal{D}_\lambda(A)(t) = \int_0^t e^{-\lambda(t-s)}\nabla K_{t-s} * A(s) \,\mathrm{d}s,$$

where $(\nabla K_t * A)_i = \sum_{j,k} \partial_k(K_t)_{ij} * A_{jk}$. The convolutions denoted by $*$ act only in space. Unless specified, the time interval is $(0, T)$.

**Lemma 3.2** (Local bounds for the Duhamel term)**.** *Uniformly in $\lambda \geq 0$,*

$$X_1(\mathcal{D}_\lambda(a\,w \otimes w)) \leq C_{\nu,T} \|a\|_\infty X_1(w)^2$$

*for every bounded scalar $a$. For $\lambda > 0$ and any bounded vector field $v$,*

$$X_1(\mathcal{D}_\lambda(v \otimes w)) + X_1(\mathcal{D}_\lambda(w \otimes v)) \leq C_{\nu,T}\lambda^{-1/2} \|v\|_\infty X_1(w).$$

*The second inequality holds also with $X_1$ replaced throughout by the supremum norm of the corresponding fields.*

*Proof.* For all $r > 0$ one has

$$\int_{B_r(z)} |w|^2 \leq C_T r^3 X_1(w)^2. \tag{3.3}$$

For $r \leq 1$ this follows by Hölder as in the proof of Lemma 3.1. For $r > 1$ the part of the ball inside the time slab is covered by at most $C_T r^3$ unit parabolic balls.

By homogeneity it suffices to take $\|a\|_\infty \leq 1$. On the torus, for each output point take the source representative for which the spatial displacement lies in the centered cell. The bound (3.2) then uses the Euclidean displacement. After taking absolute values we can enlarge the resulting integration region in the lift. The following estimates apply on both domains.

Fix an output ball $B_r(z_0)$, $r \leq 1$. For displacements of parabolic length at most one all source points belong to $B_2(z_0)$. A finite covering by unit balls gives $X(\mathbf{1}_{B_2(z_0)} w) \leq C X_1(w)$, since the total $L^{5/2}$ norm on $B_2(z_0)$ controls the radii greater than one. The near integral is bounded by $C_{\nu,T} I_1(\mathbf{1}_{B_2(z_0)} |w|^2)$, hence by Lemma 3.1 its $L^{5/2}(B_r(z_0))$ norm is at most $C_{\nu,T} r X_1(w)^2$. For the remaining displacements, (3.3) gives a pointwise upper bound

$$C_{\nu,T} \sum_{j \geq 0} 2^{-4j} (2^{j+1})^3 X_1(w)^2 \leq C'_{\nu,T} X_1(w)^2.$$

A bounded function has local $X_1$ norm controlled by its supremum, proving the first assertion.

For the mixed products, extend the fields by zero in time and restrict the output to the slab. We use Minkowski's inequality and translation invariance of $X_1$ on the extended fields. The space-time $L^1$ norm of the differentiated kernel, restricted to $0 < t < T$ and multiplied by the time weight, is bounded by $C_{\nu,T} \int_0^\infty e^{-\lambda t} t^{-1/2} \, \mathrm{d}t = C_{\nu,T} \sqrt{\pi/\lambda}$. Multiplication by $v$ costs at most $\|v\|_\infty$. $\square$

**Lemma 3.3** (Perturbation of a regular solution)**.** *Let $g$ generate a regular solution $v$ through $T$ from the fixed datum $u_0$. There are $\lambda > 0$ and $\eta > 0$ depending only on $\nu, T, D$ and $\|v\|_{L^\infty(D \times (0,T))}$ such that $g + h$ is regular through $T$ whenever $h \in \mathcal{F}_D$ and $X_1(L_\lambda h) < \eta$ on $(0, T)$.*

*Proof.* The exponential weight allows us to absorb the terms linear in the velocity difference even when $\|v\|_\infty$ is large. Let $u$ denote the perturbed solution. For $0 < S < \min\{T, T_{\max}(u_0, g + h)\}$ put $W = e^{-\lambda t}(u - v)$ on $(0, S)$. Since the initial velocities coincide, $W(0) = 0$. Subtracting the two mild equations and using $u - v = e^{\lambda t} W$ gives, on $0 < t < S$,

$$W = L_\lambda(e^{-\lambda \cdot} h) - \mathcal{D}_\lambda \big( v \otimes W + W \otimes v + e^{\lambda \cdot} W \otimes W \big).$$

Choose $\lambda$ once so that $C_{\nu,T} \lambda^{-1/2} \|v\|_\infty \leq 1/4$ in both mixed estimates of Lemma 3.2. The hypothesis controls $Z = L_\lambda h$, whereas the difference equation contains the response to the weighted force. To relate them, observe that $Z$ is solenoidal. The field $Z_* = e^{-\lambda t} Z$ solves

$$(\partial_t - \nu \Delta + \lambda) Z_* = e^{-\lambda t} \mathbb{P} h - \lambda Z_*, \qquad Z_*(0) = 0.$$

Duhamel's formula therefore gives

$$L_\lambda(e^{-\lambda \cdot} h)(t) = e^{-\lambda t} Z(t) + \lambda \int_0^t e^{-\lambda(t-s)} e^{\nu(t-s)\Delta} e^{-\lambda s} Z(s) \, \mathrm{d}s.$$

The heat kernel has spatial integral one and $\int_0^\infty \lambda e^{-\lambda s} \, \mathrm{d}s = 1$. Minkowski's inequality therefore bounds the $X_1$ norm of the left-hand side by $2X_1(Z)$, also when the output is restricted to $(0, S)$.

Set $A = X_1(Z)$ on $(0,T)$ and $Y_S = X_1(\mathbf{1}_{(0,S)}W)$. By causality all source terms may be restricted to $(0,S)$. Applying Lemma 3.2 with $a = e^{\lambda t}$ gives

$$Y_S \le 2A + \tfrac{1}{4}Y_S + C_* Y_S^2, \qquad C_* = C_{\nu,T} e^{\lambda T}.$$

The function $S \mapsto Y_S$ is continuous and vanishes at zero. Indeed, on any compact interval of existence let $M$ bound $|W|$. For a time strip $I$ in that interval and $r \le 1$,

$$r^{-1} \left\| \mathbf{1}_I W \right\|_{L^{5/2}(B_r(z))} \le CMr^{-1}(r^3|I|)^{2/5} \le CM|I|^{2/5}.$$

Taking $I$ between two truncation times and using the triangle inequality gives the claim.

Fix $\eta > 0$ so that $16C_*\eta < 1$. If $A < \eta$, a first value $Y_S = 4\eta$ would imply $4\eta \le 3\eta + 16C_*\eta^2 < 4\eta$. Thus $Y_S < 4\eta$. Since $C_*Y_S < 1/4$, absorption gives $Y_S \le 4A$ uniformly in $S$.

To apply the continuation criterion we still need a uniform bound for $M_S = \|W\|_{L^\infty(D\times(0,S))}$. For any $a > 0$, integrate the quadratic term over displacements of parabolic length at most $a$ using (3.2). Since the ball volume is $c_5 r^5$, the integral of $d^{-4}$ over this region is $5c_5 a$. For displacements of length greater than $a$ use (3.3) on concentric annuli as in Lemma 3.2. Together these give

$$\left\| \mathcal{D}_\lambda(e^{\lambda\cdot} W \otimes W) \right\|_{L^\infty(D\times(0,S))} \le C_{\nu,T} e^{\lambda T} \left( aM_S^2 + \frac{Y_S^2}{a} \right).$$

If $M_S > 0$, then $Y_S > 0$ and we choose $a = Y_S/M_S$. The resulting bound $2C_{\nu,T}e^{\lambda T}Y_S M_S$ is also valid when $M_S = 0$. The difference equation now yields

$$M_S \le C_h + \tfrac{1}{4}M_S + C_{\nu,T} e^{\lambda T} Y_S M_S.$$

Here $C_h$ is a bound for the linear term in the supremum norm. By $\|K_t\|_2 \le C_{\nu,T} t^{-3/4}$, we may take

$$C_h = C_{\nu,T} \|h\|_{L^\infty(0,T;L^2)} \int_0^T t^{-3/4}\, \mathrm{d}t.$$

Only its finiteness for the individual force, uniformly in $S$, is needed. Requiring also $4C_{\nu,T}e^{\lambda T}\eta \le 1/4$ allows us to absorb the last term and gives $M_S \le 2C_h$. The inequality $\|u\|_\infty \le \|v\|_\infty + 2e^{\lambda T}C_h$ on each such interval and the continuation test preclude $T_{\max}(u_0, g+h) \le T$. $\square$

### 3.3 Stability in mixed Lebesgue norms

*Proof of Theorem 1.2*(ii). Let $g$ be regular through $T$ and take $h \in \mathcal{F}_D$. For $2/a + 3/b \le 3$ mixed Hölder on a ball of radius $r \le 1$ gives

$$r^{-2} \int_{B_r} |h| \le Cr^{3-2/a-3/b} \|h\|_{L^a(0,T;L^b(D))}.$$

The periodic lift on such a ball involves only finitely many copies. Thus $\mathcal{M}_1(h)$ is bounded by the mixed norm. For outputs in $B_r(z_0)$, $r \le 1$, sources at parabolic distance at most one belong to $B_2(z_0)$. A finite covering by unit balls gives $\mathcal{M}(\mathbf{1}_{B_2(z_0)}h) \le C\mathcal{M}_1(h)$, including radii larger than one. By (3.2), this portion of $L_\lambda h$ is bounded pointwise by $C_{\nu,T} I_2(\mathbf{1}_{B_2(z_0)}h)$. Lemma 3.1 bounds its $L^{5/2}(B_r(z_0))$ norm by $C_{\nu,T} r\mathcal{M}_1(h)$.

At parabolic distances greater than one on $\mathbb{R}^3$, (3.2) bounds the kernel by $C_\nu(1+|x|)^{-3}$. This majorant belongs to $L^{b'}$ for all $1 \le b < \infty$, including $b' = \infty$ when $b = 1$. On the torus the corresponding bound is finite for every $b$. Hölder in space and time bounds the supremum of the far term by

$$C_{\nu,T,b} \int_0^T \|h(s)\|_b \, \mathrm{d}s \le C_{\nu,T,b} \, T^{1-1/a} \, \|h\|_{L^a(0,T;L^b(D))} \, .$$

Consequently $X_1(L_\lambda h) \le C \, \|h\|_{L^a(0,T;L^b(D))}$ uniformly in $\lambda \ge 0$. Lemma 3.3 gives the claimed neighborhood. Section 3.1 supplies a regular force for every datum. $\square$

### 3.4 Stability in Sobolev norms

*Proof of Theorem 1.3 for* $s \ge s_q$. Fix a regular force $g$. Let $h \in \mathcal{F}_D$ be a perturbation of $g$ and write $A = \|h\|_{L^q(0,T;H^{s_q})}$. For $\lambda \ge 0$ let

$$Z(t) = L_\lambda h(t) = \int_0^t e^{-\lambda(t-\sigma)} e^{\nu(t-\sigma)\Delta} \mathbb{P} h(\sigma) \, \mathrm{d}\sigma.$$

We claim that for $0 < S \le T$,

$$X_1(\mathbf{1}_{0<t<S} Z) \le C_{\nu,T,q} A \tag{3.4}$$

uniformly in $\lambda$. This is an estimate on the Stokes velocity and applies also when the spatial Sobolev order of the force is negative.

To prove (3.4), let $P_{-1}$ and $P_j$ be the Fourier projections onto $|\xi| < 1$ and $2^j \le |\xi| < 2^{j+1}$, respectively, where $j \ge 0$ and $\xi \in 2\pi\mathbb{Z}^3$ in the periodic case. For $j \ge 0$, Plancherel and Hölder's inequality in time, with $1/q + 1/q' = 1$, give

$$\begin{aligned} \sup_{t \le T} \|P_j Z(t)\|_2 &\le \left\| e^{-\nu 2^{2j} \sigma} \right\|_{L^{q'}(0,T)} \|P_j h\|_{L^q(0,T;L^2)} \\ &\le C_{\nu,q} 2^{-j(2/q'+s_q)} A = C_{\nu,q} 2^{-j/2} A. \end{aligned}$$

Indeed the Sobolev weight on the shell is comparable to $2^{js_q}$ and $2/q' + s_q = 1/2$. At $q = 1$ the time factor is at most one. At $q = \infty$ it is at most $\nu^{-1} 2^{-2j}$. For $P_{-1}$ direct time integration bounds the velocity in $L^2_x$ by $C_q T^{1/q'} A$, including the periodic zero mode.

We sum the shells at the scale of the test ball. Given $0 < r \le 1$, choose $J \ge 0$ with $2^J \le 1/r < 2^{J+1}$. On each shell Cauchy–Schwarz in Fourier inversion gives $\|P_j Z\|_\infty \le C 2^{3j/2} \, \|P_j Z\|_2$. The inequality $\|w\|_{5/2} \le \|w\|_2^{4/5} \, \|w\|_\infty^{1/5}$ yields the $L^{5/2}$ factor $2^{3j/10}$. Multiplying by $2^{-j/2}$ leaves the summable factor $2^{-j/5}$. Thus at each time

$$\Big\| \sum_{j=-1}^{J} P_j Z \Big\|_\infty \le CA \, 2^J, \qquad \Big\| \sum_{j>J} P_j Z \Big\|_{5/2} \le CA \sum_{j>J} 2^{-j/5} \le CA r^{1/5}.$$

On the torus a lifted ball with $r \le 1$ meets at most a fixed number of cells, so the high-frequency estimate holds there with a larger constant. On a spatial ball of radius $r$ the low frequencies contribute at most $CA \, r^{6/5} 2^J \le CA r^{1/5}$ in $L^{5/2}$. The time interval in the parabolic ball has length at most $2r^2$. For either domain this yields

$$r^{-1} \, \|\mathbf{1}_{0<t<S} Z\|_{L^{5/2}(B_r(z))} \le C r^{-1} (2r^2)^{2/5} r^{1/5} A \le C' A,$$

which proves (3.4) also for $q = 1$ and $q = \infty$. For $s \ge s_q$ the perturbation norm bounds $A$. Applying Lemma 3.3 gives a regular neighborhood. The compactly supported regular reference constructed above belongs to every force class in this theorem. $\square$

### 3.5 A bound for velocity increments on the whole space

The endpoint $L^1_t L^\infty_x$ requires a different estimate. We show that small forcing controls a spatial Hölder seminorm uniformly in the diameter of its support. We retain the case of finite $b > 3$ since it gives the same conclusion for a range of exponents.

**Theorem 3.4** (Uniform amplitude obstruction)**.** *Fix $\nu > 0$, $3 < b \leq \infty$ and $0 < \alpha < \min\{1/2, 1 - 3/b\}$. Let $f \in \mathcal{F}_{\mathbb{R}^3}$ and take the maximal classical solution from rest. Set $D_{p,b} = \|f\|_{L^p(0,1;L^b_x)}$ and*

$$m(t) = [u(t)]_{\dot{C}^\alpha} = \sup_{x \neq y} \frac{|u(x,t) - u(y,t)|}{|x - y|^\alpha}.$$

*If $D_{1,b} \leq d_{\nu,b,\alpha}$ for a sufficiently small positive constant, then*

$$\|m\|_{L^2(0,1)} \leq C_{\nu,b,\alpha} D_{1,b}, \qquad \sup_{0<t<1} m(t) \leq C_{\nu,b,\alpha} D_{2,b}.$$

*The solution extends through time one and $\sup_{t<1} \|u(t)\|_\infty$ is finite. For $b = \infty$ and $D_{\infty,\infty}$ sufficiently small one also has $\sup_{t<1} \|\nabla u(t)\|_\infty \leq C_{\nu,\alpha} D_{\infty,\infty}$. The smallness threshold and seminorm estimates are independent of all support radii.*

*Proof.* It suffices to prove the estimates for $\nu = 1$, since the change of variables

$$(u^\nu, p^\nu, f^\nu)(x,t) = (\sqrt{\nu}\, u, \nu p, \sqrt{\nu}\, f)(x/\sqrt{\nu}, t) \tag{3.5}$$

transfers solutions at viscosity one to solutions at viscosity $\nu$. It multiplies the force norm by $\nu^{1/2+3/(2b)}$ and the velocity seminorm by $\nu^{(1-\alpha)/2}$, preserves the gradient norm and multiplies circulation along corresponding curves by $\nu$.

Fix $0 < T < \min\{1, T_{\max}\}$. For $j = 1, 2$ the kernel bound (3.2) and radial integration imply

$$\int_{\mathbb{R}^3} |z|^\beta |\nabla^j K_\sigma(z)| \, \mathrm{d}z \leq C_{j,\beta} \sigma^{(\beta-j)/2}, \qquad 0 \leq \beta < j. \tag{3.6}$$

We also have, for $r = |y| > 0$,

$$\|K_\sigma(\cdot + y) - K_\sigma\|_{b'} \leq C_{b,\alpha} r^\alpha \sigma^{-(3/b+\alpha)/2}. \tag{3.7}$$

Here $b'$ is the exponent conjugate to $b$. For $b < \infty$ the size and gradient bounds for the kernel give respectively $C_b \sigma^{-3/(2b)}$ and $C_b r \sigma^{-(1+3/b)/2}$ for the difference in $L^{b'}$. Take the geometric mean with weights $1 - \alpha, \alpha$. For $b = \infty$ we estimate the difference directly, since the kernel bound decays only as $|x|^{-3}$. For $r \leq \sqrt{\sigma}$ use the gradient bound in (3.6). For $r > \sqrt{\sigma}$ the integral on $|z| \leq 2r$ is bounded by $C(1 + \log(r/\sqrt{\sigma}))$ by radial integration of the two kernels. On the complement the mean value theorem gives an integrable bound $Cr|z|^{-4}$ with integral at most $C$. Use $1 + \log x \leq C_\alpha x^\alpha$ for $x \geq 1$ to obtain (3.7).

We estimate increments of the nonlinear term in a frame following the fluid particle that arrives at $x \in \mathbb{R}^3$ at time $0 < t \leq T$. Since $u$ is bounded with bounded first derivatives on $[0, T]$, the terminal value problem $X' = u(X, s)$, $X(t) = x$ has a unique trajectory on $[0, t]$. Write $U(y, s) = u(X(s) + y, s)$, $w(y, s) = U(y, s) - U(0, s)$ and $F(y, s) = f(X(s) + y, s)$. The chain rule gives $\partial_s U = (\partial_s u)(X(s) + y, s) + U(0, s) \cdot \nabla U$. Hence the transport term in the translated equation is

$$(U - U(0, s)) \cdot \nabla U = \operatorname{div}(U \otimes w) = \operatorname{div}(w \otimes w).$$

Here $\operatorname{div} w = 0$, so $U(0,s) \otimes w$ has zero divergence. Although $w$ may have a constant tail, convolution with $\nabla K_\sigma$ is well defined by (3.6). The constant part of $U(0,s) \otimes w$ integrates to zero against $\nabla K_\sigma$, and the part containing $U$ is annihilated by divergence. Since $U$ starts from rest, its projected heat representation is

$$U(\cdot, t) = \int_0^t K_{t-s} * F(s)\,\mathrm{d}s - \int_0^t \nabla K_{t-s} * (w \otimes w)(s)\,\mathrm{d}s.$$

To compare $U(y,t)$ with $U(0,t)$, set $r = |y| > 0$, $M = m(s)$ and $\sigma = t - s$. The difference of the two linear integrands at $y$ and $0$ is bounded by $C r^\alpha \sigma^{-(3/b+\alpha)/2} \|f(s)\|_b$ by (3.7). For the nonlinear difference we split the integration times. When $\sigma < r^2$, the cancellation $\int_{\mathbb{R}^3} \nabla K_\sigma = 0$ allows us to subtract the tensor value at each evaluation point. At $y$ we use

$$|w(y-z) \otimes w(y-z) - w(y) \otimes w(y)| \le M^2 |z|^\alpha (2r^\alpha + |z|^\alpha).$$

At the origin the bound is $M^2|z|^{2\alpha}$. Since $2\alpha < 1$, (3.6) gives an integrand bounded by $CM^2(r^\alpha \sigma^{(\alpha-1)/2} + \sigma^{\alpha-1/2})$. When $\sigma \ge r^2$ use a difference of kernels and $|w(z)| \le M|z|^\alpha$. Each translated second derivative in the mean value formula has weight bounded using $|z|^{2\alpha} \le C(|z - \theta y|^{2\alpha} + r^{2\alpha})$ for $0 \le \theta \le 1$. Thus the nonlinear increment in this range is bounded by

$$CM^2 r \left( \sigma^{\alpha-1} + r^{2\alpha} \sigma^{-1} \right) \le C' M^2 r \sigma^{\alpha-1}.$$

After division by $r^\alpha$ both estimates are at most $CM^2 \sigma^{(\alpha-1)/2}$. Indeed $r^{-\alpha} \le \sigma^{-\alpha/2}$ in the first case and $r^{1-\alpha} \le \sigma^{(1-\alpha)/2}$ in the second. Taking the supremum over $x, y$ gives

$$m(t) \le C \int_0^t \left[ (t-s)^{-(3/b+\alpha)/2} \|f(s)\|_b + (t-s)^{(\alpha-1)/2} m(s)^2 \right] \mathrm{d}s. \tag{3.8}$$

The restriction $0 < \alpha < 1 - 3/b$ ensures that both kernels in (3.8) belong to $L^2(0,1)$, with squared norms $(1 - 3/b - \alpha)^{-1}$ and $1/\alpha$. Young's inequality in time gives, with $N_T = \|m\|_{L^2(0,T)}$,

$$N_T \le C_0 D_{1,b} + C_1 N_T^2.$$

The seminorm $m$ is continuous on every compact subinterval of existence, by the continuous inclusion $H^3 \hookrightarrow C^\alpha$. Thus $N_T$ is continuous and starts at zero. Choose $d_{\nu,b,\alpha}$ with $4C_0 C_1 d_{\nu,b,\alpha} < 1$. For $0 < D_{1,b} \le d_{\nu,b,\alpha}$ the inequality excludes a first value $N_T = 2C_0 D_{1,b}$. Hence $N_T \le 2C_0 D_{1,b}$, also when $D_{1,b} = 0$ by the energy identity. Applying Cauchy–Schwarz to (3.8) and using $\|m^2\|_{L^2(0,T)} \le N_T \sup_{s \le T} m(s)$ yields

$$\sup_{s \le T} m(s) \le C_2 D_{2,b} + C_3 N_T \sup_{s \le T} m(s).$$

Decreasing the threshold so that $2C_0 C_3 d_{\nu,b,\alpha} < 1/2$ gives $\sup_{s \le T} m(s) \le 2C_2 D_{2,b}$. Here $D_{2,b}$ is finite for each force and need not be uniformly bounded along a sequence.

Averaging over the unit ball centered at $x$ gives $|u(x,t)| \le C \|u(t)\|_2 + Cm(t)$. The energy estimate leading to (2.6) bounds the first term uniformly for $t < \min\{1, T_{\max}\}$ in terms of the individual force. The seminorm estimate bounds the second term on the same interval. The continuation criterion therefore yields $T_{\max} > 1$, and the two bounds for $m$ follow by letting $T \uparrow 1$.

For the gradient bound at $b = \infty$, differentiate the translated representation at $y = 0$, keeping the trajectory fixed. Then $\nabla_y U(0,t) = \nabla u(x,t)$. The linear contribution is at most $CD_{\infty,\infty} \int_0^1 \sigma^{-1/2}\,\mathrm{d}\sigma$. The nonlinear integrand is bounded by $C(\sup m)^2 \sigma^{\alpha-1}$ using (3.6) with $j = 2$. Differentiation can first be done with the last time interval of length $\eta$ omitted. On $[0,T]$ the omitted differentiated integral tends to zero by placing one derivative on the smooth tensor and using $\|\nabla K_\sigma\|_1 \le C\sigma^{-1/2}$. Since $D_{2,\infty} \le D_{\infty,\infty}$, the bound $C(D_{\infty,\infty} + (\sup m)^2)$ proves the gradient assertion when $D_{\infty,\infty}$ is small. $\square$

The seminorm estimates apply uniformly over all spatial supports. A nonzero initial velocity contributes an additional heat term to (3.8), so the argument here is restricted to flows starting from rest.

*Proof of Theorem 1.2*(iii). For a horizon $T > 0$ set $\bar{u}(y, s) = \sqrt{T}u(\sqrt{T}y, Ts)$, $\bar{f}(y, s) = T^{3/2}f(\sqrt{T}y, Ts)$. Then

$$\left\|\bar{f}\right\|_{L^1(0,1;L^\infty)} = \sqrt{T}\,\|f\|_{L^1(0,T;L^\infty)} \leq T^{3/2-1/a}\,\|f\|_{L^a(0,T;L^\infty)}.$$

Apply Theorem 3.4 at $b = \infty$, for example with $\alpha = 1/4$. On a finite time interval this also gives a neighborhood in $L^a_t L^\infty_x$ for every $a \geq 1$. With a fixed smooth forcing shape, $f = \varepsilon f_0$, the gradient bound and the energy estimate also give $\sup_{t<T} \|u(t)\|_\infty = O(\varepsilon)$ by averaging on unit balls. □

**Corollary 3.5** (A bound insensitive to pressure gradients)**.** *At viscosity one, put*

$$D(s) = \sup_{\sigma>0} \sqrt{\sigma}\,\left\|\operatorname{curl} e^{\sigma\Delta} f(s)\right\|_\infty.$$

*There is an absolute $c > 0$ such that every triple satisfying Hypothesis 1.1 has $\int_0^1 D(s)\,\mathrm{d}s \geq c$.*

*Proof.* Fix $s$ and put $g_\sigma = e^{\sigma\Delta}\mathbb{P}f(s)$. Since $\partial_\sigma g_\sigma = -\operatorname{curl} e^{\sigma\Delta/2}(\operatorname{curl} e^{\sigma\Delta/2} f(s))$, the heat kernel estimates give

$$\|\partial_\sigma g_\sigma\|_\infty \leq CD(s)/\sigma, \qquad \|\nabla\partial_\sigma g_\sigma\|_\infty \leq CD(s)/\sigma^{3/2}.$$

Integration to infinity gives $\|\nabla g_\sigma\|_\infty \leq CD(s)/\sqrt{\sigma}$, since the terminal gradient vanishes by the $L^2$ heat bound. For $r \leq \sqrt{\sigma}$ this controls the increment over distance $r$. For $r > \sqrt{\sigma}$, first estimate the increment of $g_{r^2}$ and add at most $2\int_\sigma^{r^2} \|\partial_a g_a\|_\infty\,\mathrm{d}a$. In both cases the result is at most $C_\alpha D(s) r^\alpha \sigma^{-\alpha/2}$. These bounds commute with spatial translations of the force. Thus (3.8) holds with $b = \infty$ and $D(s)$ in place of $\|f(s)\|_\infty$. Since $D(s) \leq C\,\|f(s)\|_\infty$, it belongs to $L^2(0, 1)$ for each force. If $\int_0^1 D(s)\,\mathrm{d}s$ were below the threshold in the proof of Theorem 3.4 at $\alpha = 1/4$, the same argument would give continuation through time one, contrary to Hypothesis 1.1. □

## 3.6 Absolute force concentration in the whole space

At $T = 1$ the unrestricted mass gives a spatial scale for any classical flow from rest, without a common bound on the supports. The next result also provides a test for norms other than powers.

**Proposition 3.6** (Necessary concentration)**.** *Let $D = \mathbb{R}^3$ and $u_0 = 0$. There is a constant $m_\nu > 0$ such that every $f \in \mathcal{B}_1(0)$ satisfies $\mathcal{M}(\mathbf{1}_Q f) \geq m_\nu$. For each such force there is a parabolic ball on which, simultaneously for all $1 \leq p < 5/3$,*

$$r^{-2}\int_{B_r\cap Q} |f| \geq m_\nu/2, \qquad r \leq C_{\nu,p}\,\|f\|_{L^p(Q)}^{p/(5-3p)}. \tag{3.9}$$

*Proof.* For $0 < t < T_{\max}(0, f)$ the mild formula from rest is

$$u(t) = \int_0^t K_{t-s} * f(s)\,\mathrm{d}s - \int_0^t \nabla K_{t-s} * (u \otimes u)(s)\,\mathrm{d}s. \tag{3.10}$$

For every $\lambda \geq 0$, the pointwise bound $|L_\lambda f| \leq C_\nu I_2(\mathbf{1}_Q f)$ on $Q$ follows from (3.2). Lemma 3.1 gives $X_1(L_\lambda f) \leq C_\nu \mathcal{M}(\mathbf{1}_Q f)$. If this last upper bound were below the threshold $\eta$ of Lemma 3.3 at the zero solution, $f$ would be regular through one. Thus $\mathcal{M}(\mathbf{1}_Q f) \geq m_\nu$ for some $m_\nu > 0$. Choose a ball whose normalized mass exceeds $m_\nu/2$. For every $1 \leq p < 5/3$, Hölder on that same ball gives

$$\tfrac{1}{2}m_\nu \leq c_5^{1-1/p} r^{3-5/p}\,\|f\|_p.$$

Since $5/p - 3 > 0$, solving for $r$ proves (3.9). □

Under Hypothesis 1.1, the family (2.1) attains the powers in (3.9) up to constants. Indeed $(5/p-3)p/(5-3p)=1$. For that sequence a ball at any radius $o(\varepsilon)$ has normalized mass $O((r/\varepsilon)^3)$ by the supremum bound, and for $r/\varepsilon \to \infty$ it has normalized mass $O((\varepsilon/r)^2)$ by the total mass. A ball detecting a fixed fraction must have radius comparable to $\varepsilon$.

## 3.7 Rearrangement-invariant spaces on a fixed cylinder

Let $D_0 = B_{R_0}^{\text{space}}(0) \times (0,1)$ and let $Y(D_0)$ be a rearrangement-invariant Banach function space [3]. Its fundamental function is $\varphi_Y(s) = \|\mathbf{1}_E\|_Y$ for $|E| = s$. Norms of vector fields are taken on their Euclidean lengths. The cylinder can be arbitrarily small in space, provided $R_0 > 0$. All preterminal supports here are relative to the open slab $Q$. Functions on $D_0$ are extended by zero when computing $\mathcal{M}$.

**Theorem 3.7** (Criterion in terms of the fundamental function)**.** *Assume Hypothesis 1.1 at the given viscosity. There is a sequence of such triples with preterminal forces supported in $D_0$ and tending strongly to zero in $Y$ if and only if*

$$\liminf_{s \downarrow 0} \frac{\varphi_Y(s)}{s^{3/5}} = 0. \tag{3.11}$$

*The necessary condition* (3.11) *holds more generally for any sequence in $\mathcal{B}_1(0)$ with the stated support and convergence properties.*

*Proof.* If (3.11) fails, the ratio is bounded below by a positive constant for all sufficiently small $s$. Monotonicity of $\varphi_Y$ and finiteness of $|D_0|$ then give $\varphi_Y(s) \geq cs^{3/5}$ for every allowed $s$. For $g \in Y(D_0)$ and any $\lambda > 0$ the inequality $\lambda \mathbf{1}_{\{|g|>\lambda\}} \leq |g|$ and the lattice property give

$$\lambda \, |\{|g| > \lambda\}|^{3/5} \leq c^{-1} \, \|g\|_Y .$$

Put $A = c^{-1} \|g\|_Y$. For any measurable $E \subset D_0$ of positive measure and $A > 0$, integration of the distribution function gives

$$\int_E |g| \leq \int_0^\infty \min\{|E|, (A/\lambda)^{5/3}\} \, \mathrm{d}\lambda = \tfrac{5}{2} A |E|^{2/5},$$

where the split is at $A|E|^{-3/5}$. The case $A = 0$ is immediate. Taking $E = B_r(z) \cap D_0$ yields $\mathcal{M}(g) \leq C \|g\|_Y$, so Proposition 3.6 excludes convergence.

Conversely, suppose (3.11) holds and fix a triple as in Hypothesis 1.1. Let $V > 0$ be the measure of a bounded set containing the support of $f$ in $Q$. Choose $s_j \downarrow 0$ so that $\varphi_Y(s_j) s_j^{-3/5} \to 0$ and put $\varepsilon_j = (s_j/V)^{1/5}$. For large $j$ the support of $f_{\varepsilon_j}$ relative to $Q$ lies in $D_0$ and has measure at most $\varepsilon_j^5 V = s_j$. Hence

$$\left\| f_{\varepsilon_j} \right\|_Y \leq \|f\|_\infty \, V^{3/5} \frac{\varphi_Y(s_j)}{s_j^{3/5}} \longrightarrow 0.$$

□

For $Y = L^p$ this gives exactly $p < 5/3$. Smallness of the weak-$L^{5/3}$ quasi-norm is already excluded by the level-set argument. For an Orlicz space with Luxemburg norm and Young function $\Phi(t) \asymp t^{5/3}/\log^\beta(e+t)$ as $t \to \infty$, $\beta > 0$, we have

$$\varphi_Y(s) = \frac{1}{\Phi^{-1}(1/s)} \asymp s^{3/5} \bigl(\log(1/s)\bigr)^{-3\beta/5} \quad (s \downarrow 0).$$

The first equality follows by evaluating the norm on a characteristic function. For the second, substitute $t = (1/s)^{3/5} (\log(1/s))^{3\beta/5}$ in $\Phi$. In particular (3.11) holds for every $\beta > 0$.

# 4 Concentration of vorticity and rotational forcing

Throughout this section $D = \mathbb{R}^3$ and $\nu = T = 1$. The bound (3.9) involves the absolute value of the force and hence depends on gradient terms that can be absorbed into the pressure. To isolate the rotational part, we test the vorticities of the nonlinear flow and of the Stokes response against the same Gaussian. For the Stokes response this test depends only on the spatial curl of the force over a preceding time interval. The main point is to choose the observation time so that the nonlinear correction is small compared with the Stokes contribution. Corollary 4.5 translates this comparison into lower bounds for circulation on a common family of circles.

## 4.1 A refined estimate for the Stokes evolution

The exponents below also occur in the refined spatial Gagliardo–Nirenberg inequality of [10, Theorem 1.2] with $(\sigma, \alpha_1, \alpha_2, p_2) = (1, 0, 2, 5/3)$. We give a direct heat kernel argument to obtain a specific vorticity test for the nonlinear comparison.

**Lemma 4.1** (The Stokes velocity and its smoothed vorticity)**.** *Let $I = (a, b)$ be bounded and let $f$ be smooth on $\mathbb{R}^3 \times [a, b]$ with fixed compact spatial support. Put*

$$z(t) = \int_a^t e^{(t-s)\Delta} \mathbb{P} f(s) \, \mathrm{d}s, \qquad V = \sup_{r>0,\, t \in I,\, x \in \mathbb{R}^3} |\mathcal{V}_r(z; t, x)|.$$

*There is an absolute constant $C$ such that*

$$\|z\|_{L^5(\mathbb{R}^3 \times I)}^5 \leq C V^{10/3} \|f\|_{L^{5/3}(\mathbb{R}^3 \times I)}^{5/3}. \tag{4.1}$$

*Proof.* Extend $g = \mathbf{1}_I \mathbb{P} f$ by zero in time and put $z(t) = 0$ for $t \leq a$. By boundedness of the spatial Riesz transforms, $\|g\|_{5/3} \leq C \|f\|_{5/3}$ [28]. Write

$$A_* = \sup_{r>0,\, t \in I} r \, \|G_{r^2} * z(t)\|_\infty .$$

Both $A_*$ and $V$ are finite. Indeed, $z$ is uniformly bounded in $H^3$ on $I$ by heat contraction, the $H^3$ boundedness of $\mathbb{P}$ and the assumptions on $f$. For $r \leq 1$, Sobolev embedding controls both $z$ and $\nabla z$ in $L^\infty$. For $r \geq 1$, the $L^2$ bounds on $z$, $G_{r^2}$ and $\nabla G_{r^2}$ give $O(r^{-1/2})$ for both scaled quantities.

We first show $A_* \leq CV$. For each $t \in I$, incompressibility and the heat semigroup property give

$$e^{R^2 \Delta} z(t) = \int_{R^2}^\infty \operatorname{curl} e^{\sigma \Delta/2} \big( \operatorname{curl} e^{\sigma \Delta/2} z(t) \big) \, \mathrm{d}\sigma.$$

Indeed, $\operatorname{curl} \operatorname{curl} z = -\Delta z$ and $\left\| e^{M\Delta} z(t) \right\|_\infty \leq C M^{-3/4} \|z(t)\|_2 \to 0$ as $M \to \infty$. The inner curl has supremum norm at most $2V/\sigma$. Since $\left\| \nabla G_{\sigma/2} \right\|_1 \leq C \sigma^{-1/2}$, integration bounds the right-hand side by $CV/R$.

For $t \in I$ and $r > 0$, split the evolution at $t - r^2$. The earlier part is $e^{r^2 \Delta} z(t - r^2)$ and is bounded in modulus by $A_*/r$, including when $t - r^2 \leq a$. Denote by $M_*$ the parabolic maximal operator from Lemma 3.1. The recent part satisfies

$$\int_0^{r^2} (G_\sigma * |g(t - \sigma)|)(x) \, \mathrm{d}\sigma \leq C r^2 M_* g(x, t).$$

In fact, inside the parabolic ball of radius $r$ the kernel is bounded by $C d^{-3}$. Summing the contributions of successive inner annuli gives $C \sum_{j \geq 0} (2^{-j} r)^2 M_* g$. On $2^j r < |x - y| \leq 2^{j+1} r$ with $j \geq 0$ and $0 < \sigma < r^2$, the Gaussian is bounded by $C_N r^{-3}2^{-Nj}$ for any fixed $N > 5$. Estimating the mass by the maximal function on the ball of radius $2^{j+1}r$ gives the same bound after summation. Consequently

$$|z(t,x)| \leq Cr^2 M_* g(x,t) + A_*/r \quad \Longrightarrow \quad |z(t,x)| \leq CV^{2/3}(M_* g(x,t))^{1/3},$$

by taking $r^3 = A_*/M_* g(x,t)$ when both quantities are positive and passing to a limit otherwise. Raising to the fifth power and applying the $L^{5/3}$ maximal inequality proves (4.1). □

## 4.2 Proof of Theorem 1.4

*Proof.* We first fix $n$ and suppress it in the notation. All constants in the quantitative estimates are absolute. Write $e = \|f\|_{10/7}$, choose $0 < c_0 < 1 < K_0$ as specified below, and set

$$\eta = c_0/B, \qquad L = K_0 B^8 e^4.$$

The energy bound (2.6) and the unboundedness of the speed imply $e > 0$. Since $e_n \to 0$, we may assume that $L < 1$. Averaging (2.6) over $(1 - L, 1 - L/2)$ gives a time $a$ in this interval such that $\|\nabla u(a)\|_2 \leq CeL^{-1/2}$. Interpolation gives

$$\|u(a)\|_3 \leq C \|u(a)\|_2^{1/2} \|\nabla u(a)\|_2^{1/2} \leq CeL^{-1/4} = CK_0^{-1/4}B^{-2}.$$

For $H(t) = e^{(t-a)\Delta}u(a)$ we claim

$$\|H\|_{L^5(\mathbb{R}^3\times(a,\infty))} + \sup_{r>0,\, t>a,\, x\in\mathbb{R}^3} |\mathcal{V}_r(H;t,x)| \leq C \|u(a)\|_3. \tag{4.2}$$

Testing the heat equation with $|H|H$ gives a diffusion term with integrand

$$|H|\,|\nabla H|^2 + |H|\,\big|\nabla|H|\big|^2 \geq \tfrac{4}{9}\big|\nabla|H|^{3/2}\big|^2.$$

Hence $\sup_{t>a} \|H(t)\|_3^3 + \int_a^\infty \left\|\nabla|H|^{3/2}\right\|_2^2 \, \mathrm{d}t \leq C \|u(a)\|_3^3$. The energy interpolation into $L_{t,x}^{10/3}$ applied to $|H|^{3/2}$ gives the first term. The second follows from $\|\nabla G_{r^2}\|_{3/2} = Cr^{-2}$ and heat contraction in $L^3$.

We next show that $\|u\|_{L^5(\mathbb{R}^3\times(a,t))} \to \infty$ as $t \uparrow 1$. We record the continuation argument for any terminal time $S \leq 1$, since it will also be used for solutions with nonzero initial data. Suppose a classical solution on $[0, S)$ with a smooth force in $\mathcal{F}_{\mathbb{R}^3}$ has finite $L^5$ norm on a final time interval. For $a' < b' < S$ in that interval put

$$M = \sup_{a'<t<b'} \|u(t)\|_\infty, \qquad X' = X(\mathbf{1}_{(a',b')}u).$$

Since $|B_R| = c_5 R^5$, Hölder's inequality gives $X' \leq c_5^{1/5} \|u\|_{L^5(\mathbb{R}^3\times(a',S))}$. Restarting (3.10) at $a'$ and splitting the quadratic term at parabolic distance $\rho > 0$ gives

$$M \leq \|u(a')\|_\infty + C \|f\|_{L_t^\infty L_x^2(Q)} + C\big(\rho M^2 + \rho^{-1}(X')^2\big). \tag{4.2a}$$

Indeed, $\|K_t\|_2 \leq Ct^{-3/4}$ controls the force term. For the quadratic term, (3.2) bounds the kernel by $Cd^{-4}$, whose integral over $B_\rho$ is $C\rho$. On each outer annulus $R < d \leq 2R$ we use $\int_{B_{2R}} |\mathbf{1}_{(a',b')}u|^2 \leq CR^3(X')^2$ and sum $CR^{-1}(X')^2$ over $R = 2^j\rho$, $j \geq 0$. For $M > 0$ we have $X' > 0$, so $\rho = X'/M$ reduces the last term of (4.2a) to $CMX'$. The case $M = 0$ is immediate. Taking $a'$ close enough to $S$ makes $CX' \leq 1/2$ uniformly in $b'$. This bounds the speed up to $S$ and gives continuation by Section 3.1. For the solution under consideration, $S = 1$ and the speed is unbounded, proving the claimed divergence.

The function $t \mapsto \int_a^t \|u(s)\|_5^5 \,\mathrm{d}s$ is continuous on $[a, 1)$ and vanishes at $a$. Choose the first $b \in (a, 1)$ for which $\|u\|_{L^5(\mathbb{R}^3 \times (a,b))} = \eta$. On $I = (a, b)$, write

$$u = H + z - \mathcal{N}(u \otimes u), \qquad (\mathcal{N}A)(t) = \int_{-\infty}^t e^{(t-s)\Delta} \mathbb{P} \operatorname{div} A(s) \,\mathrm{d}s,$$

where $z$ is as in Lemma 4.1 and the tensor is extended by zero off $I$. On all of space-time,

$$\|\mathcal{N}A\|_5 \leq C \|A\|_{5/2}. \tag{4.3}$$

To verify this, use (3.2) and split the convolution at parabolic distance $\rho$. The inner part is bounded by $C\rho M_* A$ and the outer part by $C\rho^{-1} \|A\|_{5/2}$, since $\left\|d^{-4} \mathbf{1}_{d>\rho}\right\|_{5/3} = C\rho^{-1}$. Balancing gives the pointwise bound $C(M_* A)^{1/2} \|A\|_{5/2}^{1/2}$. The $L^{5/2}$ maximal inequality yields (4.3).

With $A = \mathbf{1}_I u \otimes u$ we have $\|A\|_{5/2} = \eta^2$. Hence (4.2) and (4.3) imply

$$\|z\|_{L^5(\mathbb{R}^3 \times I)} \geq \eta - CK_0^{-1/4} B^{-2} - C\eta^2.$$

Whenever the right-hand side is at least $\eta/2$, Lemma 4.1 gives

$$(\eta/2)^5 \leq CV^{10/3} B^{5/3}.$$

Taking a point at which the test exceeds half its supremum, we obtain $t \in I$, $x \in \mathbb{R}^3$ and $r > 0$ such that, for an absolute $c_1 > 0$,

$$|\mathcal{V}_r(z; t, x)| \geq c_1 \eta^{3/2} B^{-1/2} = c_1 c_0^{3/2} B^{-2}. \tag{4.3a}$$

At the same point and scale, the nonlinear contribution admits an estimate uniform in $r$. Since $\operatorname{curl} \mathbb{P} = \operatorname{curl}$, the semigroup property and Hölder's inequality give

$$|\mathcal{V}_r(\mathcal{N}A; t, x)| \leq Cr^2 \left\|\nabla^2 G_{r^2+\sigma}\right\|_{L^{5/3}(\mathbb{R}^3 \times \{\sigma>0\})} \|A\|_{5/2} \leq C \|A\|_{5/2}.$$

Indeed, $\left\|\nabla^2 G_{r^2+\sigma}\right\|_{5/3}^{5/3} = C(r^2 + \sigma)^{-8/3}$ in space, and integration over $\sigma > 0$ gives $Cr^{-10/3}$.

We now fix the constants. Choosing $c_0$ small and then $K_0$ large ensures

$$Cc_0^2 + CK_0^{-1/4} \leq \min\{c_0/2, c_1 c_0^{3/2}/2\},$$

with $C$ dominating the constants in both error estimates. This choice is possible since $c_0^2 = o(c_0^{3/2})$ as $c_0 \downarrow 0$. We may increase $C$ in advance to accommodate the comparison in Corollary 4.5. Since $B \geq 1$, the two error terms in the bound for $\|z\|_5$ sum to at most $\eta/2$. This justifies (4.3a). By (4.2) and the estimate for $\mathcal{V}_r(\mathcal{N}A; t, x)$ we also obtain

$$|\mathcal{V}_r(u; t, x)| \geq |\mathcal{V}_r(z; t, x)| - C(K_0^{-1/4} + c_0^2)B^{-2} \geq \tfrac{1}{2} c_1 c_0^{3/2} B^{-2}.$$

By (2.6) and the Gaussian $L^2$ estimate,

$$cB^{-2} \leq Cr^2 \|\nabla G_{r^2}\|_2 \|u(t)\|_2 \leq Cr^{-1/2} e.$$

This proves the upper bound for $r$. The choice of $a$ gives the first inequality in (1.2).

To identify the part of the force responsible for (4.3a), restore the sequence indices and put

$$\mathcal{Q}_- = \mathbb{R}^3 \times (-\infty, 0), \qquad T_n = (t_n - a_n)/r_n^2, \qquad F_n = \mathbf{1}_{(-T_n,0)} \widetilde{F}_n.$$

The semigroup property, $\operatorname{curl}\mathbb{P} = \operatorname{curl}$ and the change of variables in (1.3) give

$$\mathcal{V}_{r_n}(z_n; t_n, x_n) = \int_{\mathcal{Q}_-} (\nabla G_{1-s})(-y) \times F_n(y, s)\, \mathrm{d}y\, \mathrm{d}s. \tag{4.4}$$

Here $(\nabla G_{1-s})(-y) = -\nabla_y[G_{1-s}(-y)]$. The factor $r_n^2$ in the observable, the kernel derivative $r_n^{-4}$, the Jacobian $r_n^5$ and the force factor $r_n^{-3}$ cancel. The $L^{5/3}$ norm of the force is invariant under this rescaling on corresponding domains. Thus $\left\|\widetilde{F}_n\right\|_{L^{5/3}(\mathcal{Q}_-)} \leq B$. Combining (4.3a) and (4.4) with Hölder's inequality gives

$$cB^{-2} \leq CB \left( \int_0^{T_n} (1+s)^{-7/2}\, \mathrm{d}s \right)^{2/5} \leq CBT_n^{2/5}.$$

Here $\int_{\mathbb{R}^3} |\nabla G_{1+s}|^{5/2}\, \mathrm{d}y = C(1+s)^{-7/2}$ by spatial scaling. Dividing by $CB$ and raising to the power $5/2$ gives $T_n \geq cB^{-15/2}$.

Pass to a subsequence with $T_n \to T_* \in (0, \infty]$ and $\widetilde{F}_n \rightharpoonup \widetilde{F}$ in $L^{5/3}(\mathcal{Q}_-)$. For each $\Phi \in L^{5/2}(\mathcal{Q}_-)$, dominated convergence gives $\mathbf{1}_{(-T_n,0)}\Phi \to \mathbf{1}_{(-T_*,0)}\Phi$ strongly. Consequently

$$F_n \rightharpoonup F = \mathbf{1}_{(-T_*,0)}\widetilde{F}.$$

The kernel in (4.4) belongs to $L^{5/2}(\mathcal{Q}_-)$ by the preceding Gaussian integral. Hence (4.3a) passes to the limit and the resulting pairing has modulus at least $cB^{-2}$. If $\operatorname{curl}_y \widetilde{F}$ vanished on $\mathbb{R}^3 \times (-T_*, 0)$, this pairing would be zero. Indeed, first multiply the scalar Gaussian by smooth time cutoffs compactly supported in $(-T_*, 0)$. On the resulting compact time interval, spatial truncations converge to the Gaussian with their spatial gradients in $L^{5/2}$ by Gaussian decay. Spatial integration by parts gives zero for every approximant. Removal of the time cutoffs follows by domination. This proves the claimed nonvanishing on the open interval. $\square$

## 4.3 Localization of the curl test

**Corollary 4.2** (A lower bound on the observation radius)**.** *For the choices in Theorem 1.4 set $T_n = (t_n - a_n)/r_n^2$, $R = C_0 B^{3/2}$ and $J_n = (-4R^2, 0) \cap (-T_n, 0)$. For a sufficiently large absolute $C_0$ one has*

$$\int_{J_n} \int_{|y|<2R} |\operatorname{curl}_y \widetilde{F}_n|\, \mathrm{d}y\, \mathrm{d}s \geq cB^{-2}, \qquad r_n \geq cB^{-7/6} \|f_n\|_{L^\infty(Q)}^{-1/3}. \tag{4.5}$$

*Proof.* Multiply $\Psi(y, s) = G_{1-s}(-y)$ by smooth spatial and temporal cutoffs, valued in $[0, 1]$, equal to one for $|y| \leq R$ and $s \geq -R^2$, respectively, and vanishing for $|y| \geq 2R$ and $s \leq -4R^2$, respectively. Call the product $\psi$ and choose the spatial cutoff with gradient bounded by $C/R$. With $d = \max\{|y|, \sqrt{|s|}\}$, on $\mathcal{Q}_-$ we have $|\Psi| \leq C(1+d)^{-3}$ and $|\nabla_y \Psi| \leq C(1+d)^{-4}$. The term containing the derivative of the spatial cutoff is $O(R^{-4})$ on a set of measure $O(R^5)$. The remaining error is supported on $d \geq R$, so summation over parabolic annuli gives

$$\|\nabla_y(\psi - \Psi)\|_{L^{5/2}(\mathcal{Q}_-)}^{5/2} \leq CR^{-5} + C \sum_{j \geq 0} (2^j R)^{5-10} \leq CR^{-5}.$$

By Hölder's inequality, replacing $-\nabla_y \Psi$ by $-\nabla_y \psi$ in (4.4) changes the integral by at most $CBR^{-2} = CC_0^{-2}B^{-2}$. For $C_0$ large enough, this is less than half the lower bound in (4.3a). By $\operatorname{curl}_y(\psi \widetilde{F}_n) = \nabla_y \psi \times \widetilde{F}_n + \psi \operatorname{curl}_y \widetilde{F}_n$, spatial integration by parts on $J_n$ gives

$$cB^{-2} \leq \left| \int_{J_n} \int_{\mathbb{R}^3} \psi\, \operatorname{curl}_y \widetilde{F}_n\, \mathrm{d}y\, \mathrm{d}s \right|,$$

which proves the first assertion by $\|\psi\|_\infty \le C$. Also $\|\nabla_y \psi\|_{L^1(\mathcal{Q}_-)} \le CR$, by integrating $C(1-s)^{-1/2}$ over $(-4R^2, 0)$ and adding the spatial cutoff contribution. Using the localized test before integration by parts yields $cB^{-2} \le CRr_n^3 \|f_n\|_{L^\infty(Q)}$. Substitution of $R$ proves the second assertion. $\square$

For the compressed family (2.1) we have $e_n^2 \asymp \varepsilon_n$, $B$ fixed, and $\|f_n\|_\infty \asymp \varepsilon_n^{-3}$. Thus (1.2) and (4.5) give $r_n \asymp \varepsilon_n$ and $t_n - a_n \asymp \varepsilon_n^2$. Section 8 determines the distance of $t_n$ from the singular time for this family and compares the selected scale with smaller scales.

### 4.4 The velocity carried by the detected force

The observation time $s = 0$ is the right endpoint of the rescaled interval. To pass to the limit at this time, we need continuity in time and local compactness for both retarded convolutions. For smooth compactly supported sources on $\mathbb{R}^3 \times \mathbb{R}$ write

$$(\mathcal{L}F)(s) = \int_{-\infty}^{s} e^{(s-\sigma)\Delta} \mathbb{P}F(\sigma)\,\mathrm{d}\sigma, \qquad (\mathcal{N}A)(s) = \int_{-\infty}^{s} e^{(s-\sigma)\Delta} \mathbb{P}\,\mathrm{div}\,A(\sigma)\,\mathrm{d}\sigma.$$

**Lemma 4.3** (Continuity and compactness of the retarded potentials)**.** *The potentials extend by continuity to* $F \in L^{5/3}(\mathbb{R}^3 \times \mathbb{R})$ *and* $A \in L^{5/2}(\mathbb{R}^3 \times \mathbb{R})$*, respectively, and satisfy*

$$\|\mathcal{L}F\|_{C_b(\mathbb{R};L^3)} + \|\mathcal{N}A\|_{C_b(\mathbb{R};L^3)} \le C\big(\|F\|_{5/3} + \|A\|_{5/2}\big), \tag{4.6}$$

*where continuity is in the norm of* $L^3(\mathbb{R}^3)$*. If* $F_n \rightharpoonup F$ *and* $A_n \rightharpoonup A$ *in these two source spaces, the corresponding potentials converge strongly in* $C(J; L^2(\Omega))$ *for every compact interval* $J$ *and every bounded ball* $\Omega \subset \mathbb{R}^3$.

*Proof.* We derive (4.6) by duality. The required heat estimate for $w(\tau) = e^{\tau\Delta}\phi$ with $\phi \in L^{3/2}(\mathbb{R}^3)$ is

$$\|w\|_{L^{5/2}(\mathbb{R}^3 \times (0,\infty))} + \|\nabla w\|_{L^{5/3}(\mathbb{R}^3 \times (0,\infty))} \le C \|\phi\|_{3/2}. \tag{4.7}$$

It suffices by density to prove the estimate for a smooth compactly supported scalar datum. Test the heat equation with the derivative of $\Phi_\epsilon(v) = (v^2 + \epsilon^2)^{3/4} - \epsilon^{3/2}$. Using $0 \le \Phi_\epsilon(v) \le |v|^{3/2}$ and $\Phi_\epsilon''(v) \ge (3/4)(v^2 + \epsilon^2)^{-1/4}$, we obtain by Fatou's lemma as $\epsilon \downarrow 0$

$$\sup_{\tau>0} \|w(\tau)\|_{3/2}^{3/2} + \int_0^\infty \int_{\mathbb{R}^3} |w|^{-1/2} |\nabla w|^2 \,\mathrm{d}y\,\mathrm{d}\tau \le C \|\phi\|_{3/2}^{3/2}.$$

We set the weighted integrand equal to zero on $\{w = 0\}$, where $\nabla w = 0$ almost everywhere. To justify the chain rule for $|w|^{3/4}$, approximate it by $(w^2 + \epsilon^2)^{3/8} - \epsilon^{3/4}$. The squared gradient of this approximation is bounded by $(9/16)(w^2 + \epsilon^2)^{-1/4}|\nabla w|^2$, which is dominated almost everywhere by the weighted integrand above. Thus $|w|^{3/4}$ has square-integrable gradient. The energy interpolation of Section 2 gives

$$\|w\|_{5/2}^{5/2} = \big\||w|^{3/4}\big\|_{10/3}^{10/3} \le C\big(\sup_\tau \|w(\tau)\|_{3/2}^{3/2}\big)^{2/3} \int_0^\infty \big\|\nabla |w|^{3/4}\big\|_2^2 \,\mathrm{d}\tau \le C \|\phi\|_{3/2}^{5/2}.$$

For the gradient, Hölder's inequality yields

$$\|\nabla w\|_{5/3} \le \left\||w|^{-1/4} \nabla w\right\|_2 \left\||w|^{1/4}\right\|_{10} \le C \|\phi\|_{3/2}^{3/4} \|w\|_{5/2}^{1/4}.$$

The estimates extend componentwise to vector data. As $\mathbb{P}$ is bounded on $L^{3/2}$, the same right-hand side in (4.7) controls the evolution of $\mathbb{P}\phi$.

For a fixed $s$, the adjoint kernels acting on $\phi$ are $e^{(s-\sigma)\Delta}\mathbb{P}\phi$ and $-\nabla e^{(s-\sigma)\Delta}\mathbb{P}\phi$ for $\sigma < s$, respectively. The minus sign follows by spatial integration by parts. Applying (4.7) and duality gives (4.6) at time $s$, with the source norms restricted to $\sigma < s$. The bound is uniform in $s$, so both extensions are defined by density. Translating the observation time by $h$ is equivalent to replacing the two sources by their translates $F(\cdot + h)$ and $A(\cdot + h)$ in time. Strong continuity of translations in both source spaces proves norm continuity uniformly in $s$.

To prove compactness, fix $0 < \rho < 1$ and write $K_\tau$ for the kernel in (3.2) with $\nu = 1$. In the integrals over $0 < s - \sigma < \rho^2$, Young's inequality in space and Hölder's inequality in time give

$$
\begin{aligned}
\sup_s \left\| \int_0^{\rho^2} K_\tau * F(s-\tau)\,\mathrm{d}\tau \right\|_2 &\leq C\|\tau^{-3/20}\|_{L^{5/2}(0,\rho^2)} \|F\|_{5/3} \leq C\rho^{1/2}\|F\|_{5/3}, \\
\sup_s \left\| \int_0^{\rho^2} \nabla K_\tau * A(s-\tau)\,\mathrm{d}\tau \right\|_{5/2} &\leq C\|\tau^{-1/2}\|_{L^{5/3}(0,\rho^2)} \|A\|_{5/2} \leq C\rho^{1/5}\|A\|_{5/2}.
\end{aligned}
$$

We used $\|K_\tau\|_{10/9} \leq C\tau^{-3/20}$ and $\|\nabla K_\tau\|_1 \leq C\tau^{-1/2}$, both consequences of (3.2). The second bound controls $L^2(\Omega)$ with the extra factor $|\Omega|^{1/10}$.

On $\tau \geq \rho^2$ the two kernels belong respectively to $L^{5/2}_{y,\tau}$ and $L^{5/3}_{y,\tau}$. Indeed, the spatial integrals of the respective powers are bounded by $C\tau^{-9/4}$ and $C\tau^{-11/6}$. At points of $\overline{\Omega} \times J$, the earlier convolutions are pairings with translates of the reflected, truncated kernels. These form compact subsets of the dual spaces by continuity of translations. Weak convergence of the bounded sources is uniform on each such compact set, by a finite net argument. Thus the earlier integrals converge uniformly on $\overline{\Omega} \times J$ for each $\rho$. The bounds on $0 < \tau < \rho^2$ tend to zero uniformly for bounded sequences of sources. Letting $\rho \downarrow 0$ gives convergence in $C(J; L^2(\Omega))$. $\square$

**Corollary 4.4** (A nonzero velocity trace at the observation time)**.** *Use the choices and subsequence in the proof of Theorem 1.4, so that $T_n \to T_* \in (0, \infty]$ and $F = \mathbf{1}_{(-T_*,0)}\widetilde{F}$. Define*

$$g_n(y) = r_n u_n(x_n + r_n y, a_n), \qquad U_n(y, s) = r_n u_n(x_n + r_n y, t_n + r_n^2 s), \qquad -T_n < s \leq 0.$$

*Along a further subsequence $g_n \rightharpoonup g$ in $L^3(\mathbb{R}^3)$ and, for every $0 < d < T_*$ and every bounded ball $\Omega \subset \mathbb{R}^3$,*

$$U_n \to U \quad \textit{in } C([-d, 0]; L^2(\Omega)), \qquad U_n(0) \rightharpoonup U(0) \quad \textit{in } L^3(\mathbb{R}^3). \tag{4.8}$$

*The limit $U$ is a mild solution on $(-T_*, 0]$ with force $F$ and satisfies*

$$U \in C_b((-T_*, 0]; L^3(\mathbb{R}^3)), \qquad \|U\|_{L^5(\mathbb{R}^3 \times (-T_*,0))} \leq c_0/B, \qquad \sup_{-T_* < s \leq 0} \|U(s)\|_3 \leq CB.$$

*If $T_* < \infty$, then $U(s) \to g$ in $L^3$ as $s \downarrow -T_*$. If $T_* = \infty$, then $\|U(s)\|_3 \to 0$ as $s \to -\infty$. In both cases $\|g\|_3 \leq CK_0^{-1/4}B^{-2}$. At the observation time,*

$$\left| \int_{\mathbb{R}^3} (\nabla G_1)(-y) \times U(y, 0)\,\mathrm{d}y \right| \geq cB^{-2}. \tag{4.9}$$

*In particular $\operatorname{curl} U(s) \neq 0$ in spatial distributions for all $s$ sufficiently close to zero from below.*

*Proof.* Extend $U_n$ by zero outside $(-T_n, 0]$, and $F_n$ and $F$ by zero for positive times. Set $A_n = U_n \otimes U_n$. The $L^3$ norm at a fixed time and the space-time $L^5$ norm are invariant under this rescaling. Since $t_n < b_n$, the restart bound and the stopping rule give

$$\|g_n\|_3 \leq CK_0^{-1/4}B^{-2}, \qquad \|U_n\|_5 \leq \eta, \qquad \|A_n\|_{5/2} \leq \eta^2.$$

By weak compactness we may assume that $g_n \rightharpoonup g$ in $L^3$, $U_n \rightharpoonup U$ in $L^5$ and $A_n \rightharpoonup A$ in $L^{5/2}$. The latter two limits vanish outside $(-T_*, 0)$ almost everywhere, as seen by testing away from the endpoints. By scaling (3.10) restarted at $a_n$, for $-T_n < s \leq 0$ we have

$$U_n(s) = e^{(s+T_n)\Delta} g_n + (\mathcal{L}F_n)(s) - (\mathcal{N}A_n)(s). \tag{4.10}$$

In particular, heat contraction and Lemma 4.3 give a uniform bound $CB$ in $L_s^\infty L_y^3$ on these intervals.

Fix $0 < d < T_*$ and a bounded ball $\Omega$. Since $T_n > d$ eventually, (4.10) holds on $[-d, 0]$ for all large $n$. Its first term converges uniformly on $\overline{\Omega} \times [-d, 0]$ to

$$H_*(s) = \begin{cases} e^{(s+T_*)\Delta} g, & T_* < \infty, \\ 0, & T_* = \infty. \end{cases}$$

Indeed, if $T_* < \infty$, then $s + T_n$ ranges in a compact subinterval of $(0, \infty)$ for all large $n$. On this subinterval the map $(y, \tau) \mapsto G_\tau(y - \cdot)$ is continuous into $L^{3/2}$. For $y \in \overline{\Omega}$ the image is compact, so the pairings with $g_n - g$ tend to zero uniformly and $T_n$ can be replaced by $T_*$ in the pairing with $g$. If $T_* = \infty$, the bound $C(T_n - d)^{-1/2} \|g_n\|_3$ suffices. The other two terms on the right of (4.10) converge in $C([-d, 0]; L^2(\Omega))$ by Lemma 4.3. Thus $H_* + \mathcal{L}F - \mathcal{N}A$ represents the weak limit $U$ in the interior and defines its value at zero. With this representative the first convergence in (4.8) holds. In particular, on $D_d = \Omega \times (-d, 0)$ we have

$$\|A_n - U \otimes U\|_{L^1(D_d)} \leq \left( \|U_n\|_{L^2(D_d)} + \|U\|_{L^2(D_d)} \right) \|U_n - U\|_{L^2(D_d)} \longrightarrow 0.$$

Since $A_n \rightharpoonup A$ in $L^{5/2}$, exhaustion of $\mathbb{R}^3 \times (-T_*, 0)$ and the zero extensions identify $A = U \otimes U$ almost everywhere. We obtain the mild formula

$$U(s) = H_*(s) + (\mathcal{L}F)(s) - (\mathcal{N}(U \otimes U))(s), \qquad -T_* < s \leq 0.$$

The field $U$ is solenoidal by weak convergence. Approximating $F$ and $U \otimes U$ in their respective norms by smooth compactly supported fields yields the projected equation in distributions. Indeed, the convolutions converge by (4.6) and the projected sources converge in distributions by the boundedness of $\mathbb{P}$ on $L^{5/3}$ and $L^{5/2}$. To recover (1.1), the complementary projection gives $\nabla P = (I - \mathbb{P})(F - \operatorname{div}(U \otimes U))$. Thus we may take

$$P = \sum_{i,j} \mathcal{R}_i \mathcal{R}_j (U_i U_j) - (-\Delta)^{-1} \operatorname{div} F,$$

where $\mathcal{R}_i$ are the spatial Riesz transforms. The first term belongs to $L^{5/2}$ by the Riesz transform bound. The second lies in $L_s^{5/3} L_y^{15/4}$ by spatial fractional integration of order one, since $3/5 - 1/3 = 4/15$ [28].

Weak lower semicontinuity gives the $L^5$ bound for $U$ and the $L^3$ bound for $g$. By Lemma 4.3 the two potentials are continuous in $L^3$ and tend to zero at the lower end, since their source norms on $(-T_*, s)$ tend to zero. Heat continuity supplies the trace of $H_*$ in the finite case. The uniform $L^3$ bound and local strong convergence at zero imply the second convergence in (4.8) by density of smooth compactly supported tests in $L^{3/2}$. Since $(\nabla G_1)(-\cdot) \in L^{3/2}$, we conclude that

$$\mathcal{V}_{r_n}(u_n; t_n, x_n) = \int_{\mathbb{R}^3} (\nabla G_1)(-y) \times U_n(y, 0) \, \mathrm{d}y \longrightarrow \int_{\mathbb{R}^3} (\nabla G_1)(-y) \times U(y, 0) \, \mathrm{d}y.$$

The lower bound of Theorem 1.4 therefore gives (4.9). The pairing with $U(s)$ is continuous in $s$ and hence nonzero for times just below zero. At each such time, testing against spatial cutoffs of the Gaussian as in the proof of Theorem 1.4 rules out $\operatorname{curl} U(s) = 0$. $\square$

The trace in (4.9) corresponds to the observation times $t_n < 1$. It gives no trace at the singular time of the original solutions. On $\mathbb{R}^3 \times (-T_*, 0)$ the limit force has nonzero curl by (4.4), so no change of pressure can remove it from the limiting equation.

### 4.5 Circulation on a common family of shrinking circles

In cylindrical coordinates the Gaussian test is an average of signed circulations. Separate lower bounds for two such averages could arise from disjoint families of circles. To find a common family, we estimate the difference between the two velocity traces in $L^3$.

On $\mathcal{P} = (0, \infty) \times \mathbb{R}$ use the probability measure

$$\mathrm{d}\mu(\rho, \zeta) = 2\pi\rho(4\pi)^{-3/2} \exp\left(-(\rho^2 + \zeta^2)/4\right) \mathrm{d}\rho\, \mathrm{d}\zeta.$$

For an oriented unit vector $e$, let $\gamma_n^e(\rho, \zeta)$ denote the circle of radius $r_n\rho$ centered at $x_n + r_n\zeta e$ in the plane normal to $e$, oriented by the right-hand rule.

**Corollary 4.5** (Simultaneous circulation)**.** *Under the assumptions of Theorem 1.4, one can choose the observation parameters and pass to a subsequence so that the following holds. For some $e \in \{\pm\mathbf{e}_1, \pm\mathbf{e}_2, \pm\mathbf{e}_3\}$ and some compact set $E \subset \mathcal{P}$ with $\mu(E) \geq cB^{-9/2}$, we have, for all sufficiently large $n$ and every $(\rho, \zeta) \in E$,*

$$\min_{v \in \{u_n, z_n\}} \oint_{\gamma_n^e(\rho,\zeta)} v(x, t_n) \cdot \mathrm{d}x \geq cB^{-2}. \tag{4.11}$$

*Both circulations converge uniformly on $E$. The constants are absolute.*

*Proof.* Write $\mathcal{Z}_n = (\mathcal{L}F_n)(0)$, $Z = (\mathcal{L}F)(0)$ and $W = U(0)$ with the notation of Corollary 4.4. The change of variables in (1.3) gives $\mathcal{Z}_n(y) = r_n z_n(x_n + r_n y, t_n)$. By Lemma 4.3 and (4.8), $\mathcal{Z}_n \to Z$ and $U_n(0) \to W$ strongly in $L^2_{\mathrm{loc}}$. Together with the uniform $L^3$ bounds, this gives weak convergence of both traces in $L^3$. For

$$D(V) = \int_{\mathbb{R}^3} (\nabla G_1)(-y) \times V(y)\, \mathrm{d}y$$

we have $D(\mathcal{Z}_n) = \mathcal{V}_{r_n}(z_n; t_n, x_n)$. Since $D$ is a continuous linear map on $L^3$, (4.3a) gives $|D(Z)| \geq c_1 c_0^{3/2} B^{-2}$. The mild formula at zero and (4.6) give

$$\|W\|_3 + \|Z\|_3 \leq CB, \qquad \|W - Z\|_3 \leq C(K_0^{-1/4} + c_0^2)B^{-2}.$$

Indeed, the homogeneous term is bounded by $\|g\|_3$ when $T_* < \infty$ and is zero otherwise. The quadratic term is bounded by $C\,\|U\|_5^2$.

Choose a coordinate direction corresponding to a component of $D(Z)$ of greatest modulus and orient it so that $e \cdot D(Z) \geq |D(Z)|/\sqrt{3}$. Take a positively oriented orthonormal basis $(p, q, e)$ and put $a(\theta) = p\cos\theta + q\sin\theta$. For $V \in L^3(\mathbb{R}^3)$ define

$$\Gamma_e V(\rho, \zeta) = \rho \int_0^{2\pi} V(\rho a(\theta) + \zeta e) \cdot a'(\theta)\, \mathrm{d}\theta$$

for almost every $(\rho, \zeta)$ by Fubini's theorem. This defines an equivalence class of functions on $\mathcal{P}$ independently of the representative of $V$. For $j = 2, 3$, Jensen's inequality gives

$$|\Gamma_e V|^j \leq (2\pi)^{j-1} \rho^j \int_0^{2\pi} |V(\rho a(\theta) + \zeta e)|^j\, \mathrm{d}\theta.$$

Since $\rho^3 G_1(\rho a + \zeta e)$ is bounded, $\|\Gamma_e V\|_{L^3(\mu)} \leq C\,\|V\|_3$. The case $j = 2$ gives continuity from $L^2_{\mathrm{loc}}(\mathbb{R}^3)$ to $L^2_{\mathrm{loc}}(\mathcal{P}, \mu)$. As $(\nabla G_1)(-y) = yG_1(y)/2$ and $e \times y = \rho a'(\theta)$, the scalar triple product and the Jacobian $\rho$ give

$$e \cdot D(V) = \tfrac{1}{2} \int_{\mathcal{P}} \rho G_1(\rho a(0) + \zeta e)\, \Gamma_e V(\rho, \zeta)\, \mathrm{d}\rho\, \mathrm{d}\zeta = \frac{1}{4\pi} \int_{\mathcal{P}} \Gamma_e V\, \mathrm{d}\mu. \tag{4.12}$$

To compare the circulations on the same circles, set $m = \min\{\Gamma_e W, \Gamma_e Z\}$. The pointwise bound $m \geq \Gamma_e Z - |\Gamma_e(W - Z)|$ and (4.12) imply

$$
\begin{aligned}
\int m \, \mathrm{d}\mu &\geq 4\pi e \cdot D(Z) - \|\Gamma_e(W - Z)\|_{L^1(\mu)} \\
&\geq B^{-2}\bigl(4\pi c_1 c_0^{3/2}/\sqrt{3} - C(K_0^{-1/4} + c_0^2)\bigr).
\end{aligned}
$$

Here we used $\mu(\mathcal{P}) = 1$ and the $L^3$ bound for $\Gamma_e$. The constant $C$ is independent of $c_0, K_0$. Thus in the proof of Theorem 1.4 we can choose $c_0$ small and then $K_0$ large enough that the bracket is at least $2d_0$ for an absolute $d_0 > 0$.

Put $A = \{m \geq d_0 B^{-2}\}$. Since $\int_{\mathcal{P} \setminus A} m \, \mathrm{d}\mu \leq d_0 B^{-2}$ and $\|m\|_{L^3(\mu)} \leq C(\|W\|_3 + \|Z\|_3) \leq CB$, Hölder's inequality yields

$$
d_0 B^{-2} \leq \int_A m \, \mathrm{d}\mu \leq CB\mu(A)^{2/3}, \qquad \mu(A) \geq cB^{-9/2}.
$$

The local $L^2$ convergence of $U_n(0)$ and $\mathcal{Z}_n$ implies local $L^2(\mu)$ convergence of their circulations. By exhaustion of $\mathcal{P}$ we may pass to a common subsequence along which both circulations converge almost everywhere to $\Gamma_e W$ and $\Gamma_e Z$, respectively. Discarding the exceptional null set and applying Egorov's theorem and inner regularity gives uniform convergence on a compact $E \subset A$ with $\mu(E) \geq \mu(A)/2$. The two rescaled circulations are exactly the physical integrals in (4.11), since $\mathrm{d}x = r_n \, \mathrm{d}y$. Both therefore exceed $(d_0/2)B^{-2}$ throughout $E$ for all large $n$. $\square$

The compactness of $E$ bounds the physical radii above and below by positive multiples of $r_n$ along this subsequence. Corollary 4.5 selects the circles after passage to the limit. To prescribe a particular radius and height in advance we next use the geometry of the exterior flow.

# 5 Circulation and material stretching in the forced family

Throughout Sections 5 and 6 we consider a triple as in Hypothesis 1.1 on $\mathbb{R}^3$ at viscosity one. Each calculation uses a specific part of the local velocity field. The exterior profile determines the circulation, the traces on the axis determine one material trajectory, and the estimates on an inner annulus give the moving limit in Section 6. We state these three inputs separately. Theorem 1.4 requires none of them.

We use cylindrical coordinates $(r, \theta, z)$ centered at the terminal point, taken to be the origin, and write $\omega = \operatorname{curl} u$. In the remainder of the paper $D$ denotes a scaling exponent. Following [25, Sections 3 and 4], we fix $0 < h < 1/100$ and set

$$
\tau = 1 - t, \quad A = \tfrac{1}{2} + h, \quad D = \tfrac{1}{2} - h, \quad z = q^D \eta, \quad \tau = q(1 - \eta^2), \quad X = r^2/(2q). \tag{5.1}
$$

Let $d_\eta = 1 - \eta^2$ and $L_\eta = 1 - 2h\eta^2$. The map $\eta \mapsto \eta d_\eta^{-D}$ takes $(-1, 1)$ onto $\mathbb{R}$ and has derivative $L_\eta d_\eta^{-1-D} > 0$. Thus $z/\tau^D$ determines $\eta$ uniquely and $q = \tau/d_\eta$. In particular, $q$ is independent of $r$ at fixed $z, t$.

All local hypotheses below refer to a cylinder $|x| < r_0$, $0 < 1 - t < \tau_*$ for some $r_0, \tau_* > 0$. For the construction in [25, Proposition 10.1] one can choose this cylinder so that the final velocity agrees with the local velocity. The threshold $X_{\mathrm{ext}}$ specifies the heat exterior and $X_a$ is the inner edge of the annulus supporting the oscillatory corrections.

## 5.1 Circulation from the exterior heat profile

**Hypothesis 5.1** (Exterior profile)**.** For $X \geq X_{\mathrm{ext}} > 0$ in the cylinder, $u = u_\theta e_\theta$ with $C_e > 0$ and

$$u_\theta = C_e r^{-1-2h} H(4\tau/r^2), \quad H(Z) = \frac{1}{\Gamma(1+h)} \int_0^\infty e^{-v} v^h (1+Zv)^{-h} \, \mathrm{d}v. \tag{5.2}$$

The variable $s$ in [25, (10.7)] equals $r^2/2$. Substitution gives $C_e = 2^A c_\infty$ in (5.2), with the normalization of [25, Theorem 3.1(iii) and (A.32)]. Here $\Gamma$ denotes Euler's gamma function. We write $\mathcal{C}(r, z, t) = \oint u \cdot \, \mathrm{d}x$ for the circulation on the horizontal circle of radius $r$ at height $z$, oriented by the upward normal.

**Proposition 5.2** (Circulation and compensating vorticity)**.** *Assume Hypothesis 5.1. For $R > \sqrt{2X_{\mathrm{ext}}}$ put $C_R = 2\pi C_e R^{-2h} H(4/R^2)$. There exists $\tau_R > 0$ such that, for $0 < \tau < \tau_R$,*

$$\mathcal{C}(R\sqrt{\tau}, 0, 1-\tau) = C_R \tau^{-h}, \qquad C_R > 0. \tag{5.3}$$

*The axial vorticity $\omega_z = (\operatorname{curl} u) \cdot e_3$ is strictly negative in the heat exterior. Its integral over $R\sqrt{\tau} < r < 2R\sqrt{\tau}$ at height zero is $(C_{2R} - C_R)\tau^{-h} < 0$. Its mean on the disk $r < R\sqrt{\tau}$ at the same height is $C_R(\pi R^2)^{-1}\tau^{-1-h}$.*

*Proof.* At height zero we have $\eta = 0$ and $q = \tau$. With $\tau_R = \min\{1, \tau_*, r_0^2/(4R^2)\}$ and $0 < \tau < \tau_R$, the closed annulus in the statement lies in the cylinder and satisfies $X \geq R^2/2$. Evaluating $2\pi r u_\theta$ on its inner boundary gives (5.3). Positivity follows from the integral in (5.2).

The derivative of order $j$ in $Z$ of the integrand in (5.2) is bounded in absolute value by $C_{h,j} e^{-v} v^{h+j}$ for $Z \geq 0$. Differentiation therefore gives

$$hH(Z) + ZH'(Z) = \frac{h}{\Gamma(1+h)} \int_0^\infty e^{-v} v^h (1+Zv)^{-h-1} \, \mathrm{d}v > 0.$$

In the exterior the velocity is independent of $z$ and the sole vorticity component is

$$\omega_z = r^{-1} \partial_r (r u_\theta) = -2C_e r^{-2-2h} \left[hH(Z) + ZH'(Z)\right], \qquad Z = 4\tau/r^2. \tag{5.4}$$

By Stokes' theorem, the integral of $\omega_z$ over the annulus is the outer circulation minus the inner one. The same theorem on the disk gives the inner circulation, since the solution is smooth for $t < 1$. Division by the disk area $\pi R^2 \tau$ gives the asserted positive mean without any symmetry assumption in the interior. $\square$

**Three-dimensional integrability.** Fix $R > 0$ with $3R^2/8 > X_{\mathrm{ext}}$ and consider

$$\mathcal{A}_\tau = \{R\sqrt{\tau} \leq r \leq 2R\sqrt{\tau}, \ |z| \leq \tau^D/2\}.$$

As $q \geq \tau$, one has $|\eta| \leq 1/2$, whence $q \leq 4\tau/3$ and $X \geq 3R^2/8$. The set lies in the cylinder for all sufficiently small $\tau$. The functions $H$ and $hH + ZH'$ are continuous and strictly positive on $[1/R^2, 4/R^2]$. It follows that

$$|\mathcal{A}_\tau| = 3\pi R^2 \tau^{3/2-h}, \qquad |u| \asymp \tau^{-A}, \qquad |\omega| \asymp \tau^{-1-h}. \tag{5.5}$$

In particular, $\int_{\mathcal{A}_\tau} |\omega|^2 \, \mathrm{d}x \asymp \tau^{-1/2-3h}$ is integrable in time. For a finite exponent $p > 0$, the space-time integral of either $p$th power on the moving annuli is comparable near zero to the integral of $\tau^{3/2-h-p\alpha}$, with $\alpha = 1 + h$ for vorticity and $\alpha = A$ for velocity. The respective divergence ranges are

$$p \geq \frac{5/2-h}{1+h} \quad \text{for } |\omega|^p, \qquad p \geq \frac{5/2-h}{1/2+h} \quad \text{for } |u|^p.$$

The divergence is logarithmic at equality. Other parts of the flow may impose further restrictions.

## 5.2 Circulation under parabolic compression

Denote by $\mathcal{C}_\varepsilon$ the circulation for the velocity in (2.1). Changing variables in the line integral gives $\mathcal{C}_\varepsilon(\varepsilon r, \varepsilon z, 1 - \varepsilon^2\tau) = \mathcal{C}(r, z, 1 - \tau)$. The factor $\varepsilon^{-1}$ in the velocity cancels the factor $\varepsilon$ in the line element. In particular, for the radius and time range of Proposition 5.2,

$$\mathcal{C}_\varepsilon(\varepsilon R\sqrt{\tau}, 0, 1 - \varepsilon^2\tau) = C_R\tau^{-h}. \tag{5.6}$$

At fixed $\tau$ this circulation is independent of $\varepsilon$. For $\tau = \varepsilon^\beta$ with $\beta > 0$ and $\varepsilon$ sufficiently small it equals $C_R\varepsilon^{-\beta h}$ and the mean axial vorticity on the disk is $C_R(\pi R^2)^{-1}\varepsilon^{-2-\beta(1+h)}$.

**Corollary 5.3** (Order of the limits)**.** *Under Hypothesis 5.1, let $R$ be as in Proposition 5.2. For $0 < \varepsilon \leq 1$ and $0 < \sigma < 1$ put*

$$G(\varepsilon, \sigma) = \mathcal{C}_\varepsilon(R\sqrt{\sigma}, 0, 1 - \sigma), \qquad J(\varepsilon, \sigma) = \frac{G(\varepsilon, \sigma)}{1 + |G(\varepsilon, \sigma)|}.$$

*Then*

$$\lim_{\varepsilon\downarrow 0}\lim_{\sigma\downarrow 0} J(\varepsilon, \sigma) = 1, \qquad \lim_{\sigma\downarrow 0}\lim_{\varepsilon\downarrow 0} J(\varepsilon, \sigma) = 0.$$

*Proof.* For fixed $\varepsilon > 0$ and $0 < \sigma < \varepsilon^2\tau_R$, equation (5.6) with $\tau = \sigma/\varepsilon^2$ gives $G = C_R\varepsilon^{2h}\sigma^{-h}$. This tends to infinity as $\sigma \downarrow 0$. For fixed $\sigma > 0$ and $\varepsilon < \sqrt{\sigma}$, the profile time $s_\varepsilon(1 - \sigma) = 1 - \sigma/\varepsilon^2$ is negative. The extension by zero in Proposition 2.1 then gives $G = 0$, proving the second limit. $\square$

*Proof of Corollary 1.5.* Equations (2.2) and (2.7) give the norm limits, since $5/p - 3 > 0$. With $\tau = \tau_0\varepsilon_n^\beta$ we have $0 < \tau < \tau_R$, $r_n^\circ = \varepsilon_n R\sqrt{\tau}$ and $1 - t_n^\circ = \varepsilon_n^2\tau$. Formula (5.6) now gives (1.4). On the other hand, $\operatorname{supp} u_{\varepsilon_n}(t) \subset \varepsilon_n K$ for every $t < 1$. For any fixed $r > 0$ we have $\varepsilon_n \sup_{x\in K} |x| < r$ for all large $n$. The velocity then vanishes on the whole circle uniformly in time. $\square$

**Evolution of a material circle after observation.** Corollary 1.5 compares circles selected at different times in different flows. To measure the subsequent change in circulation along a single material loop, we fix $n$ and set

$$\tau_n = \tau_0\varepsilon_n^\beta, \qquad t_{n,\lambda} = t_n^\circ + \lambda(1 - t_n^\circ), \qquad 0 \leq \lambda < 1.$$

At time $t_{n,\lambda}$ the circle of radius $r_n^\circ$ at height zero has profile radius $r = R\sqrt{\tau_n}$ and profile time $s_{\varepsilon_n}(t_{n,\lambda}) = 1 - (1 - \lambda)\tau_n$. In these coordinates the circle stays in the cylinder and $X = R^2/[2(1 - \lambda)] > X_{\text{ext}}$. The profile velocity is tangent to the circle, with angular speed $u_\theta(r, 0, s_{\varepsilon_n}(t_{n,\lambda}))/r$ independent of the angle. Integrating this speed in profile time gives a rotation of the circle. By uniqueness of particle trajectories, the rotation describes exactly the motion of the particles selected at $t_n^\circ$. Evaluation of (5.2) at the fixed profile radius yields

$$\frac{\mathcal{C}_{\varepsilon_n}(r_n^\circ, 0, t_{n,\lambda})}{\mathcal{C}_{\varepsilon_n}(r_n^\circ, 0, t_n^\circ)} = \frac{H(4(1 - \lambda)/R^2)}{H(4/R^2)}. \tag{5.6a}$$

Differentiating (5.2) shows that $H' < 0$, and $H(0) = 1$. Thus the ratio increases to $1/H(4/R^2)$ as $\lambda \uparrow 1$. Since $4/R^2 < 2/X_{\text{ext}}$, this limit is bounded by $1/H(2/X_{\text{ext}})$, independently of $R$ and $n$. For $\beta > 0$ the divergence as $n \to \infty$ is therefore already present at the observation time.

The change along each of these circles can be computed from the viscous term alone. In the open heat exterior let $K(r, t) = u_\theta$ and $B = rK$, with $t$ denoting profile time. Differentiation under the integral in (5.2) gives

$$Z^2H'' + [1 + 2(1 + h)Z]H' + h(1 + h)H = 0.$$

Indeed the integral on the left has integrand

$$\frac{h}{\Gamma(1+h)}\,\partial_v\Big[e^{-v}v^{1+h}(1+Zv)^{-1-h}\Big]\,,$$

whose primitive vanishes at both endpoints. Since $Z_r = -2Z/r$ and $Z_t = -4/r^2$, we obtain

$$\begin{aligned} B_{rr} - r^{-1}B_r &= 4C_e r^{-2h-2}\big[Z^2H'' + 2(1+h)ZH' + h(1+h)H\big] \\ &= -4C_e r^{-2h-2}H' = B_t. \end{aligned}$$

The left side equals $r\partial_r\omega_z$ by (5.4). Division by $r$ yields $K_t = K_{rr} + r^{-1}K_r - r^{-2}K$, which is the vector heat equation for $u = Ke_\theta$. The convective term equals $-K^2e_r/r$. Consequently, on a neighborhood of each exterior circle, the momentum equation gives

$$f = \nabla\bigg(p - \int_{r_*}^{r} K(\rho,t)^2\,\frac{\mathrm{d}\rho}{\rho}\bigg)$$

for any fixed nearby radius $r_* > 0$ in that neighborhood. The potential is single-valued around the circle. Hence $\operatorname{curl} f = 0$ there and the force has zero line integral. Both properties are preserved by compression. For the specific pressure in [25, Theorem 3.1(iii), (3.5)], $f$ itself vanishes in the exterior. Under Hypothesis 5.1 alone the circulation $2\pi B$ changes in profile time at the rate

$$2\pi r\partial_r\omega_z = 2\pi B_t = -8\pi C_e r^{-2h-2}H'(4\tau/r^2) > 0.$$

In physical time the rate for the compressed loop is multiplied by $\varepsilon_n^{-2}$. The calculation uses only the fields near the circle and imposes no condition on the force in the interior of the disk.

**Stability under changes of the contour.** For a positive $2\pi$-periodic $C^1$ function $\rho$ taking values in $[R_1, R_2]$ with $R_1^2 > 2X_{\mathrm{ext}}$, $R_1 > 0$, take the horizontal polar graph $r = \varepsilon\sqrt{\tau}\,\rho(\theta)$ at height zero. At time $1 - \varepsilon^2\tau$ with $0 < \tau < \tau_{R_2}$ its circulation is

$$\mathcal{C}_{\varepsilon,\rho} = \tau^{-h}\,\frac{1}{2\pi}\int_0^{2\pi} C_{\rho(\theta)}\,\mathrm{d}\theta.$$

Indeed the radial part of the tangent is orthogonal to the velocity. By (5.4), $R \mapsto C_R$ is strictly decreasing. Thus $C_{R_2} \leq \tau^h\mathcal{C}_{\varepsilon,\rho} \leq C_{R_1}$. The normalized circulation is Lipschitz in the uniform norm of the radius function with constant $\max_{R\in[R_1,R_2]}|\partial_R C_R|$. This gives the contour estimate used in the numerical supplement.

**A spatial test at the parabolic scale.** The growth can also be detected by pairing the fields $W_\tau(y) = \sqrt{\tau}\,u(\sqrt{\tau}y, 1-\tau)$ with a fixed test function. Write $y_h = (y_1, y_2)$ and let $R$ be as in (5.5). Let $\psi(|y_h|, y_3)$ be smooth, nonnegative, nonzero and compactly supported in $R < |y_h| < 2R$, $|y_3| < 1$. For $\tau^h \leq 1/2$ its rescaled support lies in $\mathcal{A}_\tau$ since $\sqrt{\tau} = \tau^D\tau^h$. By (5.2), for all small $\tau$,

$$\langle W_\tau, \psi e_\theta\rangle = C_e\tau^{-h}\int_{\mathbb{R}^3} |y_h|^{-1-2h}H(4/|y_h|^2)\psi\,\mathrm{d}y.$$

The integral is strictly positive. The test $\psi e_\theta$ is solenoidal and has spatial integral zero by angular integration. Thus the pairing diverges even after subtraction of any constant vector depending on $\tau$. The resulting fields have no distributionally convergent subsequence on this annulus as $\tau \downarrow 0$.

### 5.3 One material path terminating at the event

**Hypothesis 5.4** (Axial traces)**.** Near the axis in the prescribed cylinder the velocity is smooth and axisymmetric for $t < 1$. For small $q$ its traces are

$$u_z(0, z, t) = q^{-A}(4\eta + j_0), \qquad \partial_r u_\theta(0, z, t) = q^{-1-h}\varphi_*(\eta)/C_*, \qquad 0 < j_0 \leq 1/20, \tag{5.7}$$

where $C_* > 0$ and $\varphi_*$ is smooth and positive.

In the rest of this paragraph equation numbers refer to [25]. Lemma 5.1 there gives $U_n(0, \eta) = \varphi_n(0, \eta) = 0$ for every $n \geq 1$. The cutoffs $\chi(c_n q)$ are independent of $r$. Consequently differentiating the streamfunction in (10.1) to obtain the axial component gives the terms $q^{-A+2nh}\chi(c_n q)U_n$ of (5.45), with no derivative of $\chi$. In the azimuthal sum (5.1), division by $r$ removes the factor $\sqrt{2X} = r/\sqrt{q}$, leaving the power $q^{-1-h}$ at order zero. The annular representatives in (9.21) vanish near the axis. Proposition 10.1 of that work transfers these identities to the localized field.

**Proposition 5.5** (Material deformation)**.** *Assume Hypothesis 5.4. Let $\eta_* \in (-1, 0)$ be the unique zero of $D\eta + (1 - \eta^2)(4\eta + j_0)$ there. Write $d_* = 1 - \eta_*^2$ and define*

$$z_*(t) = \eta_*(\tau/d_*)^D, \qquad \kappa = \frac{4d_*^2 + 2AD\eta_*^2}{1 - 2h\eta_*^2}, \qquad \gamma = d_*^{1+h}\varphi_*(\eta_*)/C_*.$$

*Then $(0, 0, z_*(t))$ is a fluid trajectory for $t$ sufficiently close to one. For $0 < \tau \leq \tau_0$ with $\tau_0$ sufficiently small, the derivative of the flow map at this particle from $1 - \tau_0$ to $1 - \tau$ is*

$$\begin{pmatrix} (\tau/\tau_0)^{\kappa/2}\mathsf{R}_\Theta^{(2)} & 0 \\ 0 & (\tau_0/\tau)^\kappa \end{pmatrix}, \qquad \Theta = \gamma(\tau^{-h} - \tau_0^{-h})/h, \tag{5.8}$$

*where $\mathsf{R}^{(2)}$ denotes planar rotation. Along the trajectory the ratio of the viscous term in the axial vorticity equation to the stretching term tends to $(1 + h - \kappa)/\kappa$.*

*Proof.* Since $d_\eta > 0$ for $-1 < \eta < 0$, the equation defining $\eta_*$ reduces to $F(\eta_*) = 0$, where

$$F(\eta) = D\eta/d_\eta + 4\eta + j_0.$$

Since $F'(\eta) = D(1 + \eta^2)/d_\eta^2 + 4 > 0$ and $F(-j_0/4) < 0 < F(0)$, there is exactly one such zero, with $|\eta_*| < j_0/4$. Along $z_*(t)$ we have $q = \tau/d_*$ and

$$\dot{z}_* = -D\eta_* q^{-A}/d_* = q^{-A}(4\eta_* + j_0).$$

The right side is the axial velocity by (5.7). The horizontal velocity vanishes on the axis by rotational symmetry, so this is a particle path.

To determine the deformation along the path, we differentiate (5.1) at fixed $t$. This gives $\partial_z q = 2\eta q^{1-D}/L_\eta$ and $\partial_z \eta = d_\eta q^{-D}/L_\eta$. Thus

$$\partial_z u_z = q^{-1}\frac{4d_\eta - 2A\eta(4\eta + j_0)}{L_\eta}.$$

Substitution of the root identity gives $\partial_z u_z = \kappa/\tau$ on the particle. The gradient there commutes with every rotation about the axis. Its mixed blocks vanish and its horizontal block is a linear combination of the identity and the planar rotation generator $J_2 = \left(\begin{smallmatrix} 0 & -1 \\ 1 & 0 \end{smallmatrix}\right)$. By incompressibility and the second identity of (5.7), this block is

$$-\frac{\kappa}{2\tau}I_2 + \gamma\tau^{-1-h}J_2.$$

Let $B(t) = \nabla u(0, 0, z_*(t), t)$ and let $\mathcal{D}(t)$ denote the derivative of the flow map at the initial particle position. It solves

$$\dot{\mathcal{D}} = B(t)\mathcal{D}, \qquad \mathcal{D}(1 - \tau_0) = I_3.$$

The matrices $B(t)$ commute at different times. Their integral is determined by

$$\int_{1-\tau_0}^{1-\tau} \frac{\mathrm{d}t}{1-t} = \log(\tau_0/\tau), \qquad \int_{1-\tau_0}^{1-\tau} (1-t)^{-1-h}\,\mathrm{d}t = \frac{\tau^{-h} - \tau_0^{-h}}{h}.$$

The exponential of $\int_{1-\tau_0}^{1-\tau} B(t)\,\mathrm{d}t$ therefore gives (5.8), with determinant one.

The skew part of the same gradient gives $\omega = 2\gamma\tau^{-1-h}e_3$ on the trajectory. With $D_t = \partial_t + u \cdot \nabla$, differentiation along the trajectory yields $D_t\omega_z = (1 + h)\omega_z/\tau$, whereas $(\omega \cdot \nabla)u_z = \kappa\omega_z/\tau$. The axial component of $D_t\omega = (\omega \cdot \nabla)u + \Delta\omega + \operatorname{curl} f$ now gives

$$\frac{\Delta\omega_z}{(\omega \cdot \nabla)u_z} = \frac{1 + h - \kappa}{\kappa} - \frac{\tau(\operatorname{curl} f)_z}{\kappa\omega_z}.$$

The last term is $O(\tau^{2+h})$ by smoothness of the force. The limit is negative since $|\eta_*| < 1/80$ implies $\kappa \geq 4(1 - 1/6400)^2 > 3.998$. $\square$

After compression the particle height is $\varepsilon z_*(s_\varepsilon(t))$. The flow maps at corresponding times are conjugate by spatial dilation, so their derivatives agree. The trajectory in (5.8) lies on the axis. The off-axis circles in (5.6) are prescribed at observation and then transported as in (5.6a).

### 5.4 Local decay of a representative of the force

Although the heat profile is prescribed only in the exterior, the identity $\operatorname{curl} f = 0$ there constrains the derivatives of the force at the terminal point. A change of pressure then gives a force estimate on a full neighborhood of that point, including the vortex interior.

**Proposition 5.6** (A force representative flat at the event)**.** *Assume Hypotheses 1.1 and 5.1. There exists a scalar* $\Psi \in C_c^\infty(\mathbb{R}^3 \times (0, \infty))$ *such that the triple*

$$(u, p^\sharp, f^\sharp) = (u, p - \Psi, f - \nabla\Psi)$$

*satisfies Hypothesis 1.1, and every space-time derivative of* $f^\sharp$*, including the derivative of order zero, vanishes at* $(0, 1)$*.*

*Let* $f_\varepsilon^\sharp$ *be the compression of this representative as in* (2.1)*. For* $C > 0$*,* $0 < \varepsilon \leq 1$ *and* $0 < \tau < 1$ *set*

$$Q_{\varepsilon,\tau}(C) = \{(x, t) : |x| \leq C\varepsilon\tau^D, \quad |1 - t| \leq C\varepsilon^2\tau\}.$$

*For each spatial multi-index* $\alpha$ *and integers* $j, m \geq 0$*, uniformly in* $\varepsilon$ *and for all sufficiently small* $\tau$*,*

$$\sup_{Q_{\varepsilon,\tau}(C)} |\partial_x^\alpha \partial_t^j f_\varepsilon^\sharp| \leq C_{\alpha,j,m,C}\,\varepsilon^{-3-|\alpha|-2j}\tau^m. \tag{5.9}$$

*In particular, for* $\tau_n = \tau_0\varepsilon_n^\beta$ *with* $\beta > 0$*, all these physical derivatives on* $Q_{\varepsilon_n,\tau_n}(C)$ *are* $O(\varepsilon_n^N)$ *for every* $N > 0$*. The same conclusion holds for* $\operatorname{curl} f_{\varepsilon_n}$ *and its derivatives, independently of the representative.*

*Proof.* For each fixed $R > \sqrt{2X_{\mathrm{ext}}}$ and all sufficiently small $\tau > 0$, the points $(R\sqrt{\tau}\, e_1, 1-\tau)$ lie in the open heat exterior. There $\operatorname{curl} f$ vanishes by the calculation following (5.6a). All its derivatives vanish at these points as well. Since $f$ is smooth across time one, passage to the limit gives the vanishing of every space-time derivative of $\operatorname{curl} f$ at $(0,1)$.

Choose $\chi \in C_c^\infty(\mathbb{R}^3 \times (0,\infty))$ equal to one near $(0,1)$ and put

$$\Psi(x,t) = \chi(x,t) \int_0^1 x \cdot f(ax,t)\,\mathrm{d}a.$$

On a neighborhood where $\chi = 1$, subtracting the gradient of this scalar from $f(x,t) = \int_0^1 \partial_a[af(ax,t)]\,\mathrm{d}a$ gives

$$f^\sharp(x,t) = \int_0^1 a\,(\operatorname{curl} f)(ax,t) \times x\,\mathrm{d}a.$$

The $i$th component of the integrand is $a\sum_k x_k(\partial_k f_i - \partial_i f_k)(ax,t)$. Differentiation under the integral now gives the claimed vanishing at $(0,1)$. Subtracting $\nabla\Psi$ from both sides of (1.1) preserves the velocity, and the new pressure and force retain compact spatial support. The time support of the new force is a compact subset of $(0,\infty)$.

For $(y,s) = (x/\varepsilon, s_\varepsilon(t))$, the chain rule gives

$$\partial_x^\alpha \partial_t^j f_\varepsilon^\sharp(x,t) = \varepsilon^{-3-|\alpha|-2j}(\partial_y^\alpha \partial_s^j f^\sharp)(y,s).$$

On $Q_{\varepsilon,\tau}(C)$ we have $|y| + |1-s| \le C(\tau^D + \tau) \le 2C\tau^D$. By Taylor's theorem, the last derivative on the right is bounded by $C_{\alpha,j,M}(|y| + |1-s|)^M$ near $(0,1)$ for every positive integer $M$. Taking $DM \ge m$ proves (5.9). Along the specified sequence, any $m$ with $\beta m \ge N + 3 + |\alpha| + 2j$ gives the asserted rate in $\varepsilon_n$. The curl estimate follows by differentiation and the identity $\operatorname{curl} f_\varepsilon^\sharp = \operatorname{curl} f_\varepsilon$. $\square$

The construction in [25, (9.20), Proposition 10.1 and Lemmas 10.2–10.3] controls the local residual to arbitrarily high order. Proposition 5.6 obtains (5.9) directly from the exterior velocity and smoothness of the force. In particular, if $C \ge \max\{1,R\}$, the material circle of (5.6a) stays in $Q_{\varepsilon_n,\tau_n}(C)$ throughout its remaining lifetime, since

$$\frac{r_n^\circ}{\varepsilon_n \tau_n^D} = R\tau_n^h, \qquad \frac{1 - t_{n,\lambda}}{\varepsilon_n^2 \tau_n} = 1 - \lambda.$$

For $\beta > 0$ the local bound thus holds all along that circle. The global supremum of the compressed force still grows as $\varepsilon_n^{-3}$ by (2.4) applied to $f^\sharp$.

## 6 An unforced limit inside the moving core

The spatial test in Section 5 detects velocity growth at length $\sqrt{\tau}$. We now follow a particle between the axis and the annulus of corrections. A limiting column determines its path on the scale $\sqrt{\tau}$. At a shorter length the first two spatial derivatives of the column give the leading velocity increment and its first correction. The momentum equation determines the corresponding pressure up to a function of time, which we fix by normalization at the particle.

### 6.1 The profile input on an inner annulus

We write $JY = (-Y_2, Y_1, 0)$, $\mathsf{R}_\theta = \exp(\theta J)$ and $r_Y = |Y_h|$ for $Y_h = (Y_1, Y_2)$. Let $\varphi$ and $U$ denote the regular factor in the leading azimuthal profile and the leading axial profile of [25, Section 4], respectively. Thus $E(X,\eta) = \sqrt{2X}\varphi(X,\eta)/C_*$. For $0 < R < \sqrt{2X_a}$ we set

$$b(R) = \varphi(R^2/2, 0)/C_*, \qquad g(R) = U(R^2/2, 0), \qquad V(Y) = b(r_Y)JY + g(r_Y)e_3. \tag{6.1}$$

**Hypothesis 6.1** (Inner annulus)**.** On each compact subinterval of $0 < X < X_a$ and for $\eta$ in a neighborhood of zero, the field is axisymmetric and

$$q^A(u_\theta, u_z) = (E, U)(X, \eta) + O(q^{2h}), \qquad q^A u_r = O(q^h)$$

as $q \downarrow 0$. The two profiles are smooth there. The estimates on the remainders hold after every fixed composition of $q\partial_q, \partial_X, \partial_\eta$.

For the base velocity, the estimate follows from [25, Proposition 5.5, (5.42)] by choosing $X_{\mathrm{lo}}$ strictly between zero and the left endpoint of the compact subinterval. The wave and mean corrections are supported in the active shell $X_a \le X \le X_b$. In particular, the radial primitive in [25, (8.4)] vanishes for $X < X_a$, since both the source below that radius and the cutoff multiplying the total integral are zero. The final velocity in [25, (9.21)] thus agrees with the base velocity on the subinterval. See also [25, Propositions 9.9 and 10.1]. All derivative bounds used below are local in $X$ away from the axis.

For a reference time $1 - \tau$ define

$$\delta = \tau^{h/2}, \qquad \ell = \sqrt{\tau}\,\delta, \qquad \mathcal{U}_\tau(Y, s) = \tau^A u(\sqrt{\tau}Y, 1 - \tau + \ell^2 s). \tag{6.2}$$

The remaining time at the observation point is $\tau(1 - \delta^2 s)$. Thus each fixed bounded interval of $s$ lies strictly before the endpoint for all sufficiently small $\tau$.

**Lemma 6.2** (Column approximation)**.** *Assume Hypothesis 6.1. For every compact subset of* $\{Y : 0 < r_Y < \sqrt{2X_a}\} \times \mathbb{R}$ *and every integer* $k \ge 0$*,*

$$\mathcal{U}_\tau = V + O_{C^k}(\delta^2) \tag{6.3}$$

*with derivatives in* $(Y, s)$.

*Proof.* Put $Q_0 = q/\tau$. The coordinate equations at the observation point become

$$Q_0(1 - \eta^2) = 1 - \delta^2 s, \qquad \eta = \delta^2 Y_3 Q_0^{-D}, \qquad X = r_Y^2/(2Q_0).$$

The Jacobian of the first two equations with respect to $(Q_0, \eta)$, with the right sides subtracted, is the identity at $(Q_0, \eta, \delta) = (1, 0, 0)$. The implicit function theorem and compactness give

$$Q_0 = 1 + O_{C^k}(\delta^2), \qquad \eta = O_{C^k}(\delta^2)$$

for each fixed $k$, by smooth dependence on $\delta^2$. The uniqueness in (5.1) identifies this branch with the profile coordinates. Thus $X$ stays in a compact subinterval of $(0, X_a)$.

In the chain rule, each derivative in $Y, s$ acting through $q$ is a bounded coefficient times $q\partial_q$, since the corresponding derivative of $\log Q_0$ is bounded. The coefficients for $\partial_X, \partial_\eta$ and all their fixed derivatives are bounded as well. After multiplication by $Q_0^{-A}$ the tangential and axial remainders in Hypothesis 6.1 are $O_{C^k}(\delta^4)$ and the radial term is $O_{C^k}(\delta^2)$. In the leading terms replacing $(Q_0, X, \eta)$ by $(1, r_Y^2/2, 0)$ costs $O_{C^k}(\delta^2)$. The angular basis is smooth on this set, proving (6.3). $\square$

We also need bounds on growing intervals. Suppose $r_Y$ belongs to a fixed compact subinterval of $(0, \sqrt{2X_a})$ and $|s|, |Y_3| \le M$, where $M = M(\delta) \ge 1$ and $\delta^2 M \to 0$. Then, with the derivatives still taken in $(Y, s)$,

$$\mathcal{U}_\tau - V = O_{C^k}(\delta^2 M), \qquad \mathcal{U}_\tau \cdot e_r = O_{C^k}(\delta^2). \tag{6.3a}$$

Indeed, $\sqrt{\tau}M = \tau^D \delta^2 M \to 0$, and the physical points remain in the profile cylinder. The implicit equations depend on $s, Y_3$ only through $\delta^2 s, \delta^2 Y_3$. These parameters tend uniformly to zero. Thus $|Q_0 - 1| + |\eta| \le$ $C\delta^2 M$, while every derivative of positive order $j$ in $s, Y_3$ is $O_j(\delta^{2j})$. The same chain rule as above gives the first bound of (6.3a). The radial component has no leading term, so its estimate involves only $q^h = O(\delta^2)$ and bounded coefficients. Both constants are independent of $M$ once $\delta^2 M$ is sufficiently small.

The normalized momentum equation is

$$\partial_s \mathcal{U}_\tau + \mathcal{U}_\tau \cdot \nabla_Y \mathcal{U}_\tau - \delta^2 \Delta_Y \mathcal{U}_\tau + \nabla_Y(\tau^{2A} p) = \tau^{3/2+2h} f,$$

where $p, f$ are evaluated at the arguments in (6.2). Indeed, multiplication by $\tau^A \ell^2$ gives the respective transport, diffusion and force factors

$$\ell^2 \tau^{-A}/\sqrt{\tau} = 1, \qquad \ell^2/\tau = \delta^2, \qquad \tau^A \ell^2 = \tau^{3/2+2h}.$$

The limiting column satisfies $(V \cdot \nabla)V = -r_Y b(r_Y)^2 e_r$, so its Euler pressure has radial derivative $r_Y b(r_Y)^2$. Spatial increments over length $\ell$ restore viscosity one in the moving frame.

## 6.2 Particle trajectories and the moving frame

Fix a compact interval $I \subset (0, \sqrt{2X_a})$ and $S > 0$. For $R \in I$ let

$$Y_\tau'(s) = \mathcal{U}_\tau(Y_\tau(s), s), \qquad Y_\tau(0) = Re_1, \qquad Y_0(s) = \mathsf{R}_{b(R)s} Re_1 + sg(R)e_3.$$

The dependence of $Y_\tau, Y_0$ on $R$ will be understood. The last curve solves $Y_0' = V(Y_0)$. For every fixed $k$,

$$\|Y_\tau - Y_0\|_{C^k(I \times [-S,S])} \leq C_{I,S,k} \delta^2.$$

Indeed, a slightly larger annulus and a bounded vertical interval contain the limiting trajectories at positive distance from the boundary. Up to the first exit in either time direction, (6.3) and Gronwall's inequality bound the distance between the two curves by $C_{I,S}\delta^2$, excluding such an exit. The first derivative with respect to $R$ solves $\partial_s \partial_R Y_\tau = \nabla \mathcal{U}_\tau(Y_\tau, s) \partial_R Y_\tau$ with initial value $e_1$. For each higher radial derivative the same linear operator acts on the highest derivative, and the source is a sum of products of lower derivatives of the path and spatial derivatives of the field. Comparing these equations with those for $Y_0$, induction and Gronwall give the claimed bound for radial derivatives. The differential equation then gives all mixed time derivatives by differentiation.

In physical coordinates put $t = 1 - \tau + \ell^2 s$ and $X_\tau(t) = \sqrt{\tau}\, Y_\tau(s)$. Since $\sqrt{\tau}/\ell^2 = \tau^{-A}$, one has $\dot{X}_\tau = u(X_\tau, t)$. Define

$$v_\tau(\xi, s) = \ell\,[u(X_\tau + \ell\xi, t) - u(X_\tau, t)], \tag{6.4}$$

$$\pi_\tau(\xi, s) = \ell^2[p(X_\tau + \ell\xi, t) - p(X_\tau, t)] + \ell^3 \ddot{X}_\tau(t) \cdot \xi. \tag{6.5}$$

Dots denote physical time derivatives. The last term of (6.5) compensates for the acceleration of the particle. Indeed, at fixed $\xi$ one has

$$\partial_s v_\tau = \ell^3 \big(\partial_t u + \dot{X}_\tau \cdot \nabla u - \ddot{X}_\tau\big), \qquad v_\tau \cdot \nabla_\xi v_\tau = \ell^3 (u - \dot{X}_\tau) \cdot \nabla u,$$

with $u$ evaluated at $(X_\tau + \ell\xi, t)$. Since $\nabla_\xi \pi_\tau = \ell^3(\nabla p + \ddot{X}_\tau)$, the acceleration cancels, giving

$$\partial_s v_\tau + v_\tau \cdot \nabla v_\tau - \Delta v_\tau + \nabla \pi_\tau = \ell^3 f(X_\tau + \ell\xi, t), \qquad \operatorname{div} v_\tau = 0. \tag{6.6}$$

On the chosen set, $X_\tau(t(s))$ and its derivatives of each fixed order in $(R, s)$ are $O(\sqrt{\tau})$. Each derivative in $\xi$ on the force introduces a factor $\ell$. Smoothness of $f$ thus gives $O_{C^k}(\ell^3)$ for the right side, locally in $\xi$ and uniformly in $R \in I$.

**Theorem 6.3** (Affine limit and first correction)**.** *Assume Hypothesis 6.1. For the particles above write $b = b(R)$, $c = Rb'(R)$ and $d = g'(R)$. Define*

$$A_0 = \begin{pmatrix} 0 & -b & 0 \\ b+c & 0 & 0 \\ d & 0 & 0 \end{pmatrix}, \quad O(s) = \mathsf{R}_{bs}, \quad A(s) = O(s)A_0O(s)^T. \tag{6.7}$$

*For $Y = (x, y, z)^T$ in the rotating basis put*

$$W(Y) = \begin{pmatrix} -b'xy \\ (b' + Rb''/2)x^2 + b'y^2/2 \\ (g''x^2 + dy^2/R)/2 \end{pmatrix}. \tag{6.8}$$

*All coefficients are evaluated at $R$. Then*

$$\begin{align}
v_\tau(\xi, s) &= A(s)\xi + \delta\, O(s)W(O(s)^T\xi) + O(\delta^2), \tag{6.9}\\
\pi_\tau(\xi, s) &= P_0(O^T\xi) + \delta P_1(O^T\xi) + O(\delta^2), \tag{6.10}\\
P_0(Y) &= \tfrac{1}{2}b(b+2c)x^2 + \tfrac{1}{2}b^2y^2, \notag\\
P_1(Y) &= \tfrac{1}{3}[2bb' + R((b')^2 + bb'')]x^3 + bb'xy^2 \notag\\
&\qquad + (3b' + Rb'')y + (g'' + d/R)z. \notag
\end{align}$$

*For every $S, L > 0$ and integer $k \geq 0$ both remainders are bounded by $C_{I,S,L,k}\delta^2$ in $C^k$ jointly in $(R, s, \xi)$ on $I \times [-S, S] \times \{|\xi| \leq L\}$. The leading pair solves the unforced Navier–Stokes equations on all space and time, with vorticity $O(s)(0, -d, 2b + c)^T$.*

*Proof.* The identity $\ell\tau^{-A} = \delta^{-1}$ expresses the centered velocity as a difference quotient,

$$v_\tau(\xi, s) = \frac{\mathcal{U}_\tau(Y_\tau + \delta\xi, s) - \mathcal{U}_\tau(Y_\tau, s)}{\delta}. \tag{6.11}$$

For small $\delta$ all the segments $Y_\tau + \alpha\delta\xi$, $0 \leq \alpha \leq 1$, remain in the enlarged region used for the trajectories. There

$$v_\tau = \int_0^1 \nabla\mathcal{U}_\tau(Y_\tau + \alpha\delta\xi, s)\xi \,\mathrm{d}\alpha.$$

This form preserves the full order of the error in (6.3). By that estimate and the trajectory bound, replacing $\mathcal{U}_\tau, Y_\tau$ by $V, Y_0$ in the integral costs $O_{C^k}(\delta^2)$ jointly in $(R, s, \xi)$. Taylor expansion of $\nabla V$ at $Y_0$ gives

$$v_\tau = \nabla V(Y_0)\xi + \tfrac{1}{2}\delta\, \nabla^2 V(Y_0)[\xi, \xi] + O_{C^k}(\delta^2).$$

The differentiated integral remainders are controlled by the preceding estimates through order $k + 3$. By rotational covariance and independence of height, it suffices to compute the spatial derivatives at $Re_1$. For $Y = O(s)^T\xi = (x, y, z)^T$ we have

$$r_{Re_1+\delta Y} = R + \delta x + \frac{\delta^2y^2}{2R} + O_{C^k}(\delta^3),$$

uniformly since $\min I > 0$. Substitution in (6.1) gives the matrix (6.7) and the quadratic polynomial (6.8), proving (6.9).

To identify the two pressure coefficients, we evaluate the momentum equation in the rotating basis. Since $O' = bJO$,

$$O^T(A' + A^2)O = b[J, A_0] + A_0^2 = \operatorname{diag}(-b^2 - 2bc, -b^2, 0), \qquad \operatorname{tr} A_0 = 0. \tag{6.12}$$

The diagonal matrix is $-\nabla^2 P_0$. Thus the leading pair satisfies the unforced equations, and taking the curl gives the stated vorticity. At order $\delta$, differentiating $O(s)W(O(s)^T\xi)$ at fixed $\xi$ contributes $bJW - b(JY \cdot \nabla)W$ in the rotating basis. The two transport terms contribute $A_0W + (A_0Y \cdot \nabla)W$. Together these terms give the balance

$$(A_0 + bJ)W + \big((A_0 - bJ)Y \cdot \nabla\big)W - \Delta W + \nabla P_1 = 0. \tag{6.13}$$

Indeed, $A_0 - bJ = (0, c, d)^T \otimes e_1$, $\operatorname{div} W = 0$, and the first two terms of (6.13) sum to the vector with entries

$$-[2bb' + R((b')^2 + bb'')]x^2 - bb'y^2, \quad -2bb'xy, \quad 0.$$

Moreover, $\Delta W = (0, 3b' + Rb'', g'' + d/R)^T$. The gradient of the cubic part of $P_1$ cancels the displayed quadratic vector, and the gradient of its linear part equals $\Delta W$. This proves (6.13).

It remains to control the pressure determined by (6.5). Let $E_\tau = \pi_\tau - P_0(O^T\xi) - \delta P_1(O^T\xi)$. Inserting (6.9) into (6.6) and using (6.12) and (6.13) cancels the terms of orders one and $\delta$. The self-interaction of the quadratic correction carries a factor $\delta^2$, the velocity remainder is $O_{C^{k+2}}(\delta^2)$ and the force is $O_{C^k}(\ell^3)$ with $\ell^3 = o(\delta^2)$. Hence $\nabla_\xi E_\tau = O_{C^k}(\delta^2)$. All three pressure terms vanish at $\xi = 0$ for every $(R, s)$. Consequently the identity

$$E_\tau(\xi, s) = \int_0^1 \nabla_\xi E_\tau(\alpha\xi, s) \cdot \xi \, \mathrm{d}\alpha$$

yields the same bound for $E_\tau$, including derivatives taken solely in $R$ and $s$. $\square$

## 6.3 Nondegeneracy and the choice of length

Theorem 6.3 permits some of the coefficients to vanish. We now verify that the first correction and its viscous contribution are nonzero for the profiles in [25, (4.8)–(4.13), Lemma A.5 and (B.1)–(B.3)]. The functions $\varphi, U$ are smooth up to $X = 0$, and at $(X, \eta) = (0, 0)$ we have

$$\varphi = 1, \quad \partial_\eta \log \varphi = -\frac{\Lambda j_0}{j_0^2 + \sigma_*^2}, \quad U = j_0, \quad U_\eta = 4, \quad \Pi_\eta = 0.$$

Here $\Lambda \geq 1$, $\sigma_* > 0$ and $0 < j_0 \leq 1/20$ are the profile parameters and $\Pi(0, \eta)$ is even. The logarithmic radial derivative $X\partial_X$ annihilates $U$ and $\Pi$ at the axis. In the notation of [25, (4.8)], $X\partial_X \log(\sqrt{2X}E) = 1 + X\partial_X \log \varphi$ tends to 1, and the radial average $X^{-1}\int_0^X U(w, \eta) \, \mathrm{d}w$ tends to $U(0, \eta)$ with its $\eta$-derivative. Thus the three coefficients denoted there by $l, W, H_c$ have the values $1, 1 - U_\eta = -3, U = j_0$ at $(0, 0)$. Here $(\log E)_\eta$ extends as $(\log \varphi)_\eta$. The source equations and the stress-free inner balance, respectively (4.9) and (4.13) of that work, now give

$$\begin{aligned}
S_q &= 3 - h - j_0 \partial_\eta \log \varphi = 3 - h + \frac{\Lambda j_0^2}{j_0^2 + \sigma_*^2} > 0, & -4\varphi_X &= S_q, \\
S_n &= -Aj_0 - j_0 U_\eta - \Pi_\eta = -(A + 4)j_0, & -2U_X &= S_n.
\end{aligned}$$

Since $X = R^2/2$ at $\eta = 0$, Taylor expansion gives

$$b = C_*^{-1} + O(R^2), \quad c = -\frac{S_q}{4C_*}R^2 + O(R^4), \quad d = \frac{(A + 4)j_0}{2}R + O(R^3). \tag{6.14}$$

For all sufficiently small fixed $R > 0$ the axial vorticity $2b + c$ is positive, $c < 0$ and $d > 0$. The third component of the velocity correction at $(\xi, s) = (e_2, 0)$ is $d/(2R)$. Its Laplacian has third component $g'' + d/R \to (A + 4)j_0$ as $R \downarrow 0$. This verifies both the presence of the order-$\delta$ term and a nonzero viscous contribution. The radius is chosen first and held in a compact interval away from zero in Theorem 6.3.

For the limiting velocity the particle map from $s = 0$ is

$$\Phi(s) = O(s)(I_3 + sN), \qquad N = A_0 - bJ, \quad N^2 = 0.$$

Direct differentiation gives $\Phi' = A\Phi$ and $\det \Phi = 1$. The vorticity rotates at constant length, while $|\Phi(s)e_1| = \sqrt{1 + s^2(c^2 + d^2)}$. Equation (5.8) concerns a different trajectory and a different time interval.

At a fixed $R$ with $A_0 \neq 0$, we may use the same reference particle and a different parabolic length $a_\tau > 0$. With $m_\tau = a_\tau/\ell$, the new centered velocity is $m_\tau v_\tau(m_\tau \xi, m_\tau^2 s)$ wherever both sides are defined. Since $\nabla W(0) = 0$, its gradient at $(0, 0)$ is $m_\tau^2(A_0 + O(\delta^2))$. Hence a finite nonzero limiting gradient requires $a_\tau \asymp \ell$. If $m_\tau \to 0$, the centered fields tend locally to zero, with the pressure given by $m_\tau^2 \pi_\tau(m_\tau \xi, m_\tau^2 s)$. If $m_\tau \to \infty$, boundedness of the gradient already fails at the reference point.

### 6.4 Returning to the vanishing-force sequence

For any sequences $\varepsilon_n, \tau_n \downarrow 0$ define

$$t_n = 1 - \varepsilon_n^2 \tau_n, \qquad L_n = \varepsilon_n \tau_n^{(1+h)/2}, \qquad X_n(t) = \varepsilon_n X_{\tau_n}(s_{\varepsilon_n}(t)). \tag{6.15}$$

At $t = t_n + L_n^2 s$ one has $s_{\varepsilon_n}(t) = 1 - \tau_n + \ell_n^2 s$, with $\ell_n = \tau_n^{(1+h)/2}$. Moreover $\dot{X}_n = \varepsilon_n^{-1} \dot{X}_{\tau_n}$ and $\ddot{X}_n = \varepsilon_n^{-3} \ddot{X}_{\tau_n}$ at the corresponding times. Substitution of (2.1) shows that the velocity and pressure centered on $X_n$ with length $L_n$ are exactly (6.4)–(6.5) at parameter $\tau_n$. In particular the transformed force equals $\ell_n^3 f(X_{\tau_n} + \ell_n \xi, s_{\varepsilon_n}(t))$ and vanishes smoothly on compact sets even though (2.4) diverges.

Under the additional assumption of Hypothesis 5.1, Proposition 5.6 gives a stronger estimate for the representative $f^\sharp$. On the compact sets in Theorem 6.3, the spatial and temporal distances of its arguments from $(0, 1)$ are $O(\sqrt{\tau_n})$ and $O(\tau_n)$, respectively. All their derivatives of fixed order in $(R, s, \xi)$ are bounded there. Taylor's estimate in the proof of Proposition 5.6, taken to order $2m$, and the chain rule therefore bound the transformed force in $C^k$ by $O(\ell_n^3 \tau_n^m)$ for every integer $m \geq 0$. This bound is independent of the relative rates of $\varepsilon_n$ and $\tau_n$ because the compression cancels exactly in the moving frame. The same momentum argument gives (6.10) for the adjusted pressure.

The terminal time in this frame is $s = \tau_n^{-h} \to \infty$. The limit is defined for all finite rescaled times. Whenever $A_0 \neq 0$ it has infinite kinetic energy, since for each $s$ and $L > 0$

$$\int_{|\xi|<L} |A(s)\xi|^2 \, \mathrm{d}\xi = \frac{4\pi}{15} L^5 \operatorname{tr}(A_0^T A_0).$$

## 7 Local matching by global unforced solutions

The coefficients through order $\delta$ in Theorem 6.3 depend only on $b, g$ and their first two derivatives. We show that, for arbitrary smooth $b, g$, a single globally regular unforced flow at each scale realizes these coefficients along a whole interval of particle paths. Agreement of the two expansions to this order is therefore compatible with global regularity. The construction is independent of Hypothesis 6.1.

**Theorem 7.1** (Simultaneous realization on an annulus)**.** *Let $I \subset (0, \infty)$ be a compact interval and let $b, g$ be smooth real functions on a neighborhood of $I$. At each $R \in I$ form $A, O, W, P_0, P_1$ as in* (6.7)*,* (6.8) *and (6.10). Fix $S > 0$. There is a family $(v^\delta, p^\delta)_{0<\delta\leq 1}$ of smooth unforced solutions of viscosity one on $\mathbb{R}^3 \times [-S, \infty)$, with solenoidal initial data in $C_c^\infty(\mathbb{R}^3)$, having the following property.*

*For $R \in I$ let $x = x_{\delta,R}$ solve*

$$x'(s) = v^\delta(x(s), s), \qquad x(0) = \delta^{-1} R e_1.$$

*With $Z = O(s)^T \xi$ and $x = x(s)$ in the formulas below, we have*

$$v^\delta(x + \xi, s) - v^\delta(x, s) = A(s)\xi + \delta O(s) W(Z) + O(\delta^2), \tag{7.1}$$

$$p^\delta(x + \xi, s) - p^\delta(x, s) + x''(s) \cdot \xi = P_0(Z) + \delta P_1(Z) + O(\delta^2). \tag{7.2}$$

*For every $L > 0$ and integer $k \geq 0$, both remainders are bounded by $C_{I,b,g,S,L,k}\delta^2$ in $C^k$ jointly in $(R, s, \xi)$ on*

$$I \times [-S, S] \times \{\xi \in \mathbb{R}^3 : |\xi| \leq L\}$$

*as $\delta \downarrow 0$. The initial data may depend on $S$ and $\delta$. Each solution has finite kinetic energy.*

Two parameters enter the proof. In the column variables $Y = \delta x$, the viscosity is $\mu = \delta^2$. The vertical cutoff varies on a length $\lambda^{-1}$. On the interval $[-S, S]$ we prove estimates of order $\delta^2 + \sqrt{\lambda}$, uniformly in both parameters. Global continuation requires a separate smallness condition on $\lambda$ for each fixed $\delta$. The same choice of $\lambda$ will work for all $R \in I$ and all fixed derivative orders in the limit $\delta \downarrow 0$.

## 7.1 Heat evolution and divergence-free localization

Choose $b_0, g_0 \in C_c^\infty((0, \infty))$ agreeing with $b, g$ on an open interval containing $I$. By subtracting from $g_0$ a multiple of a bump of weighted integral one outside that interval we can impose

$$\int_0^\infty r g_0(r) \, \mathrm{d}r = 0.$$

All constants below may depend on the fixed extensions and cutoffs. Write $Y = (Y_h, z)$ and $r = |Y_h|$. In this section we use the globally smooth stationary column

$$V(Y) = b_0(r) J Y + g_0(r) e_3.$$

It agrees with the prescribed column near $I$ and has bounded derivatives of every order. Let $B, G$ solve the radial heat equations in dimensions four and two, respectively,

$$B_s = \mu(B_{rr} + 3B_r/r), \qquad G_s = \mu(G_{rr} + G_r/r), \qquad (B, G)|_{s=-S} = (b_0, g_0). \tag{7.3}$$

Define

$$\begin{aligned} V_\delta(Y, s) &= B(r, s) J Y + G(r, s) e_3, \\ \Pi(r, s) &= -\int_r^\infty a B(a, s)^2 \, \mathrm{d}a, \qquad H_c(r, s) = r^{-1} \int_0^r a G(a, s) \, \mathrm{d}a. \end{aligned} \tag{7.4}$$

The field $V_\delta$ is divergence free and independent of $z$. Its advective derivative is $-rB^2 e_r$, and its horizontal vector Laplacian in the angular component is $(rB_{rr} + 3B_r)e_\theta$. Since $\Pi_r = rB^2$, the pair $(V_\delta, \Pi)$ solves the unforced equations with viscosity $\mu$.

To check the radial correction, evolve $H_c(r, -S)e_r$ by the horizontal vector heat equation. These data are smooth and compactly supported since $g_0$ vanishes near the axis and its weighted integral is zero. Orthogonal covariance of the heat kernel preserves the radial form, and commutation of divergence with the semigroup gives divergence $G$. For a radial vector $ae_r$ this prescribes $(ra)_r = rG$. Smoothness at the axis determines the integration constant, so $a = H_c$ and

$$(H_c)_s = \mu\big((H_c)_{rr} + r^{-1}(H_c)_r - r^{-2}H_c\big).$$

For later use we record how the estimates depend on $S$. Fix $M > 0$ and assume $2\mu S \leq M$. The fields $H_c e_r$ and $V_\delta$ have uniform horizontal Schwartz bounds for $|s| \leq S$. In fact, the heat times $\mu(s + S)$ lie in $[0, M]$, so the bounds follow by moving derivatives onto the initial data and using the Gaussian moment estimates. Each field $a$ satisfies $\partial_s^j a = \mu^j \Delta_h^j a$. The same bounds hold for $B$ restricted to a horizontal plane in $\mathbb{R}^4$. For $\Pi$ and its time derivatives, the tail integral in (7.4) gives rapid decay, and $\nabla_h \Pi = B^2 Y_h$ controls all positive spatial orders, including at the axis.

Set $\Pi_0 = \Pi(\cdot, -S)$. For every fixed $j \geq 0$, with norms in $(Y, s)$ on $\mathbb{R}^3 \times [-S, S]$,

$$\|V_\delta - V\|_{C^j} + \|\nabla\Pi - \nabla\Pi_0\|_{C^j} \leq C_{j,M}\delta^2(1 + S). \tag{7.5}$$

Indeed, for each heat profile with initial value $a_0$, the identity $e^{\mu t\Delta}a_0 - a_0 = \mu \int_0^t e^{\mu\sigma\Delta}\Delta a_0 \, \mathrm{d}\sigma$ gives a factor $\mu t \leq 2\delta^2 S$ at time $t = s + S$. Each positive time derivative contains at least one factor $\mu$. Applying the product rule to $B^2 Y_h$ gives the asserted pressure estimate.

Take $\chi \in C_c^\infty(\mathbb{R})$ equal to one on $[-1, 1]$. In the following formulas $\chi$ and its derivatives are evaluated at $\lambda z$. Set

$$V^{\mathrm{app}} = -\lambda\chi' H_c e_r + \chi r B e_\theta + \chi G e_3, \qquad \Pi^{\mathrm{app}} = \chi^2 \Pi. \tag{7.6}$$

The horizontal divergence of the radial correction is $-\lambda\chi' G$, which cancels $\partial_z(\chi G)$. The initial velocity is compactly supported in all three variables. To estimate the cost of localization, define

$$\mathcal{R} = \partial_s V^{\mathrm{app}} + V^{\mathrm{app}} \cdot \nabla V^{\mathrm{app}} - \mu\Delta V^{\mathrm{app}} + \nabla\Pi^{\mathrm{app}}.$$

Time differentiation cancels horizontal diffusion in each component. For an axisymmetric field with components $(a, d, c)$ in the $(e_r, e_\theta, e_3)$ frame, the convective derivative has components

$$(a\partial_r + c\partial_z)(a, d, c) + r^{-1}(-d^2, ad, 0).$$

Here $-d^2/r = -\chi^2 r B^2$ cancels the radial pressure derivative. In the angular equation use $(\partial_r + 1/r)(rB) = 2B + rB_r$, and in the vertical equation use $\partial_z(\chi^2\Pi) = 2\lambda\chi\chi'\Pi$. Including $-\mu\partial_z^2 V^{\mathrm{app}}$ gives

$$\begin{aligned}
\mathcal{R}_r &= \lambda^2[(\chi')^2 H_c \partial_r H_c - \chi\chi'' G H_c] + \mu\lambda^3\chi''' H_c, \\
\mathcal{R}_\theta &= \lambda\chi\chi'[GrB - H_c(2B + rB_r)] - \mu\lambda^2\chi'' rB, \\
\mathcal{R}_z &= \lambda\chi\chi'[G^2 - H_c G_r + 2\Pi] - \mu\lambda^2\chi'' G.
\end{aligned} \tag{7.7}$$

For nonnegative integers $j, m$, $0 < \lambda, \delta \leq 1$ and $2\mu S \leq M$, we obtain

$$\sup_{|s| \leq S} \left( \lambda^{-1/2} \left\| \partial_s^j \mathcal{R}(s) \right\|_{H^m(\mathbb{R}^3)} + \left\| \partial_s^j V^{\mathrm{app}}(s) \right\|_{W^{m+1,\infty}} \right) \leq C_{j,m,M}. \tag{7.8}$$

Indeed, every residual term contains a factor $\lambda$. Its vertical $L^2$ norm costs $\lambda^{-1/2}$ and each vertical derivative gains another factor $\lambda$. At the axis $H_c/r = \int_0^1 aG(ar, s) \, \mathrm{d}a$ is smooth as a function of $Y_h$. The radial and angular components in (7.7) therefore define smooth Cartesian vectors there. The horizontal bounds established above apply to each product.

## 7.2 Stability on a fixed time interval

**Lemma 7.2** (Uniform estimates for the localized column)**.** *Fix an integer $m \ge 5$ and $S > 0$. For $0 < \delta \le 1$ and $\lambda$ sufficiently small depending only on $m, S$ and the fixed profiles and cutoffs, the unforced solution $(U, P)$ of viscosity $\mu$ starting from $V^{\mathrm{app}}(-S)$ is smooth through $s = S$. Set $w = U - V^{\mathrm{app}}$ and $q = P - \Pi^{\mathrm{app}}$. For every integer $j \ge 0$ with $m - 2j \ge 3$,*

$$\sup_{|s| \le S} \left( \left\| \partial_s^j w \right\|_{H^{m-2j}} + \left\| \partial_s^j \nabla q \right\|_{H^{m-2j-1}} \right) \le C_{m,S} \sqrt{\lambda}.$$

*Proof.* For fixed $\mu > 0$, the local theory and continuation in $H^m$ follow by contraction in $C_s H^m$. The space $H^m$ is an algebra and the differentiated projected heat operator has norm at most $C(\mu t)^{-1/2}$ on $H^m$. Thus the lifespan has a positive lower bound in terms of $\mu$ and the initial $H^m$ norm. Higher regularity persists on the interval of existence by differentiated energy estimates [16, 7]. We estimate the difference for $2\mu S \le M$, keeping the constants independent of $\mu$ and $S$ for fixed $M$. For a fixed interval we may take $M = 2S$.

Subtraction gives

$$\partial_s w + V^{\mathrm{app}} \cdot \nabla w + w \cdot \nabla V^{\mathrm{app}} + w \cdot \nabla w - \mu \Delta w + \nabla q = -\mathcal{R}, \qquad w(-S) = 0.$$

Set $Y_m = \|w\|_{H^m}$, using the sum of squares of all derivatives of order at most $m$ for the squared norm. Apply $\partial^\alpha$, $|\alpha| \le m$, and test by $\partial^\alpha w$. Incompressibility eliminates the pressure and the terms transporting $\partial^\alpha w$. Each term in the commutator with $V^{\mathrm{app}}$ contains $\partial^\beta V^{\mathrm{app}} \cdot \nabla \partial^{\alpha-\beta} w$ with $|\beta| \ge 1$, leaving at most $m$ derivatives on $w$. Equation (7.8) controls the first factor in $L^\infty$ and gives $\|w \cdot \nabla V^{\mathrm{app}}\|_{H^m} \le C_{m,M} Y_m$. In the quadratic commutator both factors carry at least one derivative. One carries at most $\lfloor (m+1)/2 \rfloor \le m - 2$ derivatives and can be placed in $L^\infty$ by Sobolev embedding. The other is bounded in $L^2$ by $Y_m$. Summation yields

$$\tfrac{1}{2} (Y_m^2)' + \mu \|\nabla w\|_{H^m}^2 \le C_{m,M} (Y_m^2 + Y_m^3 + \sqrt{\lambda}\, Y_m). \tag{7.9}$$

While $Y_m \le 1$, the function $y_\rho = (Y_m^2 + \rho^2)^{1/2}$ satisfies $y_\rho' \le C_{m,M} (y_\rho + \sqrt{\lambda})$. Since $y_\rho(-S) = \rho$, integration and passage to the limit $\rho \downarrow 0$ yield

$$Y_m(s) \le \sqrt{\lambda} \left( e^{C_{m,M}(s+S)} - 1 \right).$$

Choose $\lambda$ so that the right-hand side at $s = S$ is less than $1/2$. By continuity $Y_m$ cannot reach one. For each fixed $\lambda$, $V^{\mathrm{app}}$ is bounded in $H^m$ throughout $[-S, S]$. The continuation criterion therefore extends $U$ through $S$.

To recover the pressure and time derivatives, write

$$F = \mathcal{R} + V^{\mathrm{app}} \cdot \nabla w + w \cdot \nabla V^{\mathrm{app}} + w \cdot \nabla w.$$

The two projections of the difference equation give

$$\nabla q = -(\mathrm{Id} - \mathbb{P})F, \qquad \partial_s w = \mu \Delta w - \mathbb{P}F. \tag{7.10}$$

The first identity uses the whole-space pressure gradient and the fact that $\nabla \Pi^{\mathrm{app}}$ is a gradient in $L^2$. Assume the velocity estimate through order $j$ and write $d = m - 2j \ge 3$. Every time derivative of $w$ of order at most $j$ is bounded by $C_{m,S} \sqrt{\lambda}$ in $H^d$. Since $H^{d-1}(\mathbb{R}^3)$ is an algebra, the Leibniz rule and (7.8) give

$$\sup_{|s| \le S} \left\| \partial_s^j F \right\|_{H^{d-1}} \le C_{m,S} \sqrt{\lambda}.$$

For instance, $\partial_s^i V^{\mathrm{app}} \cdot \nabla \partial_s^{j-i} w$ is bounded in $H^{d-1}$ by a constant times $\|\partial_s^i V^{\mathrm{app}}\|_{W^{d-1,\infty}} \|\partial_s^{j-i} w\|_{H^d}$. In the product with the two factors interchanged, we use the $W^{d,\infty}$ bound on the differentiated approximate velocity. The projections are bounded on Sobolev spaces. Equation (7.10) proves the assertion for $\partial_s^j \nabla q$ and bounds $\partial_s^{j+1} w$ in $H^{d-2}$ by the same order, since $\mu \leq 1$. The bound for $Y_m$ gives the initial case $j = 0$ of the velocity estimate and hence closes the induction. $\square$

## 7.3 Global continuation and the pressure in the moving frame

*Proof of Theorem 7.1.* We use the slowly varying data theorem of Chemin and Gallagher [6, Theorem 3]. To display the profiles to which it applies, introduce an independent vertical variable $\zeta$ and set

$$v_0^h = \chi(\zeta) r b_0(r) e_\theta, \qquad w_0^h = -\chi'(\zeta) H_c(r, -S) e_r, \qquad w_0^3 = \chi(\zeta) g_0(r).$$

We identify the horizontal vectors here with their first two components. Both $(v_0^h, 0)$ and $w_0 = (w_0^h, w_0^3)$ are smooth and compactly supported. The first is horizontally divergence free, and $\operatorname{div}_h w_0^h = -\chi'(\zeta) g_0(r) = -\partial_\zeta w_0^3$.

We verify the additional hypothesis on $v_0^h$ in [6, Theorem 3]. For each multi-index $\beta$ the horizontal integral of $D^\beta v_0^h$ vanishes for every $\zeta$, by oddness when all derivatives are vertical and by integration by parts otherwise. Subtracting one from the exponential in the horizontal Fourier transform therefore gives

$$|\widehat{D^\beta v_0^h}(\xi_h, \zeta)| \leq |\xi_h| \int_{\mathbb{R}^2} |Y_h| \, |D^\beta v_0^h(Y_h, \zeta)| \, \mathrm{d}Y_h.$$

This controls the integral with weight $|\xi_h|^{-2}$ of the squared transform for $|\xi_h| \leq 1$. For $|\xi_h| > 1$ use Plancherel. Compact support in $\zeta$ then gives $D^\beta v_0^h \in L_\zeta^2 \dot{H}_h^{-1}$.

Fix $0 < \delta \leq 1$. In the time variable $\sigma = \mu(s + S)$ the normalized fields $\mu^{-1} U, \mu^{-2} P$ solve the equations with viscosity one. Indeed each term in the normalized momentum equation is $\mu^{-2}$ times its counterpart in the equation of viscosity $\mu$. At $\sigma = 0$ the velocity is

$$\mu^{-1}(v_0^h + \lambda w_0^h, w_0^3)(Y_h, \lambda z).$$

The two profiles $\mu^{-1} v_0^h$ and $\mu^{-1} w_0$ are now fixed, independently of $\lambda$ and of the length $2S$ of the observation interval. They satisfy all the conditions above. By [6, Theorem 3] there is a threshold $\lambda_*(\delta) > 0$ such that these data generate a unique global smooth solution for $0 < \lambda < \lambda_*(\delta)$. We choose

$$\lambda(\delta) = \min\{\delta^4, \lambda_*(\delta)/2\}, \qquad 0 < \delta \leq 1.$$

Undoing the time and amplitude normalization yields a global solution $(U, P)$. By uniqueness the velocity and the pressure gradient coincide on $[-S, S]$ with those of Lemma 7.2 whenever its smallness condition holds. For each fixed $m$ this condition holds for all sufficiently small $\delta$ because $\lambda(\delta) \leq \delta^4$. Thus the family is independent of the order of differentiation. No uniform lower bound on $\lambda_*(\delta)$ is needed.

To restore viscosity one without rescaling the observation interval, set

$$v^\delta(x, s) = \delta^{-1} U(\delta x, s), \qquad p^\delta(x, s) = \delta^{-2} P(\delta x, s). \tag{7.11}$$

Here $\nabla_x v^\delta = \nabla_Y U$, $\Delta_x v^\delta = \delta \Delta_Y U$ and $\nabla_x p^\delta = \delta^{-1} \nabla_Y P$. The momentum operator with unit viscosity in $x$ is therefore $\delta^{-1}$ times that with viscosity $\delta^2$ in $Y$. The initial velocity remains compactly supported and the energy identity gives finite kinetic energy for each $\delta$.

Fix $k, L$ and set $m = 3k + 7$. The trajectories of the stationary column $V$ are

$$Y_{0,R}(s) = O(s) R e_1 + s g(R) e_3, \qquad Y_{0,R}(0) = R e_1.$$

Enlarge $I$ slightly to a compact interval within the region of agreement of the profiles. For these radii and $|s| \leq S$, the reference paths form a compact set. Choose $d_* > 0$ so that its open $3d_*$-neighborhood $\mathcal{N}$ has closure in that region. Then $\chi(\lambda z) = 1$ in $\mathcal{N}$ for small $\delta$. For $0 \leq j \leq k$ we have $m - 2j - 1 \geq k + 6$. Lemma 7.2, the embedding $H^{k+6}(\mathbb{R}^3) \hookrightarrow C_b^{k+3}(\mathbb{R}^3)$ and (7.5) therefore give

$$\max_{0 \leq j \leq k} \sup_{|s| \leq S} \left( \left\| \partial_s^j (U - V) \right\|_{C^{k+3}(\mathcal{N})} + \left\| \partial_s^j (\nabla P - \nabla \Pi_0) \right\|_{C^{k+3}(\mathcal{N})} \right) \leq C_{k,S} \delta^2. \tag{7.12}$$

Indeed, the two errors are bounded by $C_{k,S}(\sqrt{\lambda} + \delta^2)$. The mixed bounds for the heat profiles follow from (7.5) at order $2k + 3$.

Write $Y = Y_{\delta,R} = \delta x_{\delta,R}$. Then $Y' = U(Y, s)$ and $Y(0) = Re_1$. As long as $|Y - Y_{0,R}| \leq d_*$, we have

$$|Y' - Y_{0,R}'| \leq |(U - V)(Y, s)| + \|\nabla V\|_\infty |Y - Y_{0,R}|.$$

Gronwall's inequality in each time direction gives $|Y - Y_{0,R}| \leq C_S \delta^2$. For small $\delta$ this excludes a first contact with the boundary of the ball of radius $d_*$ about $Y_{0,R}(s)$, uniformly in $R$. In particular, if $\delta L < d_*$, every point $Y + \theta \delta \xi$ with $0 \leq \theta \leq 1$ and $|\xi| \leq L$ lies within $2d_*$ of $Y_{0,R}(s)$, hence in $\mathcal{N}$.

The estimate extends to $C^k(I \times [-S, S])$. Indeed, in the equation for $\partial_R^a Y$, $1 \leq a \leq k$, the highest derivative occurs as $\nabla U(Y, s) \partial_R^a Y$. The other terms contain only lower derivatives of $Y$. For $0 \leq i \leq k$,

$$\left| \nabla^i U(Y, s) - \nabla^i V(Y_{0,R}) \right| \leq \|\nabla^i (U - V)\|_{L^\infty(\mathcal{N})} + \|\nabla^{i+1} V\|_\infty |Y - Y_{0,R}| \leq C_{k,S} \delta^2.$$

Subtract the corresponding equation for $Y_{0,R}$. By induction in $a$, all terms except the linear term in the highest derivative of the difference are $O(\delta^2)$. The initial difference vanishes, so Gronwall's inequality gives the same order for $\partial_R^a (Y - Y_{0,R})$. The equation $\partial_s Y = U(Y, s)$ then gives the mixed derivatives by induction on the number of time derivatives, keeping total order at most $k$. The enlargement of $I$ justifies differentiation at both endpoints.

By (7.11) the left side of (7.1) equals

$$\int_0^1 \nabla U(Y + \theta \delta \xi, s) \xi \, \mathrm{d}\theta = \nabla V(Y_{0,R}) \xi + \tfrac{\delta}{2} \nabla^2 V(Y_{0,R})[\xi, \xi] + O_{C^k}(\delta^2).$$

In the integral, replacing $U$ by $V$ and $Y$ by $Y_{0,R}$ costs $O_{C^k}(\delta^2)$ by (7.12), the path estimate and the chain rule. Taylor's integral remainder for $\nabla V$ gives the same order, including derivatives in $(R, s, \xi)$. Rotational covariance and independence of height now give (7.1) by the calculation following (6.11).

The pressure difference in (7.2) contains the term $\delta^{-1} \nabla P(Y, s) \cdot \xi$. It cancels with part of the acceleration since

$$\delta x'' = Y'' = (\partial_s U + U \cdot \nabla U)(Y, s) = \delta^2 \Delta U(Y, s) - \nabla P(Y, s).$$

Thus the full left side of (7.2) equals

$$\delta \, \Delta U(Y, s) \cdot \xi + \int_0^1 (1 - \theta) \nabla^2 P(Y + \theta \delta \xi, s)[\xi, \xi] \, \mathrm{d}\theta. \tag{7.13}$$

This identity requires only the pressure gradient and its spatial derivatives. By (7.12) and the path estimates we may replace $U, \nabla P, Y$ by $V, \nabla \Pi_0, Y_{0,R}$ with error $O_{C^k}(\delta^2)$. Taylor expansion of the Hessian gives

$$\tfrac{1}{2} \nabla^2 \Pi_0(Y_{0,R})[\xi, \xi] + \delta \left( \tfrac{1}{6} \nabla^3 \Pi_0(Y_{0,R})[\xi, \xi, \xi] + \Delta V(Y_{0,R}) \cdot \xi \right) + O_{C^k}(\delta^2),$$

where $\int_0^1 \theta(1 - \theta) \, \mathrm{d}\theta = 1/6$.

Rotate to $Z = O(s)^T\xi$. At $Re_1$ the horizontal Hessian has diagonal entries $b^2 + 2Rbb'$ and $b^2$. Since $\Pi_0'(r) = rb(r)^2$ near $I$, the only possibly nonzero third derivatives, up to permutation, are

$$\partial_{111}\Pi_0 = 4bb' + 2R((b')^2 + bb''), \qquad \partial_{122}\Pi_0 = 2bb'.$$

Moreover $\Delta V(Re_1) = (0, 3b' + Rb'', g'' + g'/R)^T$. These expressions give $P_0(Z)$ and $P_1(Z)$ from (6.10), including the linear viscous term, and prove (7.2). $\square$

## 7.4 Energy and the length of the observation interval

Let $C_0$ be the squared $L^2(\mathbb{R}^3)$ norm of $(v_0^h, w_0^3)$ and $C_1$ that of $w_0^h$ in the variables $(Y_h, \zeta)$. Radial and angular components are orthogonal. The vertical change of variables contributes $\lambda^{-1}$ to the squared norm, while (7.11) contributes $\delta^{-5}$. Hence

$$\left\| v^\delta(-S) \right\|_2^2 = \delta^{-5}\big(C_0/\lambda + C_1\lambda\big). \tag{7.14}$$

For nonzero extensions, $C_0 > 0$ and the energies are unbounded in this normalization. In fact $\lambda \le \delta^4$ gives $\left\| v^\delta(-S) \right\|_2^2 \ge C_0\delta^{-9}$.

On a fixed observation interval there is a second choice of localization that gives an explicit energy bound. Set $\lambda = \delta^4$ and denote by $\widehat{v}^\delta$ the velocity obtained from Lemma 7.2 via (7.11). For sufficiently small $\delta$ the lemma gives (7.12), so the trajectory estimates and both expansions remain valid on $[-S, S]$. With $\delta = \tau^{h/2}$ and $\ell = \sqrt{\tau}\,\delta$ from (6.2), consider

$$\widetilde{v}(x, t) = \ell^{-1}\widehat{v}^\delta(x/\ell, t/\ell^2), \qquad -S\ell^2 \le t \le S\ell^2.$$

This preserves viscosity and multiplies squared $L^2$ norms by $\ell$. Equation (7.14) yields

$$\left\| \widetilde{v}(-S\ell^2) \right\|_2^2 = O(\ell\,\delta^{-9}) = O(\tau^{1/2-4h}) \longrightarrow 0.$$

The initial support has horizontal radius $O(\ell/\delta) = O(\sqrt{\tau})$ and vertical extent $O(\ell/(\lambda\delta)) = O(\tau^{1/2-2h})$. Here $h < 1/100$ makes both support exponents and the energy exponent positive. The guaranteed time interval has length $2S\ell^2$. The choice $\lambda = \delta^4$ need not satisfy the global smallness condition.

## 7.5 Critical norms of the realizing flows

The energy in (7.14) depends on the localization. For any realization of a nonzero affine limit, however, the scaling-critical velocity norms must diverge. In this statement we take norms of the original velocities, before subtracting the velocity of the center.

**Corollary 7.3** (Critical norms and affine increments)**.** *Let $J_0$ be a bounded closed time interval of positive length. Suppose a family of smooth velocities $v^\delta$ and continuous paths $x_\delta$ satisfies*

$$v^\delta(x_\delta(s) + \xi, s) - v^\delta(x_\delta(s), s) \longrightarrow A(s)\xi$$

*uniformly on $J_0 \times \{|\xi| \le L\}$ for every fixed $L > 0$, with $A$ continuous and not identically zero on $J_0$. Then for $3 \le p \le \infty$ and $2/q + 3/p = 1$,*

$$\lim_{\delta \downarrow 0} \|v^\delta\|_{L^q(J_0; L^p(\mathbb{R}^3))} = \infty.$$

*This holds in particular for the global solutions of Theorem 7.1 on $[-S, S]$ whenever $A_0 \ne 0$ at some $R \in I$.*

*Proof.* On the ball $B_L$ centered at zero set

$$d_\delta(\xi, s) = \tfrac{1}{2}\big[v^\delta(x_\delta(s) + \xi, s) - v^\delta(x_\delta(s) - \xi, s)\big].$$

The triangle inequality and reflection give $\|d_\delta(\cdot, s)\|_{L^p(B_L)} \le \|v^\delta(\cdot, s)\|_{L^p(\mathbb{R}^3)}$. Uniform convergence to $A(s)\xi$ on the cylinder gives convergence in the mixed norm there, including its endpoint cases. Consequently

$$\liminf_{\delta \downarrow 0} \|v^\delta\|_{L^q(J_0;L^p)} \ge L^{1+3/p}\|A(s)\xi\|_{L^q(J_0;L^p(B_1))}.$$

The norm on the right is positive. Let $L \to \infty$. □

The proof uses only the increments. The relation between $p$ and $q$ ensures that replacing $v^\delta$ by $\ell^{-1}v^\delta(x/\ell, t/\ell^2)$ and $J_0$ by $\ell^2 J_0$ preserves the norm, since the factor is $\ell^{-1+3/p+2/q}$. In particular, when $A_0 \ne 0$ at some $R \in I$, the rescaled velocities $\widetilde{v}$ above have vanishing initial energy and diverging $L_t^\infty L_x^3$ and $L_{t,x}^5$ norms on the shrinking interval.

### 7.6 Comparison on growing time intervals

We now track the dependence on $S$ in both expansions. This yields a prescribed range of observation times for which the remainders remain smaller than the first correction.

**Corollary 7.4** (Growing observation intervals)**.** *Under the assumptions of Theorem 6.3, take the corresponding $I, b, g$ in Theorem 7.1 and put $\delta = \tau^{h/2}$. Let $S = S_\delta \ge 1$ satisfy*

$$S_\delta = o(\log(1/\delta)).$$

*There are smooth global unforced solutions starting at $-S_\delta$ as in Theorem 7.1 such that all four remainders in* (6.9)*,* (6.10)*,* (7.1) *and* (7.2) *are bounded by*

$$C_{k,L}\delta^2 \exp(C_{k,L}S_\delta) \quad \textit{in } C^k\big(I \times [-S_\delta, S_\delta] \times \{|\xi| \le L\}\big)$$

*for each integer $k \ge 0$, each $L > 0$ and all sufficiently small $\delta$. The constants may depend on $I$ and the fixed profiles, cutoffs and forced flow. In particular these errors are $O_{k,L,\alpha}(\delta^{2-\alpha})$ for each $\alpha > 0$ and hence $o(\delta)$.*

*Proof.* Throughout the proof $C_j$ is independent of $S, \delta$ and may increase at each occurrence. For any fixed $a, c > 0$ we have $\delta^a e^{cS} \to 0$. Choose a closed interval $I'$ containing $I$ in its interior, inside the region of agreement of the radial profiles and the inner annulus. On $|s| \le S$ work in the band

$$r_Y \in I', \qquad |Y_3| \le K(1 + S), \qquad K > 2 + \max_{I'} |g|.$$

For $R$ in a sufficiently small fixed enlargement of $I$, the balls of radius $3d_*$ about $Y_{0,R}(s)$ lie in this band for some $d_* > 0$ independent of $S$. Indeed the radial coordinate is $R$ and the vertical displacement is bounded by $S \max_{I'} |g|$.

Write $(F_\delta, Q_\delta)$ for either $(U, P)$ in the column coordinates of (7.11), or $(\mathcal{U}_\tau, \tau^{2A}p)$ in the variables of (6.2), with $A = 1/2 + h$ in the power of $\tau$. The corresponding source $D_\delta$ is zero in the first case and $\tau^{3/2+2h}f$ in the second, evaluated at the scaled arguments. For every fixed $j$, on the indicated band and interval we claim

$$\|F_\delta - V\|_{C^j} + \|\nabla Q_\delta - \nabla \Pi_0\|_{C^j} \le C_j \delta^2 e^{C_j S}.$$

All derivatives here are taken in $(Y, s)$.

In the unforced case use the same choice of $\lambda(\delta)$ as in Theorem 7.1. The heat times satisfy $0 \le \mu(s+S) \le 2\delta^2 S \le 1$ for small $\delta$. We may therefore take $M = 1$ in (7.8) and (7.9). The bound for $Y_m$ in the proof of Lemma 7.2 becomes

$$\sup_{|s|\le S} Y_m(s) \le C_m \sqrt{\lambda}\, e^{C_m S}$$

as long as $Y_m \le 1$. Since $\sqrt{\lambda} \le \delta^2$, the estimate closes by continuity. The induction in (7.10) involves only a fixed number of products for fixed $m$, so the derivative and pressure bounds in that lemma hold with the same form of right-hand side. Choose $m = 3j + 7$ and apply the embedding used for (7.12). On the band $\lambda K(1 + S) < 1$, so there is no cutoff error there. Finally the heat integral in (7.5) costs at most $C_j \delta^2(1 + S)$, proving the claim.

In the forced case $\sqrt{\tau}(1 + S) \to 0$ and $\delta^2 S \to 0$, keeping the band in the profile cylinder. Apply (6.3a) with $M = K(1 + S)$ to obtain $\mathcal{U}_\tau - V = O_{C^j}(\delta^2(1 + S))$. To estimate the pressure, subtract the stationary Euler equation for $V$ from the scaled equation. This gives

$$\nabla(Q_\delta - \Pi_0) = -\partial_s F_\delta - (F_\delta - V) \cdot \nabla F_\delta - V \cdot \nabla(F_\delta - V) + \delta^2 \Delta F_\delta + D_\delta.$$

The velocity estimate through order $j + 2$ and $\|D_\delta\|_{C^j} \le C_j \tau^{3/2+2h}$ prove the claim.

For either column let $Y' = F_\delta(Y, s)$ with $Y(0) = Re_1$. The column estimate bounds every fixed derivative of $F_\delta$ uniformly on the band. While $|Y - Y_{0,R}| \le d_*$, compare $F_\delta(Y, s)$ with $V(Y)$ and then with $V(Y_{0,R})$. The global Lipschitz bound for $V$ and Gronwall's inequality give $|Y - Y_{0,R}| \le C\delta^2 e^{CS} = o(1)$, so the estimate holds in both time directions throughout the interval. Differentiating the trajectory equation as in the proof of Theorem 7.1 yields

$$\|Y\|_{C^j(I\times[-S,S])} \le C_j e^{C_j S}, \qquad \|Y - Y_{0,R}\|_{C^j(I\times[-S,S])} \le C_j \delta^2 e^{C_j S}.$$

Indeed the linear coefficient of each highest radial derivative is uniformly bounded. All lower order products grow at most exponentially by induction, and each difference of products contains a field or trajectory difference with the factor $\delta^2$. Each time integration followed by Gronwall costs at most an additional factor $2Se^{CS}$. The trajectory equation then supplies the mixed derivatives.

For fixed $L$ the segments $Y + \theta\delta\xi$, $0 \le \theta \le 1$, stay within $2d_*$ of $Y_{0,R}(s)$. Since $\ell\tau^{-A} = \delta^{-1}$, the centered velocity in either case is

$$\int_0^1 \nabla F_\delta(Y + \theta\delta\xi, s)\xi \,\mathrm{d}\theta.$$

The corresponding pressure in the moving frame equals

$$(\delta\, \Delta F_\delta + \delta^{-1} D_\delta)(Y, s) \cdot \xi + \int_0^1 (1 - \theta) \nabla^2 Q_\delta(Y + \theta\delta\xi, s)[\xi, \xi] \,\mathrm{d}\theta.$$

Indeed the acceleration contributes $\delta^{-1} Y'' \cdot \xi$, which cancels the first pressure derivative as in (7.13). For the forced field this uses $\ell^2 = \delta^{-2}\tau^{2A}$ and $\ell^3 \ddot{X}_\tau = \delta^{-1} Y''$. The additional source term costs at most $C_{k,L} \ell^3 e^{C_{k,L} S}$ in $C^k$, since $\delta^{-1}\tau^{3/2+2h} = \ell^3 = o(\delta^2)$.

Replacing the fields and paths by $V, \nabla\Pi_0, Y_{0,R}$ in the remaining expressions costs $C_{k,L}\delta^2 e^{C_{k,L} S}$ by the column and trajectory estimates and the chain rule. Taylor's integral remainders for $\nabla V$ and $\nabla^2 \Pi_0$ have a factor $\delta^2$, with differentiated coefficients bounded by $C_{k,L} e^{C_{k,L} S}$. The coefficients through order $\delta$ are precisely those computed in Theorem 7.1. This proves the assertion. $\square$

In the moving coordinates the singular time of the forced flow is $s = \delta^{-2}$. The intervals of Corollary 7.4 satisfy $S_\delta \delta^2 \to 0$, and the global unforced initial data still depend on $\delta$.

# 8 Observation scales and the limit at fixed data

Theorem 1.4 gives a weak limit of forces for a general sequence. For the compressed family the observation selected in its proof has a more specific description. Its center stays at a bounded distance from the origin in the original coordinates of the seed, and its time stays a positive distance from the singular time in those coordinates.

**Proposition 8.1** (The selected scale for a single compressed example)**.** *Assume Hypothesis 1.1 on $\mathbb{R}^3$ at viscosity one. Let $\varepsilon_n \downarrow 0$, take the family* (2.1) *and choose $a_n, t_n, x_n, r_n$ by the stopping argument in the proof of Theorem 1.4. Define*

$$\lambda_n = r_n/\varepsilon_n, \qquad y_n = x_n/\varepsilon_n, \qquad \theta_n = 1 + (t_n - 1)/\varepsilon_n^2.$$

*These triples stay in a compact subset of $(0, \infty) \times \mathbb{R}^3 \times (0, 1)$ for all sufficiently large $n$. In particular,*

$$r_n \asymp \varepsilon_n, \qquad 1 - t_n \asymp \varepsilon_n^2. \tag{8.1}$$

*Along any convergent subsequence with limit $(\lambda, y_*, \theta)$, the full rescalings on $s \leq 0$ converge to*

$$\begin{aligned} \widetilde{F}(y, s) &= \lambda^3 f(y_* + \lambda y, \theta + \lambda^2 s), \\ \widetilde{U}(y, s) &= \lambda u(y_* + \lambda y, \theta + \lambda^2 s). \end{aligned} \tag{8.2}$$

*Convergence holds uniformly with every fixed number of derivatives on the entire past half-space and strongly in every $L^p$ there, $1 \leq p \leq \infty$. The limit force has nonzero spatial curl.*

*Proof.* Write $e_* = \|f\|_{L^{10/7}(Q)} > 0$. By (2.2), $e_n = \varepsilon_n^{1/2} e_*$ and the critical force bound $B$ is fixed. The two inequalities for $r_n$ in (1.2) and (4.5), together with (2.4), give $0 < c \leq \lambda_n \leq C$. Constants here may depend on the seed. Since the detected vorticity is nonzero and the flow vanishes up to the seed time $t_0 > 0$, one has $\theta_n > t_0$.

Set $L_* = K_0 B^8 e_*^4$. The restart in Section 4 has $s_{\varepsilon_n}(a_n) \leq 1 - L_*/2$. Take $b_* = \max\{0, 1 - L_*/2\} < 1$. The invariance of the $L^5$ norm and the stopping rule imply that, whenever $\theta_n > b_*$,

$$\|u\|_{L^5(\mathbb{R}^3 \times (b_*, \theta_n))} \leq \|u_{\varepsilon_n}\|_{L^5(\mathbb{R}^3 \times (a_n, t_n))} \leq c_0/B.$$

The seed has infinite $L^5$ norm on $(b_*, 1)$ by the continuation argument following (4.2a). Therefore $\theta_n$ is bounded above by a number strictly below one. This proves (8.1).

Let $K$ be a fixed compact set containing all spatial supports of $u(t)$. By the scaling of the Gaussian test,

$$cB^{-2} \leq |\mathcal{V}_{\lambda_n}(u; \theta_n, y_n)| \leq \lambda_n^2 \left\| \nabla G_{\lambda_n^2}(y_n - \cdot) \right\|_{L^2(K)} \|u(\theta_n)\|_2 .$$

The right-hand side tends uniformly to zero as $|y_n| \to \infty$ because $K$ is compact and the $\lambda_n$ lie in a compact subinterval of $(0, \infty)$. Thus $y_n$ stays bounded.

Extend the physical velocities by zero to negative times and use the full fields $r_n u_{\varepsilon_n}(x_n + r_n y, t_n + r_n^2 s)$ before any truncation at $a_n$. Substitution gives (8.2) exactly with $(\lambda_n, y_n, \theta_n)$ in place of its limit, for both velocity and force. Their supports on $s \leq 0$ lie in a common compact set. All arguments of the seed fields stay a fixed time away from breakdown. The chain rule and uniform continuity on compact sets prove the claimed convergence. Finally $T_n = (t_n - a_n)/r_n^2$ is bounded above and separated from zero by (1.2) and (8.1). Taking a further subsequence with $T_n$ convergent, the test in (4.4) retains its positive lower bound. This forces $\operatorname{curl}_y \widetilde{F} \neq 0$, as in Theorem 1.4. $\square$

## 8.1 The exterior circle and the inner particle

Suppose the same example satisfies Hypotheses 5.1 and 6.1. Fix $\beta > 0$ in Corollary 1.5 and write $\tau_n = \tau_0 \varepsilon_n^\beta$. We denote the observation time in (6.15) by $t_n^\circ$ to distinguish it from the time $t_n$ of Proposition 8.1. At $t_n^\circ = 1 - \varepsilon_n^2 \tau_n$ the exterior circle has radius $r_n^\circ = \varepsilon_n R \sqrt{\tau_n}$, and the length around an inner particle in (6.15) is $L_n = \varepsilon_n \tau_n^{(1+h)/2}$. The radii used for the exterior and inner profiles belong to different regions. In particular,

$$\frac{1 - t_n^\circ}{1 - t_n} \asymp \tau_n, \qquad \frac{r_n^\circ}{r_n} \asymp \sqrt{\tau_n}, \qquad \frac{L_n}{r_n^\circ} = \frac{\tau_n^{h/2}}{R}.$$

All three ratios tend to zero. Proposition 8.1 identifies an earlier observation with nonzero rotational forcing. At the later time the circulation in (1.4) grows, while in the particle frame the transformed force tends smoothly to zero on compact sets. For $\beta = 0$ the two times are at comparable distances from the event and no such separation follows.

## 8.2 Proof of Theorem 1.6

The force enters the linear problem through its solenoidal part. A Gaussian average of the curl allows us to test this part directly against the weak limits in (1.6). For the nonlinear problem we will give a sufficient smallness threshold for the Stokes response and estimate the difference between the fifth powers of the velocity norms.

*Proof.* Put $A_n = \|Z_n\|_{L^5(Q)}$ and $D_n = \sup_{0 \le t \le 1} \|Z_n(t)\|_3$. We claim that

$$A_n \le C B^{1/3} V_n^{2/3}, \qquad D_n \le C B^{1/3} A_n^{2/3}, \qquad V_n \le C D_n. \tag{8.3}$$

The first inequality is (4.1) on $(0, 1)$, and the last uses $r^2 \|\nabla G_{r^2}\|_{3/2} = C$. For the middle inequality test $\partial_t Z_n - \Delta Z_n = \mathbb{P} f_n$ against $|Z_n| Z_n$. The diffusion integrand is $|Z_n||\nabla Z_n|^2 + |Z_n||\nabla |Z_n||^2 \ge 0$ almost everywhere. Integrating from zero to $t$ gives

$$\tfrac{1}{3} \|Z_n(t)\|_3^3 \le \int_0^t \int_{\mathbb{R}^3} |\mathbb{P} f_n||Z_n|^2 \, \mathrm{d}x \, \mathrm{d}s \le \|\mathbb{P} f_n\|_{5/3} A_n^2 \le C B A_n^2.$$

These integrations are justified by spatial cutoff and passage to the limit, since each $Z_n$ is bounded in all inhomogeneous Sobolev norms on the closed interval. Thus (b), (c) and (d) are equivalent.

To relate these bounds to the forces, suppose $V_n$ stays above a positive constant along a subsequence. Choose $r_n, x_n, t_n$ with $|\mathcal{V}_{r_n}(Z_n; t_n, x_n)| \ge b > 0$ there. Testing the Stokes equation in energy as in (2.6) gives $\sup_t \|Z_n(t)\|_2 \le C e_n$. Hence

$$b \le r_n^2 \left\| \nabla G_{r_n^2} \right\|_2 \|Z_n(t_n)\|_2 \le C r_n^{-1/2} e_n, \qquad r_n \le C b^{-2} e_n^2. \tag{8.3a}$$

Denote the rescalings in (1.6) by $P_n$. A change of variables gives $\|P_n\|_{L^{5/3}(\mathbb{R}^3 \times \mathbb{R})} \le B$ on all of space-time. After passage to a subsequence, $P_n \rightharpoonup F$ in that space. As in (4.4), now with the force set to zero outside $Q$,

$$\mathcal{V}_{r_n}(Z_n; t_n, x_n) = \int_{s<0} \int_{\mathbb{R}^3} (\nabla G_{1-s})(-y) \times P_n(y, s) \, \mathrm{d}y \, \mathrm{d}s.$$

The kernel, including the time indicator, belongs to $L^{5/2}$ by the integral following (4.4). The limiting vector has magnitude at least $b$. If $\operatorname{curl}_y F = 0$, approximation of the Gaussian test by compactly supported smooth tests in the spatial gradient norm $L_{y,s}^{5/2}$ gives zero, exactly as in the proof of Theorem 1.4. Thus (a) implies (b).

Conversely, assume (c) and take an arbitrary weak limit in (1.6). After further extraction the endpoints of

$$I_n = (-t_n/r_n^2, (1-t_n)/r_n^2)$$

converge in the extended real line to the endpoints of an open interval $I$. At least one endpoint is infinite because $|I_n| = r_n^{-2}$. The limit $F$ vanishes almost everywhere outside $\mathbb{R}^3 \times \overline{I}$, by testing away from that set. On $\mathbb{R}^3 \times I_n$ set $\widehat{Z}_n(y, s) = r_n Z_n(x_n + r_n y, t_n + r_n^2 s)$. For every smooth vector test $\phi$ compactly supported in $\mathbb{R}^3 \times I$, its support lies in the rescaled slab for all large $n$. The projected equation and the solenoidality of $\operatorname{curl}_y \phi$ give

$$\int P_n \cdot \operatorname{curl}_y \phi = \int \widehat{Z}_n \cdot (-\partial_s - \Delta_y) \operatorname{curl}_y \phi \longrightarrow 0$$

since $\left\| \widehat{Z}_n \right\|_{L^5(\mathbb{R}^3 \times I_n)} = A_n$. Thus $\operatorname{curl}_y F = 0$ on this open slab. A spatial derivative creates no boundary distribution on a time slice. More explicitly, insert temporal cutoffs approaching $\mathbf{1}_I$ into an arbitrary compact test and use dominated convergence in the pairing with $F$. This proves (a) on all of space-time.

We turn to the implications concerning the velocities. Suppose $T_{\max}(u_0, 0) > 1$. As long as $u_n$ exists, the difference $w_n = u_n - v$ satisfies

$$w_n = Z_n - \mathcal{N}\big(v \otimes w_n + w_n \otimes v + w_n \otimes w_n\big) \tag{8.4}$$

on the common interval up to time one, with all integrands taken from time zero. Fix $C_* \geq 1$ for which (4.3) holds. Put

$$M = \|v\|_5, \qquad m = \max\{1, \lceil (4C_*M)^5 \rceil\}, \qquad K_v = 2(2^m - 1), \qquad \eta_v = (8C_*K_v^2)^{-1}. \tag{8.4a}$$

We claim that $A_n \leq \eta_v$ implies regularity of $u_n$ through time one and $\|u_n - v\|_5 \leq 2K_vA_n$. The threshold only involves $M$ and the constant in (4.3).

Indeed, partition $(0, 1)$ into $m$ consecutive intervals $E_1, \ldots, E_m$ on each of which the integral of $|v|^5$ over space and time equals $M^5/m$. Such a partition exists by continuity of the indefinite integral. If $M = 0$, take the whole interval. On each part $\|v\|_{L^5(\mathbb{R}^3 \times E_j)} \leq (4C_*)^{-1}$. Fix $0 < t < \min\{1, T_{\max}(u_0, f_n)\}$ and set

$$Y(t) = \|w_n\|_{L^5(\mathbb{R}^3 \times (0,t))}, \qquad Y_j = \|w_n\|_{L^5(\mathbb{R}^3 \times (E_j \cap (0,t)))}.$$

In (8.4) split each mixed source over these intervals and extend each piece by zero. By causality, only pieces with index $k \leq j$ contribute on $E_j \cap (0, t)$. By (4.3) their combined contribution is at most $2C_* \sum_{k \leq j} \|v\|_{L^5(\mathbb{R}^3 \times E_k)} Y_k$. The quadratic source on $(0, t)$ contributes at most $C_*Y(t)^2$. Hence

$$Y_j \leq A_n + C_*Y(t)^2 + \tfrac{1}{2} \sum_{k=1}^{j} Y_k.$$

Writing $S_0 = 0$ and $S_j = \sum_{k=1}^{j} Y_k$, we obtain $S_j \leq 2S_{j-1} + 2(A_n + C_*Y(t)^2)$. Summing the geometric series gives

$$Y(t) \leq S_m \leq K_v\big(A_n + C_*Y(t)^2\big). \tag{8.4b}$$

For $0 < A_n \leq \eta_v$, the right-hand side at $Y(t) = 2K_vA_n$ is at most $\frac{3}{2}K_vA_n$. Continuity and $Y(0) = 0$ therefore exclude a first crossing. When $A_n = 0$, (8.4b) excludes all values in $(0, (C_*K_v)^{-1})$, giving $Y(t) = 0$. In either case the resulting uniform bound on $Y(t)$ gives a finite $L^5$ norm for $u_n$ up to the earlier of its maximal time and time one. The continuation argument following (4.2a) rules out a maximal time at or before one. This proves the claim without any estimate of a trace at a partition point.

Now assume (c). The claim applies for all sufficiently large $n$. By (4.6) and (8.4),

$$\sup_{0\le t\le 1} \|w_n(t)\|_3 \le D_n + C(2M + \|w_n\|_5)\, \|w_n\|_5 .$$

By (8.3) the right-hand side tends to zero, proving (f). The triangle inequality gives (e). This also proves the forward implication of (1.9) under (a).

For the converse in (1.9), allow the lifetime of $v$ to be arbitrary. Suppose $J(u_n) \le M_0 < \infty$ along a subsequence and $e_n \to 0$. Each solution in this subsequence is regular through time one by the definition of $J$ and (4.2a). Fix $0 < S \le 1$ with $S < T_{\max}(u_0, 0)$. We use $w_n = u_n - v$ on $(0, S)$. Testing the difference equation by $w_n$, the term $(u_n \cdot \nabla)w_n$ integrates to zero. The remaining transport term is bounded at each time by $\|\nabla v\|_\infty \|w_n\|_2^2$. The integrated forcing term satisfies

$$\int_0^S \int_{\mathbb{R}^3} |f_n||w_n|\, \mathrm{d}x\, \mathrm{d}t \le e_n \|w_n\|_{L^{10/3}(\mathbb{R}^3\times(0,S))} \le C e_n \mathcal{E}_S(w_n).$$

For $0 < t \le S$ this yields

$$\tfrac{1}{2} \|w_n(t)\|_2^2 + \int_0^t \|\nabla w_n(s)\|_2^2 \,\mathrm{d}s \le C e_n \mathcal{E}_S(w_n) + \int_0^t \|\nabla v(s)\|_\infty \|w_n(s)\|_2^2 \,\mathrm{d}s.$$

Gronwall's inequality first bounds $\sup_{t\le S} \|w_n(t)\|_2^2$ by $C_{v,S} e_n \mathcal{E}_S(w_n)$. Substituting this bound into the last integral yields $\mathcal{E}_S(w_n)^2 \le C_{v,S} e_n \mathcal{E}_S(w_n)$. By energy interpolation,

$$\|w_n\|_{L^{10/3}(\mathbb{R}^3\times(0,S))} \le C_{v,S} e_n. \tag{8.4c}$$

Weak compactness in $L^5$ and uniqueness of the distributional limit now give $\|v\|_{L^5(\mathbb{R}^3\times(0,S))} \le M_0$. The constant in (8.4c) may grow with $S$, whereas $M_0$ is independent of $S$. If $T_{\max}(u_0, 0) \le 1$, monotone convergence as $S$ increases to that time and the continuation argument following (4.2a) give a contradiction. This proves the reverse implication. Only the smallness of $e_n$ was used to control the forces.

It remains to deduce (c) from (e) when $v$ is regular through time one. In this case $J(u_n) \le M_0$ on a whole tail for some $M_0 < \infty$, and we may take $S = 1$ in (8.4c). We claim that

$$\left| J(u_n)^5 - J(v)^5 - \|w_n\|_5^5 \right| \le C_{v,M_0}(e_n + e_n^2). \tag{8.4d}$$

For vectors $a, b$ with $|b| \le |a|$, the mean value theorem gives $\big||a+b|^5 - |a|^5\big| \le 80|a|^4|b|$ and $|b|^5 \le |a|^4|b|$. Interchanging $a, b$ on the complementary region gives a bound for the absolute difference of the three powers by $81(|a|^4|b| + |a||b|^4)$. Applying it with $a = v$, $b = w_n$ and using Hölder's inequality, we find

$$\int_Q |v|^4|w_n| \le \|v\|_{40/7}^4 \|w_n\|_{10/3}\,, \qquad \int_Q |v||w_n|^4 \le \|v\|_\infty \|w_n\|_{10/3}^2 \|w_n\|_5^2 .$$

Here $v \in L^\infty(Q) \cap L^5(Q)$ by regularity, and $\|w_n\|_5 \le M_0 + M$. This proves (8.4d). Under (e) it follows that $\|w_n\|_5 \to 0$. Solving (8.4) for $Z_n$ and applying (4.3) gives

$$A_n \le \big(1 + C_*(2M + \|w_n\|_5)\big)\, \|w_n\|_5 \longrightarrow 0.$$

This completes the proof of (ii) and (iii). $\square$

**Corollary 8.2** (A necessary scale of forcing near a regular unforced flow)**.** *Suppose* (1.5) *holds and $v$ is regular through time one. If $T_{\max}(u_0, f_n) \le 1$ for every $n$, there are $b_v, C_v > 0$ depending only on $v$ such that one can choose $x_n, t_n, r_n$ with*

$$0 < t_n < 1, \qquad 0 < r_n \le C_v B e_n^2, \qquad |\mathcal{V}_{r_n}(Z_n; t_n, x_n)| \ge b_v B^{-1/2}.$$

*The force has a rotational profile along a subsequence of these choices.*

*Proof.* By (8.4a)–(8.4b), breakdown implies $A_n > \eta_v$. Let $C_1$ be the constant in the first inequality of (8.3). Then

$$V_n \geq (\eta_v/C_1)^{3/2} B^{-1/2}.$$

Choose an observation with magnitude at least $V_n/2$ and set $b_v = \frac{1}{2}(\eta_v/C_1)^{3/2}$. Equation (8.3a) with $b = b_v B^{-1/2}$ gives $r_n \leq C b_v^{-2} B e_n^2 \to 0$. The rescaled forces admit a weakly convergent subsequence in $L^{5/3}$. Its limit pairs with the Gaussian gradient in the proof of Theorem 1.6 with magnitude at least $b_v B^{-1/2}$, so its spatial curl is nonzero. $\square$

## 8.3 One pulse and a sequence of separated pulses

The absence of a rotational force profile can hold with a nonvanishing critical force norm. Take a nonzero solenoidal $W \in C_c^\infty(B_1(0) \times (0,1); \mathbb{R}^3)$ and put $F = (\partial_t - \Delta)W$, $H = (W \cdot \nabla)W$. For $N \geq 1$ let $r = 1/N$, $a = N^{-3/5}$ and define

$$[P]_j(x,t) = P\big(x/r, (t - j/N)/r^2\big), \quad 0 \leq j < N.$$

The supports of distinct copies are disjoint in time. Define

$$W_N = ar^{-1} \sum_{j=0}^{N-1} [W]_j, \qquad f_N = ar^{-3} \sum_{j=0}^{N-1} [F]_j, \qquad f_N^* = ar^{-3} \sum_{j=0}^{N-1} [F + aH]_j. \tag{8.5}$$

Then $W_N$ is both the Stokes response to $f_N$ and the Navier–Stokes solution from rest with force $f_N^*$ and zero pressure. Indeed, the time derivative and Laplacian supply the factor $ar^{-3}$, and the absence of cross terms in the convection gives the factor $a^2 r^{-3}$.

The Jacobian of each copy is $r^5$. Thus for $1 \leq p < \infty$,

$$\|f_N^*\|_p = N^{1/p-3/5} r^{5/p-3} \|F + aH\|_p, \qquad \|W_N\|_5 = N^{-2/5} \|W\|_5, \qquad \|W_N\|_\infty = N^{2/5} \|W\|_\infty. \tag{8.6}$$

Omitting $aH$ gives the formula for $f_N$. At $p = 10/7$ the force prefactor is $N^{-2/5}$ and at $p = 5/3$ it is one. Both forces have critical norms tending to $\|F\|_{5/3} > 0$ by uniqueness for the homogeneous heat equation. Neither sequence has a rotational force profile. For $f_N$ this follows from $W_N \to 0$ in $L^5$ and Theorem 1.6(i). For $f_N^*$ use $\|f_N^* - f_N\|_{5/3} = a\|H\|_{5/3}$ and invariance of this norm under (1.6). In fact the supremum in (1.7) for $f_N$ equals $a \sup_{r',x,t} |\mathcal{V}_{r'}(W; t, x)|$ by spatial scaling and time separation. This example attains the power $2/3$ of $V_n$ in the first estimate of (8.3) at fixed critical force norm.

For comparison, take a single copy $W_r(x,t) = r^{-1}W(x/r, t/r^2)$ with $r \downarrow 0$. Its linear force is $r^{-3}F(x/r, t/r^2)$ and its nonlinear force is $r^{-3}(F + H)(x/r, t/r^2)$. Both obey (1.5). Rescaling at the origin and time zero recovers $F$ and $F + H$, respectively, extended by zero. The first field is solenoidal, compactly supported and nonzero, so its curl cannot vanish. For the second field, $J(W_r) = \|W\|_5 > 0$ and the unforced solution is zero. Theorem 1.6(ii) therefore gives a rotational profile. Indeed, if $\operatorname{curl}(F + H) = 0$, then the Leray projection of the nonlinear force would vanish and uniqueness from rest would give $W_r = 0$. For their respective nonlinear forces, $W_N$ and $W_r$ are smooth Navier–Stokes solutions through time one. The separated pulses converge strongly to zero in $L^5$, whereas the single pulse retains its full $L^5$ norm. Section S9 of the supplement checks (8.6) for a specified swirl.

## 8.4 Implications for the unforced problem

For one smooth initial velocity, a bounded subsequence of $J(u_n)$ suffices to continue the unforced flow through time one when $e_n \to 0$. Conversely, under (1.5) and in the absence of rotational force profiles, regularity implies convergence of $J(u_n)$ to $J(v)$. Hence a construction of breakdown by this criterion would require a single datum and approximations for which all the force profiles are curl free and $J(u_n) \to \infty$. Each approximating solution could itself be regular. For zero initial velocity the unforced solution is identically zero, so these requirements cannot hold together. Proposition 8.1 identifies the obstruction in the compressed family from rest. A rotational component survives at $r_n \asymp \varepsilon_n$ and $1 - t_n \asymp \varepsilon_n^2$.

The smaller scales associated with the exterior circle and the inner particle illustrate why an observation along a single particle is insufficient. Under Hypothesis 5.1, Proposition 5.6 gives a representative of the force smaller than every power of the compression length in the indicated region. Equation (5.6a) bounds the additional amplification of each selected material circle over its remaining lifetime. These estimates concern a smaller set of observations than the one in (1.6).

There is also a restriction on the time interval. Corollary 7.4 matches the first two terms of the moving velocity and pressure on intervals with $1 \leq S_\delta = o(\log(1/\delta))$. In these variables the time remaining to the event is $\delta^{-2}$, so the fraction covered is $\delta^2 S_\delta \to 0$. The initial data of the comparison flows depend on $\delta$. When the limiting affine increment is nonzero, Corollary 7.3 gives divergence of their critical norms even though each comparison flow is globally smooth. Appendix A gives an exact comparison on the axis with infinite energy. Constructing a sequence that meets the breakdown criterion for one fixed smooth finite-energy datum remains outside the conclusions of this work.

**Supplementary material.** The numerical supplement tests the scaling laws and explicit velocity and pressure profiles, compares two discretizations of a regular periodic flow, and evaluates the example (8.5). The oscillatory corrections in [25] are outside the simulations.

# A An exact unforced comparison along the axial trajectory

The velocity and its full spatial gradient along the axial particle in Proposition 5.5 can be reproduced by an exact unforced solution with linear strain at spatial infinity. The construction uses the axisymmetric strain and swirl ansatz studied in [14, 21, 23]. We choose its coefficients to match the two rates in Proposition 5.5.

Let $M(a, b, z) = {}_1F_1(a; b; z)$ be Kummer's function [24]. Its series is $\sum_{m \geq 0} (a)_m z^m / ((b)_m m!)$, where $(a)_m$ is the rising factorial. As above $\tau = 1 - t$.

**Proposition A.1** (Matching the axial first derivatives)**.** *Fix $h$ as in (5.1), $\nu > 0$, $\kappa > 1 + h$, $\gamma > 0$ and a smooth function $z_*(t)$ on $t < 1$. Put*

$$a = 1 - \frac{h}{\kappa - 1}, \qquad \chi = \frac{(\kappa - 1) r^2}{4 \nu \tau}.$$

*Define*

$$u_r = -\frac{\kappa r}{2\tau}, \qquad u_z = \dot{z}_* + \frac{\kappa (z - z_*)}{\tau}, \qquad u_\theta = \gamma \tau^{-1-h} r M(a, 2, -\chi), \tag{A.1}$$

$$p = -\frac{\kappa(\kappa - 2) r^2}{8 \tau^2} + \int_0^r \frac{u_\theta(\rho, t)^2}{\rho} \, \mathrm{d}\rho - \ddot{z}_* (z - z_*) - \frac{\kappa(\kappa + 1)}{2 \tau^2} (z - z_*)^2. \tag{A.2}$$

*These fields solve the unforced equations smoothly on $\mathbb{R}^3 \times (-\infty, 1)$. Their vorticity is axial with*

$$\omega_z = 2 \gamma \tau^{-1-h} M(a, 1, -\chi).$$

*At viscosity one, the choices of $\kappa, \gamma$ and $z_*(t)$ in Proposition 5.5 give the same velocity and spatial gradient as the forced solution on the axial trajectory for all $t$ sufficiently close to one. For viscosity $\nu$ the corresponding height under (3.5) is $\sqrt{\nu}\, z_*(t)$. The kinetic energy is infinite at every time.*

*Proof.* For $r > 0$ the identity $r^{-1}\partial_r(ru_r) = -\kappa/\tau = -\partial_z u_z$ gives incompressibility. The strain field $u_r e_r + u_z e_3$ is affine in the Cartesian coordinates and hence harmonic. With $Z = z - z_*(t)$ and $D_t = \partial_t + u \cdot \nabla$, we have $D_t Z = \kappa Z/\tau$ and $D_t r = -\kappa r/(2\tau)$. Since $D_t e_\theta = -(u_\theta/r)e_r$, the radial and axial components of $D_t u$ are

$$\frac{\kappa(\kappa-2)}{4\tau^2}r - \frac{u_\theta^2}{r}, \qquad \ddot{z}_* + \frac{\kappa(\kappa+1)}{\tau^2}(z - z_*).$$

These equal $-\partial_r p$ and $-\partial_z p$ by (A.2).

To find the swirl compatible with this strain, we write $u_\theta = \gamma r \tau^{-1-h} F(\chi)$. Using $\partial_t \chi = \chi/\tau$ and $\partial_r \chi = 2\chi/r$ in the angular equation

$$\partial_t u_\theta + u_r(\partial_r + 1/r)u_\theta = \nu(\partial_{rr} + r^{-1}\partial_r - r^{-2})u_\theta$$

and dividing by $\gamma r \tau^{-2-h}$ gives

$$(1 + h - \kappa)F + (1 - \kappa)\chi F' = (\kappa - 1)(\chi F'' + 2F').$$

Equivalently, $\chi F'' + (2 + \chi)F' + aF = 0$. The solution analytic at zero with $F(0) = 1$ is $M(a, 2, -\chi)$. Indeed, substituting $F(\chi) = \sum_{m \geq 0} c_m \chi^m$ gives

$$(m+1)(m+2)c_{m+1} = -(m+a)c_m, \qquad c_m = \frac{(-1)^m (a)_m}{m!(2)_m}.$$

Since $(m+1)/(2)_m = 1/(1)_m$, the same series gives $F + \chi F' = M(a, 1, -\chi)$. In particular,

$$r^{-1}\partial_r(ru_\theta) = 2\gamma\tau^{-1-h}(F + \chi F').$$

The remaining curl components vanish because the swirl and radial velocity are independent of $z$ and the axial velocity is independent of $r$.

The entire series for $F$ expresses $u_\theta e_\theta$ as a smooth function of $r^2, t$ times $(-x_2, x_1, 0)$. Substituting $v = \rho^2$ in (A.2) likewise expresses the radial integral as a smooth function of $r^2, t$. The equations therefore extend across the axis by continuity. Since $F(0) = 1$, the particle at height $z_*$ has velocity $\dot{z}_* e_3$ and

$$\nabla u(0, 0, z_*(t), t) = \begin{pmatrix} -\dfrac{\kappa}{2\tau}I_2 + \gamma\tau^{-1-h}J_2 & 0 \\ 0 & \kappa/\tau \end{pmatrix}.$$

This is the gradient in Proposition 5.5, where $\kappa > 1 + h$ by the lower bound in its proof. The change of viscosity (3.5) preserves the spatial gradient at corresponding points and replaces the path height by $\sqrt{\nu}\, z_*(t)$. Finally, the radial component alone gives $|u|^2 \geq \kappa^2 r^2/(4\tau^2)$, whose spatial integral diverges. $\square$

The comparison is confined to the axial trajectory. Since $0 < a < 1$, the integral representation [24]

$$M(a, 1, -\chi) = \frac{1}{\Gamma(a)\Gamma(1-a)} \int_0^1 e^{-\chi v} v^{a-1}(1-v)^{-a}\, \mathrm{d}v$$

gives strictly positive axial vorticity at every radius. By (5.4) the forced heat exterior has strictly negative axial vorticity. The strain in (A.1) also persists arbitrarily far from the axis, excluding these initial velocities from the finite-energy class. Agreement of velocity and gradient on a single trajectory therefore leaves both the exterior vorticity distribution and the global energy undetermined.

## Declarations

**Funding.** No external funding was received for this study.

**Conflict of interest.** The author declares no conflict of interest.

**Data and code availability.** The study uses no external datasets. The numerical data, Python source code, figure scripts and Wolfram Language verification programs will be made available by the author upon request.

# Numerical supplement

Numbers prefixed by M refer to the paper. We test the circulation law, the local expansion in a moving frame and the force norms with methods that use different representations of the same quantities. The nonlinear simulation in Section S4 starts from rest and keeps the force shape fixed. The remaining experiments evaluate explicit profiles and scaling laws. Section S9 tests the relation between the critical force norm and peak velocity on a sequence of smooth solutions. They do not simulate the oscillatory corrections in the singular construction.

For the compression in (M2.1), define $s_\varepsilon = 1 + (t-1)/\varepsilon^2$ and set

$$u_\varepsilon(x,t) = \varepsilon^{-1}u(x/\varepsilon, s_\varepsilon), \qquad f_\varepsilon(x,t) = \varepsilon^{-3}f(x/\varepsilon, s_\varepsilon).$$

The seed is extended by zero before its onset. Unless indicated, space-time norms below refer to $\mathbb{R}^3 \times (0,1)$, with $\nu = 1$. At $t = 1 - \varepsilon^2\tau$ the remaining seed time is $\tau$. The parameter $\delta$ in the moving frame has a different role. It is the spatial ratio used to form a local difference quotient.

## S1 Concentration versus amplitude

Let $\varepsilon_j = 2^{-j}$ for integers $j \geq 0$. Parabolic compression changes both the amplitude and the support of the force. In the variables $y = x/\varepsilon_j$ and $s = s_{\varepsilon_j}$ we have $\mathrm{d}x\,\mathrm{d}t = \varepsilon_j^5\,\mathrm{d}y\,\mathrm{d}s$. The interval $0 < t < 1$ maps to $1 - \varepsilon_j^{-2} < s < 1$, and the seed vanishes for $s \leq 0$. Thus the force norm is multiplied by $\varepsilon_j^{5/p-3}$, with $1/\infty = 0$. The squared spatial $L^2$ norm of the velocity is multiplied by $\varepsilon_j^3\varepsilon_j^{-2} = \varepsilon_j$ at corresponding times. Taking the supremum in time and normalizing by the values at $j = 0$ gives

$$\frac{\left\|f_{\varepsilon_j}\right\|_{10/7}}{\|f\|_{10/7}} = 2^{-j/2}, \qquad \frac{\sup_t \left\|u_{\varepsilon_j}(t)\right\|_2^2}{\sup_t \|u(t)\|_2^2} = 2^{-j}, \qquad \frac{\left\|f_{\varepsilon_j}\right\|_\infty}{\|f\|_\infty} = 2^{3j}.$$

The critical $L^{5/3}$ force norm stays constant. In particular, the decay in $L^{10/7}$ coexists with an increase in the maximum force. For the circulation column of Table S1, let $\tau_j = \tau_0 2^{-j}$ and choose $R, \tau_0$ as in Corollary M1.5. At time $1 - \varepsilon_j^2\tau_j$ on the circle of radius $\varepsilon_j R\sqrt{\tau_j}$, equation (M5.6) gives the ratio $(\tau_j/\tau_0)^{-h} = 2^{jh}$. At fixed $\tau$ the ratio would instead be one for every $j$. The choice $h = 1/200$ illustrates the dependence on the exponent.

**Table S1:** Ratios from the scaling identities. Peak energy means the supremum of the kinetic energy over $0 < t < 1$. The last column assumes the exterior profile and $h = 1/200$.

| $j$ | $L^{10/7}$ force | $L^{5/3}$ force | Peak energy | Peak force | Circulation |
|---:|---:|---:|---:|---:|---:|
| 0 | 1 | 1 | 1 | 1 | 1 |
| 4 | 0.2500 | 1 | 0.06250 | $4.0960\,10^3$ | 1.01396 |
| 8 | 0.0625 | 1 | 0.003906 | $1.6777\,10^7$ | 1.02811 |
| 12 | 0.015625 | 1 | 0.0002441 | $6.8719\,10^{10}$ | 1.04247 |
| 16 | 0.003906 | 1 | 0.00001526 | $2.8147\,10^{14}$ | 1.05702 |

For $h = 1/200$ a factor of two in circulation requires 200 halvings of the remaining seed time. On the first sixteen halvings the increase is only about $5.7\%$. The relation $1 - t = \varepsilon_j^2\tau_j = \tau_0 2^{-3j}$ explains the difficulty of resolving this increase on a uniform time grid. In binary64 arithmetic with rounding to nearest and ties to even, $1 - d$ rounds to one for $0 < d \leq 2^{-54}$. We therefore retain the remaining time or its logarithm as an independent variable.

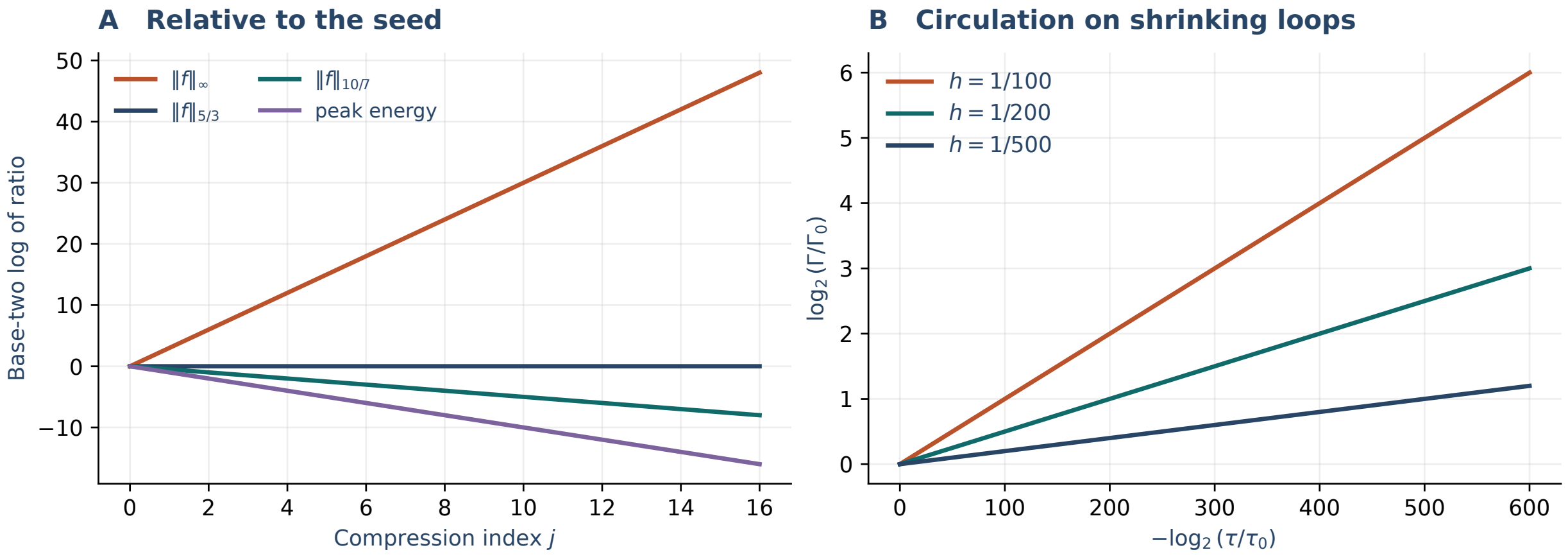

**Figure S1:** Scale laws from (M2.1) and (M5.6). Panel A gives the base-two logarithms of the ratios of the force norms and peak energy. In panel B, $\Gamma/\Gamma_0$ denotes the circulation ratio. The slope of $\log_2(\Gamma/\Gamma_0)$ against $-\log_2(\tau/\tau_0)$ is $h$.

## S2 Exterior heat quadrature

At height zero in the seed coordinates, the exterior profile has $X = r^2/(2\tau)$ and

$$u_\theta = C_e r^{-1-2h} H(4\tau/r^2), \quad H(Z) = \Gamma(1+h)^{-1} \int_0^\infty e^{-v} v^h (1+Zv)^{-h}\, \mathrm{d}v.$$

The circulation along $r = R\sqrt{\tau}$ in seed coordinates equals $2\pi C_e R^{-2h} H(4/R^2)\tau^{-h}$. This expression assumes $R^2 > 2X_{\mathrm{ext}}$ in the region of unit cutoffs of Hypothesis M5.1.

We evaluate $H$ and its first two derivatives from the integral (M5.2). With $n$ generalized Gauss–Laguerre nodes $v_i$ and weights $w_i$ for $v^h e^{-v}$, the formula is

$$H^{(m)}(Z) \simeq \frac{(-1)^m (h)_m}{\Gamma(1+h)} \sum_{i=1}^{n} w_i v_i^m (1+Zv_i)^{-h-m}.$$

Here $(h)_m$ is the rising factorial, $(h)_0 = 1$, and $m = 0, 1, 2$. Differentiation under the integral is justified by the integrable majorant $(h)_m e^{-v} v^{h+m}$ for the unnormalized integrand. We obtain reference values by adaptive integration on $(0, 1)$ and $(1, \infty)$ at 55 working digits. For a differential check, substitution into $\partial_t u_\theta = (\partial_{rr} + r^{-1}\partial_r - r^{-2})u_\theta$ gives

$$Z^2 H'' + [1 + 2(1+h)Z]H' + h(1+h)H = 0. \tag{S2.1}$$

Indeed $r\partial_r$ acts on the profile factor as $-(1+2h) - 2Z\partial_Z$, and $r^2\partial_t$ acts as $-4\partial_Z$. Alternatively, applying the left-hand side of (S2.1) to $F = e^{-v} v^h (1+Zv)^{-h}$ gives $\partial_v(hvF/(1+Zv))$. Both boundary terms vanish. The independent special-function expression $H(Z) = Z^{-1-h}\mathrm{U}(1+h, 2, 1/Z)$ for $Z > 0$ uses Tricomi's function [24]. It follows by substituting $w = Zv$ into the defining integral.

The test uses $R \in \{2, 4, 8, 16, 32, 64\}$, $Z = 4/R^2$, and $h \in \{1/500, 1/200, 1/100\}$, where $1/100$ is the upper endpoint of the range in the profile hypothesis. We use this endpoint only to test the analytic formula. The plotted curves use a separate grid of 100 logarithmically spaced radii from 2 to 128. All sampled axial vorticities have the negative sign proved in Proposition M5.2. At $h = 1/200$, $H(1/4) \simeq 0.99896447760157249$ and $H(1/16) \simeq 0.99970360828299666$. For this exponent, $H$ varies by less than $0.003$ over $0 \leq Z \leq 1$, since $H$ is decreasing and $H(0) = 1$. The vorticity involves $hH + ZH'$, so an error estimate for $H$ alone does not control the vorticity error. The residual in (S2.1) also tests the second derivative.

**Table S2:** Convergence for $h = 1/200$, $Z = 1$. The error is the maximum absolute difference from the reference over $H, H', H''$.

| Nodes | $H(1)$ | Maximum error | Absolute residual in (S2.1) |
| ---: | ---: | ---: | ---: |
| 8 | 0.997012815954 | $1.94\,10^{-6}$ | $3.95\,10^{-6}$ |
| 16 | 0.997012969138 | $3.65\,10^{-8}$ | $5.77\,10^{-8}$ |
| 32 | 0.997012970202 | $8.67\,10^{-11}$ | $1.18\,10^{-10}$ |
| 64 | 0.997012970203 | $1.23\,10^{-14}$ | $1.51\,10^{-14}$ |
| 128 | 0.997012970203 | $2.74\,10^{-17}$ | $6.65\,10^{-17}$ |

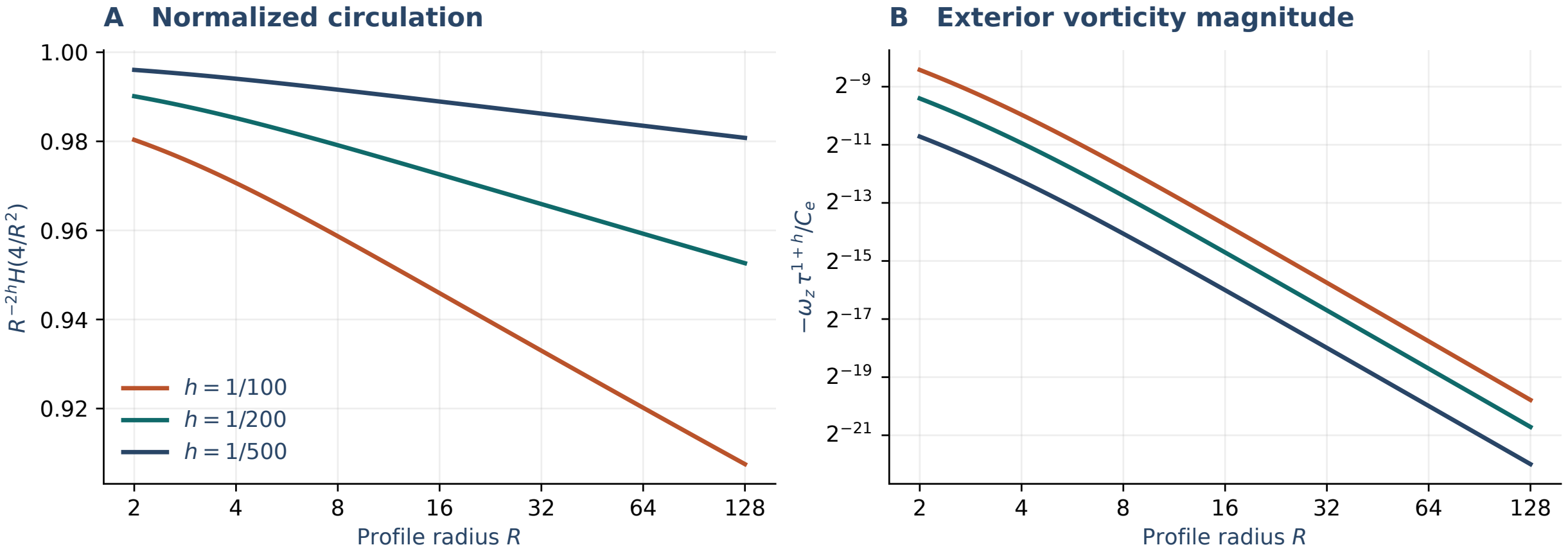

**Figure S2:** Circulation divided by $2\pi C_e \tau^{-h}$ and axial vorticity magnitude divided by $C_e \tau^{-1-h}$ on the analytic heat branch. Each color denotes the same exponent in both panels. The formulas represent the actual localized exterior only when $X \geq X_{\mathrm{ext}}$ and the physical cutoffs equal one. No numerical value of the matching radius is assumed.

For the last two columns of Table S2, each binary64 quadrature value is treated as an exact dyadic rational before we subtract the reference value and form the residual at 55 working digits. At 128 nodes, an independent Wolfram Language evaluation gives $2.7401883264\,10^{-17}$ for the largest error and $-6.6484664996\,10^{-17}$ for the signed residual. For the five node counts a second program checks 270 values against 54 distinct references using

$$H^{(m)}(Z) = (-1)^m (h)_m (1+h)_m Z^{-1-h-m} \mathrm{U}(1+h+m, 2, 1/Z).$$

The formula follows by differentiating under the integral and changing variables. It keeps the second argument of $\mathrm{U}$ fixed.

The material circle in (M5.6a) keeps its radius after the observation time. For $h = 1/200$ we evaluated its circulation ratio

$$\frac{H(4(1-\lambda)/R^2)}{H(4/R^2)}$$

by direct integration and by the Tricomi representation for $R = 2, 8, 32$ and remaining time fractions $1 - \lambda = 1/2, 1/8, 1/64, 0$. The last value denotes the one-sided limit, with $H(0) = 1$. The limiting ratios are approximately $1.00299598$, $1.00029648$ and $1.00001955$, respectively. The twelve absolute discrepancies were below $10^{-36}$ at 44 working digits. These values apply to a localized flow only for admissible radii in the exterior. The bounded gain on a given circle is compatible with the increase in Section S1, where each observation selects a different circle.

## S3 Line integration on a deformed contour

The contour estimate after Corollary M5.3 extends (M5.6) to polar graphs. Let $\rho$ be smooth, positive and $2\pi$-periodic, with $\min_\theta \rho(\theta)^2 > 2X_{\text{ext}}$. Fix $\tau > 0$ small enough for Hypothesis M5.1 to hold along the whole contour in seed coordinates. At $t = 1 - \varepsilon^2\tau$ take

$$x(\theta) = \varepsilon\sqrt{\tau}\,\rho(\theta)(\cos\theta, \sin\theta, 0).$$

Its tangent has azimuthal component $\varepsilon\sqrt{\tau}\,\rho(\theta)$. The radial component does not contribute in the exterior. Therefore its circulation is

$$\frac{\mathcal{C}_{\varepsilon,\rho}}{C_e} = \tau^{-h}B_\rho, \qquad B_\rho = \int_0^{2\pi} \rho(\theta)^{-2h} H(4/\rho(\theta)^2)\,\mathrm{d}\theta. \tag{S3.1}$$

On each compact interval $I \subset (\sqrt{2X_{\text{ext}}}, \infty)$ the function $F(r) = r^{-2h}H(4/r^2)$ has bounded derivative. For two contours taking values in $I$, the mean value theorem gives

$$|B_\rho - B_{\widetilde{\rho}}| \leq 2\pi \sup_I |F'| \, \|\rho - \widetilde{\rho}\|_\infty .$$

We take $\rho = 8 + 2\cos(3\theta)$, $h = 1/200$ and $C_e = 1$, so that (M5.2) is sampled on $6 \leq \rho \leq 10$. Application of the contour estimate to a particular localized flow requires $X_{\text{ext}} < 18$ and unit cutoffs along the contour. We evaluate the Cartesian velocity at $N$ equally spaced angles by scaling the physical points back to the seed, using 96 Gauss–Laguerre nodes for $H$. Our circulation estimate is

$$\widehat{\mathcal{C}}_N = \frac{1}{2}\sum_{k=0}^{N-1} u_\varepsilon(x_k, t) \cdot (x_{k+1} - x_{k-1})$$

where $x_k = x(2\pi k/N)$ and indices are periodic. For exact profile values the centered tangent gives an $O(N^{-2})$ error at fixed parameters. The reference uses Tricomi's function and periodic quadrature at 48 decimal digits with 64 and 128 angles. Both give $B_\rho = 6.1528874364039022$ to the digits displayed.

For $j = 0, 4, 8, 16, 32, 64, 128, 200$ set $\varepsilon = 2^{-j}$. With fixed $\tau = 2^{-20}$ the discrete value at $N = 2048$ stays at $6.59450038$. With $\tau = 2^{-20-j}$ it increases from $6.59450038$ to $13.18900075$. The corresponding reference values are $6.59450147$ and $13.18900294$. For the second sequence at $j = 200$, the absolute relative error decreases from $8.69\,10^{-4}$ at $N = 32$ to $1.66\,10^{-7}$ at $N = 2048$, with observed order $2.00030$ on the final doubling of $N$. Here $1 - t = 2^{-620}$. The factor of two in the circulation is predicted by (S3.1) since $2^{200h} = 2$.

To check the discrete integral independently, let $\Delta = 2\pi/N$. Direct projection of the centered chord on the azimuthal unit vector at $\theta_k$ gives

$$\frac{(x_{k+1} - x_{k-1}) \cdot e_\theta(\theta_k)}{2\varepsilon\sqrt{\tau}} = \sin\Delta\,[8 + 2\cos(3\theta_k)\cos(3\Delta)].$$

We also substitute $v = w/(1-w)$ in the heat integral. The resulting weight is $w^h$ and the remaining integrand, apart from the gamma factor, is

$$e^{-w/(1-w)}(1-w)^{-2-h}\bigl(1 + Zw/(1-w)\bigr)^{-h}.$$

A 96-point Gauss–Jacobi rule and the projected chord formula reproduce the 112 discrete integrals (two sequences, eight indices and seven mesh sizes) to a maximum relative discrepancy below $1.56\,10^{-15}$. This tests the implementation at fixed $N$. The error against the continuous integral remains of order two.

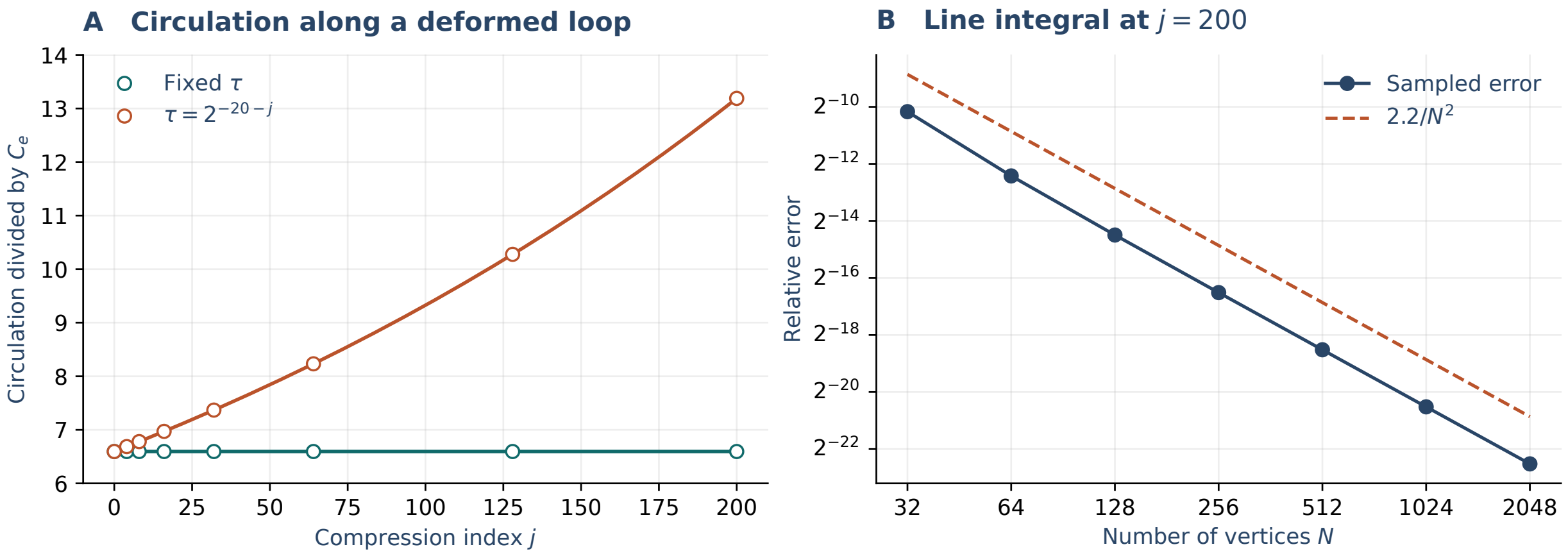

**Figure S3:** Panel A compares the centered line integral at $N = 2048$ (symbols) with (S3.1) (curves). Panel B gives the relative error for $\tau = 2^{-20-j}$ at $j = 200$. The dashed line is a slope guide.

## S3.1 The coefficient of the contour error

For the chosen contour and the function $F$ above, put $A_\rho = \int_0^{2\pi} F(\rho(\theta))/\rho(\theta)\,\mathrm{d}\theta$ and $D = 8A_\rho/B_\rho - 1$. With exact profile values, the signed relative error $e_N = \widehat{\mathcal{C}}_N/\mathcal{C}_{\varepsilon,\rho} - 1$ satisfies

$$1 + e_N = \frac{\sin\Delta}{\Delta}[1 + D(1 - \cos(3\Delta))] + O(N^{-m})$$

for each fixed positive integer $m$. Indeed, the projected chord factor in brackets in the preceding formula is $\rho(\theta_k)\cos(3\Delta) + 8(1 - \cos(3\Delta))$. The two resulting trapezoidal sums integrate smooth periodic functions. Integrating by parts $m + 2$ times bounds their Fourier coefficients at $k \neq 0$ by $C_m|k|^{-m-2}$. The trapezoidal errors are sums over nonzero multiples of $N$, hence are $O(N^{-m})$. The factors $C_e, \varepsilon, \tau$ drop out of the relative error. Taylor expansion yields

$$\begin{aligned} e_N &= d_2N^{-2} + d_4N^{-4} + O(N^{-6}), \\ d_2 &= (2\pi)^2(9D/2 - 1/6), \qquad d_4 = (2\pi)^4(1/120 - 33D/8). \end{aligned}$$

For $h = 1/200$ both coefficients are negative. To see this, write $\langle\cdot\rangle$ for angular averaging and let $q = 8/\rho - 1$. The half-angle substitution gives $D_0 = \langle q\rangle = 8/\sqrt{60} - 1$. The integral for $F$ has the factor $(\rho^2 + 4v)^{-h}$, so $F$ and $q$ are both decreasing functions of $\rho$. Averaging the product of their differences at two independent angles gives $\langle Fq\rangle \geq \langle F\rangle\langle q\rangle$ since $(F(\rho_1) - F(\rho_2))(q(\rho_1) - q(\rho_2)) \geq 0$. Moreover $q \leq 1/3$ and $F(6)/F(10) \leq (5/3)^{2h}$. Splitting $F = F(10) + (F - F(10))$ in $\langle Fq\rangle$ yields

$$\frac{1}{495} < D_0 \leq D = \frac{\langle Fq\rangle}{\langle F\rangle} \leq D_0 + \frac{(5/3)^{1/100} - 1}{3} < \frac{1}{27}.$$

The last inequality follows from $(1.006)^{100} \geq 1 + 0.6 + \binom{100}{2}(0.006)^2 > 5/3$ and $D_0 < 0.033$. The upper bound gives $d_2 < 0$, and the lower bound gives $d_4 < 0$.

Using $\phi = 3\theta$ and periodicity, we evaluated $A_\rho$ and $B_\rho$ on one period with 32 and 64 angles at 44 working digits. This gives $d_2 \simeq -0.697448754$ and $d_4 \simeq -199.883574$. For $\tau = 2^{-20-j}$ at $j = 200$ and $N = 2048$ the numerical profile gives $N^2e_N$ approximately $-0.697496407$. With exact profile values the Richardson extrapolate $(4\widehat{\mathcal{C}}_N - \widehat{\mathcal{C}}_{N/2})/3$ has signed relative error $(4e_N - e_{N/2})/3 = -4d_4N^{-4} + O(N^{-6})$. The measured absolute relative error at $N = 2048$ is $4.54\,10^{-11}$ with final observed order 3.99990. A fixed error in the profile quadrature can ultimately limit this improvement.

## S4 A nonlinear control with force amplitude tending to zero

We now keep the spatial and temporal profiles fixed and vary only the amplitude. Consider a separate periodic problem on $\mathbb{T}^3$ with period $2\pi$, $\nu = 0.1$, zero velocity at $t = 0$ and

$$
\begin{aligned}
f_\alpha &= \alpha\chi(t)(-4\sin 2y, 4\sin x, 2\cos(x+y)), \\
\sigma &= (t - 1/8)/(3/4), \qquad \chi(t) = \begin{cases} \exp(4 - 1/[\sigma(1-\sigma)]) & 0 < \sigma < 1, \\ 0 & \text{otherwise.} \end{cases}
\end{aligned}
$$

The force and initial data are independent of height. The solution with the same symmetry satisfies a closed two-dimensional system. Writing $u = (\psi_y, -\psi_x, w)$, $v = (\psi_y, -\psi_x)$ and $\Omega = -\Delta_h\psi$, one obtains

$$
\begin{aligned}
\Omega_t + \operatorname{div}_h(v\Omega) &= \nu\Delta_h\Omega + \alpha\chi(4\cos x + 8\cos 2y), \\
w_t + \operatorname{div}_h(vw) &= \nu\Delta_h w + 2\alpha\chi\cos(x+y).
\end{aligned}
$$

The horizontal field obeys the two-dimensional Navier–Stokes equations. The vertical component satisfies a forced advection–diffusion equation and does not enter the vorticity balance for $\Omega$. In particular, none of the modes in $\sin x \sin 2y$ is forced directly.

At $t = 1$ we measure circulation around the rectangle $D = [-\pi/3, \pi/3] \times [-\pi/6, \pi/6]$ with upward normal, and the coefficient of the mixed harmonic,

$$
\mathcal{C}_{\mathrm{rec}} = \int_D \Omega(x, y, 1)\,\mathrm{d}x\,\mathrm{d}y, \qquad \mathcal{I} = 4\langle \Omega(\cdot, 1)\sin x \sin 2y\rangle.
$$

Here $\langle\cdot\rangle$ denotes the normalized horizontal average, so $\langle \sin^2 x \sin^2 2y\rangle = 1/4$. The first identity follows from Stokes’ theorem.

We justify the expansion at $\alpha = 0$ on the mean-zero subspace of $X = C([0,1]; H^m(\mathbb{T}^2))$, $m > 2$. Write $\mathcal{V}F = (\partial_y, -\partial_x)(-\Delta_h)^{-1}F$. The mild equation is $\Omega = \alpha\Omega_1 + \mathcal{Q}(\Omega, \Omega)$, where $\Omega_1$ is the linear response at unit amplitude and

$$
\mathcal{Q}(F, G)(t) = -\int_0^t e^{\nu(t-s)\Delta_h} \operatorname{div}_h\big((\mathcal{V}F)(s)G(s)\big)\,\mathrm{d}s.
$$

The boundedness of $\mathcal{V}$ on $X$, the algebra property of $H^m$ and the integrable derivative bound $C_\nu(t-s)^{-1/2}$ give $\|\mathcal{Q}(F,G)\|_X \leq C\,\|F\|_X\,\|G\|_X$. For $r > 0$ with $4Cr\,\|\Omega_1\|_X < 1$ and $|\alpha| \leq r$ the fixed point map is a contraction of the closed ball of radius $2r\,\|\Omega_1\|_X$ into itself. Its iterates from zero are polynomials in complex $\alpha$ and converge uniformly on this disk. Thus the solution is analytic for $|\alpha| < r$.

Let $S(x,y) = (-x,y)$. The stream function $-\psi_\alpha \circ S$ gives velocity $S(v_\alpha \circ S)$ and vorticity $-\Omega_\alpha \circ S$. The source is even in $x$, so this pair solves the horizontal equations with amplitude $-\alpha$. By uniqueness, $\Omega_{-\alpha} = -\Omega_\alpha \circ S$. Since $D$ is invariant under $S$ and $\sin x \sin 2y$ changes sign, $\mathcal{C}_{\mathrm{rec}}$ is odd in $\alpha$ and $\mathcal{I}$ is even.

For $j = 1, 4$ define

$$
H_j(t) = \int_0^t e^{-j\nu(t-s)}\chi(s)\,\mathrm{d}s, \qquad K(t) = \int_0^t e^{-5\nu(t-s)}H_1(s)H_4(s)\,\mathrm{d}s.
$$

The coefficients of $\alpha$ in vorticity and velocity are

$$
\Omega_1 = 4H_1\cos x + 8H_4\cos 2y, \qquad v_1 = (-4H_4\sin 2y, 4H_1\sin x).
$$

Consequently $-v_1 \cdot \nabla_h \Omega_1 = (64 - 16) H_1 H_4 \sin x \sin 2y$. The Laplace eigenvalue of this mode is $-5$, hence $\Omega_2 = 48K \sin x \sin 2y$ is the coefficient of $\alpha^2$. Integration over $D$ and projection onto the mixed harmonic give, with $H_1, H_4, K$ evaluated at $t = 1$,

$$\mathcal{C}_{\mathrm{rec}} = \alpha \frac{4\pi\sqrt{3}}{3} (H_1 + 2H_4) + O(\alpha^3), \tag{S4.1}$$

$$\mathcal{I} = 48\alpha^2 K + O(\alpha^4). \tag{S4.2}$$

Here $\int_{-\pi/3}^{\pi/3} \cos x \, \mathrm{d}x = \sqrt{3}$, $\int_{-\pi/6}^{\pi/6} \cos 2y \, \mathrm{d}y = \sqrt{3}/2$, and the second-order harmonic integrates to zero. The parity relations determine the orders of the two remainders. Since $\chi$ is nonnegative and positive on $(1/8, 7/8)$, both leading coefficients are strictly positive.

**Table S3:** Periodic control at $t = 1$ with $72^2$ grid points and 384 uniform time intervals. The continuum limits as $\alpha \to 0$ in the last two columns are approximately $5.40953852$ and $1.35812083$, respectively.

| $\alpha$ | $\mathcal{C}_{\mathrm{rec}}$ | $\mathcal{I}$ | $\mathcal{C}_{\mathrm{rec}}/\alpha$ | $\mathcal{I}/\alpha^2$ |
| ---: | ---: | ---: | ---: | ---: |
| 1 | 5.153325 | 1.264584 | 5.153325 | 1.264584 |
| 1/2 | 2.672127 | 0.333679 | 5.344253 | 1.334718 |
| 1/4 | 1.348283 | 0.084517 | 5.393134 | 1.352270 |
| 1/8 | 0.675679 | 0.021198 | 5.405432 | 1.356658 |
| 1/16 | 0.338032 | 0.005304 | 5.408512 | 1.357755 |
| 1/32 | 0.169040 | 0.001326 | 5.409282 | 1.358029 |
| 1/64 | 0.084523 | 0.000332 | 5.409474 | 1.358098 |

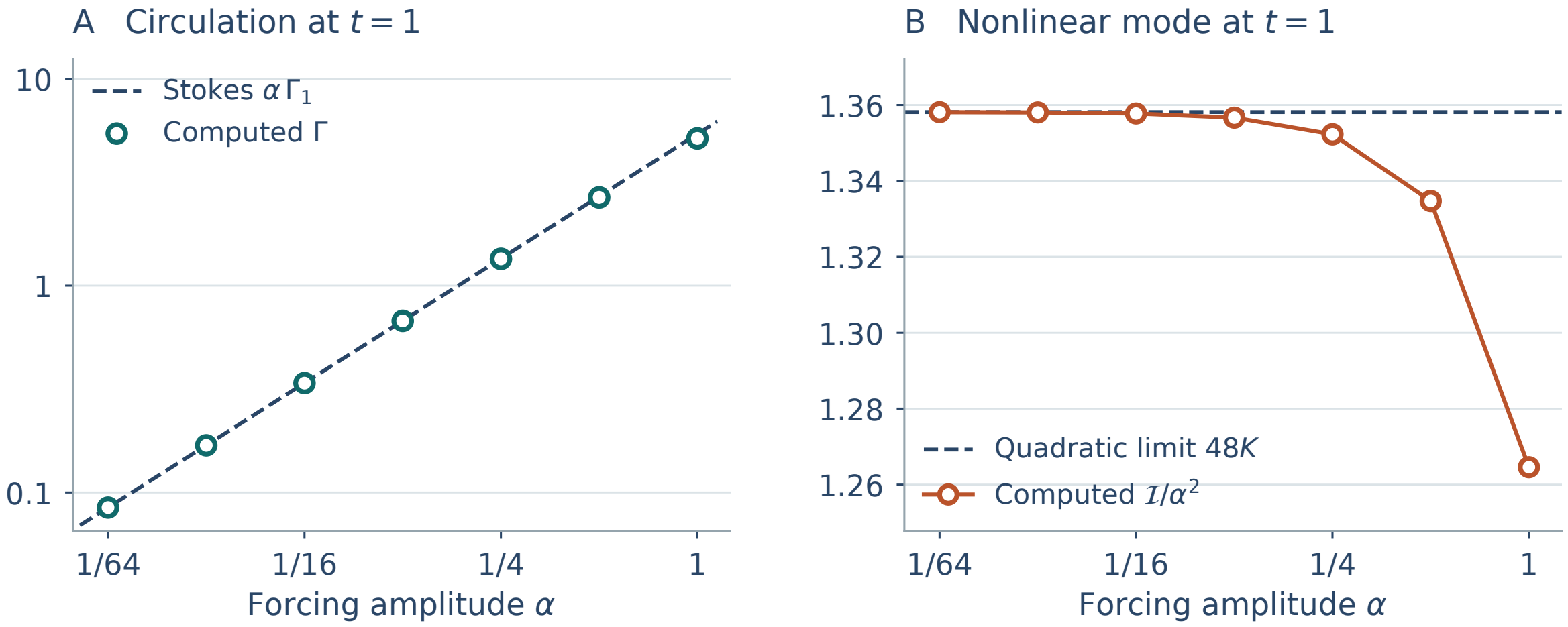

**Figure S4:** Periodic flow with fixed force shape. In panel A, $\Gamma = \mathcal{C}_{\mathrm{rec}}$ and $\Gamma_1$ is the coefficient of $\alpha$ in (S4.1). Panel B isolates the contribution of the mixed mode in (S4.2).

For the reference coefficients in Table S3 we compared temporal quadrature with numerical integration of $H_j' = \chi - j\nu H_j$, $K' = H_1 H_4 - 5\nu K$, all with zero initial data. In the nonlinear computation we evaluate each flux on an $N^2$ grid, differentiate in Fourier space and retain $|k_i| < N/3$ by the two-thirds rule [33]. We set both means to zero, advance by the classical fourth-order Runge–Kutta method with time increment $1/M$ and integrate the resulting trigonometric polynomial for $\Omega$ exactly over $D$.

At $\alpha = 1$, the time study fixes $N = 72$ and uses $M = 48, 96, 192, 384, 768$. The final doubling changes $\mathcal{C}_{\mathrm{rec}}$ and $\mathcal{I}$ by $5.23\,10^{-11}$ and $1.86\,10^{-10}$. The observed orders $\log_2 |(Q_{192} - Q_{384})/(Q_{384} - Q_{768})|$ for the two observables $Q$ are 3.998 and 4.000. The spatial study fixes $M = 384$ and uses $N = 24, 36, 48, 72, 96$. From 24 to 96 the circulation changes by $6.175\,10^{-6}$, and the difference between 72 and 96 is below $3\,10^{-15}$ in this run. These differences measure sensitivity to refinement. They supply no a priori bound for the continuum error.

For $\alpha = 1/64$ the relative discrepancies from (S4.1) and (S4.2) at leading order are $1.19\,10^{-5}$ and $1.68\,10^{-5}$. Thus the computed circulation approaches the linear law on a fixed rectangle. The constant circulation in (M5.6) concerns a shrinking circle at fixed remaining seed time.

## S4.1 Independent evolution of the velocity

The second solver eliminates pressure by the Leray projection. For $k = (k_1, k_2, 0) \neq 0$ it evolves complex coefficients $U_k \in \mathbb{C}^3$ according to

$$\dot{U}_k = -\nu |k|^2 U_k + \left( I - \frac{k \otimes k}{|k|^2} \right) \left( \widehat{f}_k - i \sum_{\ell+m=k} (k \cdot U_\ell) U_m \right).$$

The mode $U_0$ vanishes. We extend all coefficients by zero outside the retained square and evaluate the sum by linear convolution, avoiding wrap-around. The adaptive DOP853 method starts at $t = 1/8$, when the field is still zero, with maximum time increment $1/96$, relative tolerance $5\,10^{-13}$ and absolute tolerance $2\,10^{-15}\alpha$.

On an edge of length $2a$ a Fourier mode of tangential frequency $j$ contributes $L_j(a) = 2\sin(ja)/j$, continued at $j = 0$ by $2a$. Summing the four oriented edge integrals of the velocity at time one gives, with $a = \pi/3$, $b = \pi/6$,

$$\mathcal{C}_{\mathrm{rec}} = 2i \sum_k \left[ \sin(k_1 a) L_{k_2}(b)\, U_{k,2} - \sin(k_2 b) L_{k_1}(a)\, U_{k,1} \right].$$

The analogous expression for the interaction is $\mathcal{I} = 2\,\mathrm{Re}(\widehat{\Omega}_{1,-2} - \widehat{\Omega}_{1,2})$ with $\widehat{\Omega}_k = i(k_1 U_{k,2} - k_2 U_{k,1})$. By Parseval, the root-mean-square values of $w$ and $\Omega$ are the $\ell^2$ norms of $(U_{k,3})_k$ and $(\widehat{\Omega}_k)_k$.

**Table S4:** Absolute discrepancies for the periodic test. Column two takes the largest difference between the two evolution methods over seven amplitudes at $|k_i| \leq 23$. Column three compares velocity runs at $\alpha = 1$ with cutoffs 23 and 31.

| Observable | Two formulations | Higher cutoff |
|---|---:|---:|
| Circulation | $5.58\,10^{-11}$ | $8.88\,10^{-15}$ |
| Interaction | $1.98\,10^{-10}$ | $4.44\,10^{-15}$ |
| Vertical speed, RMS | $3.67\,10^{-12}$ | $5.55\,10^{-16}$ |
| Axial vorticity, RMS | $1.54\,10^{-11}$ | $2.44\,10^{-15}$ |

The largest final divergence defect $\max_k |k \cdot U_k(1)|$ was $8.33\,10^{-17}$. Both methods approximate the same finite-dimensional system at matched cutoff. The higher-cutoff test addresses spatial truncation at one amplitude. The observed agreement is specific to this regular, height-independent flow.

## S4.2 Higher coefficients and temporal resolution

The parity relations above reduce the calculation to three coefficients for each observable through degree six. Let $\omega_{d,k}(t)$ be the coefficient of $\alpha^d e^{ik\cdot(x,y)}$ in $\Omega$, with $k \in \mathbb{Z}^2$. The mean vanishes. The velocity multiplier is

$i(k_2, -k_1)/|k|^2$. For $k \neq 0$ this gives

$$(\partial_t + \nu|k|^2)\omega_{d,k} = \mathbf{1}_{d=1}\chi(t)\widehat{g}_k + \sum_{p=1}^{d-1} \sum_{\substack{\ell+m=k \\ \ell,m\neq 0}} \frac{\ell_2 m_1 - \ell_1 m_2}{|\ell|^2}\, \omega_{p,\ell}\omega_{d-p,m}, \quad g = 4\cos x + 8\cos 2y.$$

At order $d$ the possible frequencies are sums of $d$ frequencies from $g$. This follows by induction from the recursion and zero initial data. In particular $|k_1| + |k_2|/2 \leq d$ and $k_2$ is even. Through degree six the full set of possible frequencies is retained by the $72^2$ scheme. The recursion requires no spatial grid.

The solution vanishes up to $t = 1/8$. On each interval $[t_0, t_1]$ of the partition $1/8, 7/8, 1$ let $G_{d,k}$ denote the right-hand side of the recursion. We use

$$\omega_{d,k}(t) = e^{-\nu|k|^2(t-t_0)} \left[ \omega_{d,k}(t_0) + \int_{t_0}^{t} e^{\nu|k|^2(s-t_0)} G_{d,k}(s)\, \mathrm{d}s \right].$$

In increasing order of $d$ we integrate the Chebyshev–Lobatto interpolant of the entire integrand. The two observables at $t = 1$ have the expansions

$$\begin{aligned} \mathcal{C}_{\mathrm{rec}}/\alpha &= C_1 + C_3\alpha^2 + C_5\alpha^4 + O(\alpha^6), \\ \mathcal{I}/\alpha^2 &= I_2 + I_4\alpha^2 + I_6\alpha^4 + O(\alpha^6). \end{aligned}$$

The computed coefficients are

$$\begin{aligned} C_3 &\simeq -0.2629347411, & C_5 &\simeq 0.0073381176, \\ I_4 &\simeq -0.09361399994, & I_6 &\simeq -0.00002064094. \end{aligned}$$

Increasing the degree from 128 to 256 on each interval changed the six coefficients by less than $10^{-14}$ in this run.

Let $\mathcal{I}_{h_t}$ denote the computed interaction at $t = 1$ with time increment $h_t = 1/M$. The coefficient $I_{2,h_t}$ of $\alpha^2$ in this approximation follows by applying the same Runge–Kutta stages to the equations for $H_1, H_4, K$. Indeed, at each stage multiplication of the first-order vorticity and velocity supplies the entire second-order advective term. To isolate the fourth coefficient we compare

$$Q_4 = \frac{\mathcal{I}_{h_t}/\alpha^2 - I_2}{\alpha^2}, \qquad Q_{4,h_t} = \frac{\mathcal{I}_{h_t}/\alpha^2 - I_{2,h_t}}{\alpha^2}, \qquad Q_4 - Q_{4,h_t} = \frac{I_{2,h_t} - I_2}{\alpha^2}.$$

The difference $I_{2,h_t} - I_2$ is about $2.22\,10^{-10}$ for $M = 384$ and $1.39\,10^{-11}$ for $M = 768$. At $\alpha = 1/64$ the former contributes $9.11\,10^{-7}$ to $Q_4$. In this case $|Q_4 - I_4| \simeq 9.06\,10^{-7}$ and $|Q_{4,h_t} - I_4| \simeq 5.06\,10^{-9}$. The remaining difference is consistent with $I_6\alpha^2$. This correction removes the term amplified by $\alpha^{-2}$ in the quotient while leaving the computed trajectory unchanged.

## S5 Convergence of the moving velocity and pressure

We compare the moving expansion with two exact, time-dependent heat columns. In (M7.3) take the initial time $-1$ and

$$q_\delta = 1 + 4\delta^2(s+1), \qquad B = q_\delta^{-2} e^{-r^2/q_\delta}, \qquad G = B(1 - r^2/q_\delta).$$

To check these profiles, put $K_d(r, q) = q^{-d/2} e^{-r^2/q}$. Direct differentiation gives $4\partial_q K_d = \partial_{rr} K_d + (d-1)r^{-1}\partial_r K_d$. Thus $B = K_4$ and $G = -\partial_q K_2$, evaluated at $q = q_\delta$, solve (M7.3) with $\mu = \delta^2$. The horizontal integral of $G$ is zero because $K_2$ has integral $\pi$ for every $q > 0$. This test concerns the infinite column before localization. At a fixed radius $R > 0$ the angular speed is $B(R, s)$. Integrating from zero gives

$$\theta_\delta(s) = \frac{e^{-R^2/q_\delta(s)} - e^{-R^2/q_\delta(0)}}{4\delta^2 R^2}.$$

Writing $q = q_\delta(s)$ and $q_0 = q_\delta(0)$, we evaluate the numerator as $e^{-R^2/q_0}\,\mathrm{expm1}(4R^2\delta^2 s/(qq_0))$. The formula uses $q - q_0 = 4\delta^2 s$ and avoids subtracting nearly equal exponentials or reciprocals. Axial translation has no effect on a column independent of height. The limiting functions are $b(R) = e^{-R^2}$ and $g(R) = (1 - R^2)e^{-R^2}$.

Let $Y_\delta$ be the column trajectory with $Y_\delta(0) = Re_1$, and $V_\delta = BJY + Ge_3$ as in (M7.4). We evaluate the quotient

$$V^{\mathrm{mov}} = \delta^{-1}\big[V_\delta(Y_\delta + \delta\xi, s) - V_\delta(Y_\delta, s)\big]$$

from (M6.11) on uniform grids of $17, 33, 65$ points in each of $\xi_1, \xi_2, s \in [-1, 1]$, with $\xi_3 = 0$. Let $E_0$ be the maximum sampled Euclidean norm of $V^{\mathrm{mov}} - A(s)\xi$ and let $E_1$ be the corresponding error after also subtracting $\delta O(s)W(O(s)^T\xi)$ from (M6.9). We take $\delta = 2^{-j}$ for $3 \le j \le 11$ and report $p_i = \log_2(E_i(2\delta)/E_i(\delta))$ for $j > 3$.

**Table S5:** Moving-column approximation at $\delta = 2^{-11}$, with 65 samples per coordinate.

| $R$ | $E_0$ | $p_0$ | $E_1$ | $p_1$ |
|---:|---:|---:|---:|---:|
| 0.35 | $1.65355\,10^{-3}$ | 1.00319 | $1.00495\,10^{-5}$ | 2.00043 |
| 0.80 | $1.04431\,10^{-3}$ | 1.00395 | $7.2530\,10^{-6}$ | 2.00113 |
| 1.40 | $4.02236\,10^{-4}$ | 1.00521 | $2.25601\,10^{-6}$ | 2.00005 |

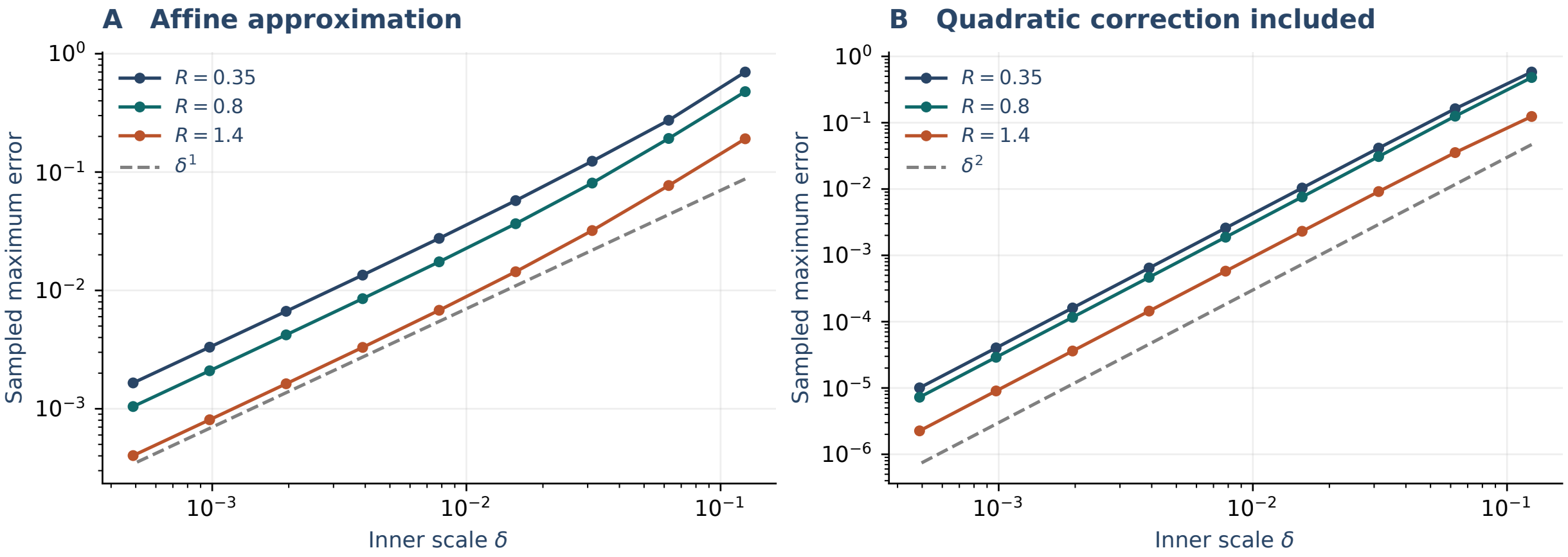

**Figure S5:** Sampled errors $E_0$ and $E_1$ for an unforced column with 65 points per coordinate. The dashed lines are slope guides $0.7\delta$ and $3\delta^2$, respectively.

A separate implementation rotates the position into the instantaneous particle frame first. For $(x, y)$ the horizontal coordinates in that frame, the change in squared radius is $2R\delta x + \delta^2(x^2 + y^2)$. This gives the Gaussian increment by a single call to $\mathrm{expm1}$ with argument $-[2R\delta x + \delta^2(x^2 + y^2)]/q$. Over three grids, three radii, nine values of $\delta$ and two errors, the largest absolute difference between the two sets of 162 maxima is $1.92\,10^{-13}$ to three significant figures.

At $R = 0.8$ and $\delta = 2^{-11}$ the ratio $E_0/E_1$ is about 144. Across the three radii the sampled orders approach one and two, respectively. For a second computation with $\nu = 0.73$ and $R = 0.84$, let

$$q = 1 + 4\nu\delta^2(s+1), \qquad B = 1.37q^{-2}e^{-r^2/q}, \qquad G = -0.63q^{-1}e^{-r^2/q}.$$

This choice gives $\mu = \nu\delta^2$ and $\int_{\mathbb{R}^2} G\,\mathrm{d}Y_h = -0.63\pi$. It tests the unlocalized column only. In this example $\Pi = -qB^2/4$ since $\Pi_r = rB^2$. The exact pressure in the accelerated frame is

$$P^{\mathrm{mov}} = \frac{\Pi(|(Y_\delta + \delta\xi)_h|, s) - \Pi(R, s)}{\delta^2} + \frac{Y_\delta''(s) \cdot \xi}{\delta}.$$

The components of $Y_\delta''$ in the instantaneous radial, azimuthal and axial directions are $(-RB^2, R\partial_s B, \partial_s G)$ at $r = R$. Write $(x, y, z)$ for the components of $\xi$ in this basis. Since $\Pi_r(R, s) = RB^2$, the first term of $P^{\mathrm{mov}}$ contributes $RB^2x/\delta$ at order $\delta^{-1}$, exactly canceled by the radial acceleration. The two remaining acceleration components contribute

$$\frac{R\partial_s B\, y + \partial_s G\, z}{\delta} = \nu\delta\big[(RB_{rr} + 3B_r)y + (G_{rr} + G_r/R)z\big]_{r=R}.$$

Thus only the linear terms in $P_1$ in (M6.10) acquire a factor $\nu$ for this comparison.

We used 46 working digits, $\delta = 2^{-j}$ for $4 \le j \le 11$, and the six samples given by the Cartesian product of

$$s \in \{-0.8, 0.1, 0.95\}, \qquad \xi \in \{(0.6, -0.8, 0.4), (-0.75, 0.2, -0.9)\}.$$

We take the maximum Euclidean velocity error and maximum absolute pressure error over these six points. The final dyadic orders were $0.99852$ and $0.99886$ at leading order, and $2.00005$ and $2.00456$ after the first correction. These errors test the formulas on the selected points. Uniform estimates on compact sets for the families of the paper are proved separately in Theorems M6.3 and M7.1.

## S6 The axial comparison

We evaluate the parameters of the deformation in (M5.8) and of the exact unforced comparison in (MA.1). For $D = 1/2 - h$ and $A = 1/2 + h$ we first solve

$$D\eta_* + (1 - \eta_*^2)(4\eta_* + j_0) = 0, \qquad -j_0/4 < \eta_* < 0.$$

At $-j_0/4$ and $0$ the left-hand side equals $-Dj_0/4$ and $j_0$, respectively. On this interval its derivative $D + 4(1 - \eta^2) - 2\eta(4\eta + j_0)$ is positive for the parameters below. The root is therefore unique in the bracket. Proposition M5.5 gives the stretching exponent, and Proposition MA.1 gives the Kummer parameter,

$$\kappa = \frac{4(1 - \eta_*^2)^2 + 2AD\eta_*^2}{1 - 2h\eta_*^2}, \qquad a = 1 - \frac{h}{\kappa - 1}.$$

For the illustrative pair $h = 1/200$, $j_0 = 1/50$ we get $\eta_* \simeq -0.004449378508888406$, $\kappa \simeq 3.999852315159$ and $a \simeq 0.998333251282$. The limiting signed ratio of diffusion to stretching is $(1 + h)/\kappa - 1 \simeq -0.7487407232$. Thus about $74.87\%$ of axial stretching is offset asymptotically by diffusion on this path for the chosen parameters.

For each of the nine pairs from $h \in \{0.002, 0.005, 0.009\}$ and $j_0 \in \{0.01, 0.02, 0.05\}$ we tested 500 logarithmically spaced arguments $10^{-4} \le \chi \le 80$. With $F(\chi) = M(a, 2, -\chi)$, the derivatives used were

$$F' = -\tfrac{a}{2}M(a + 1, 3, -\chi), \qquad F'' = \tfrac{a(a+1)}{6}M(a + 2, 4, -\chi).$$

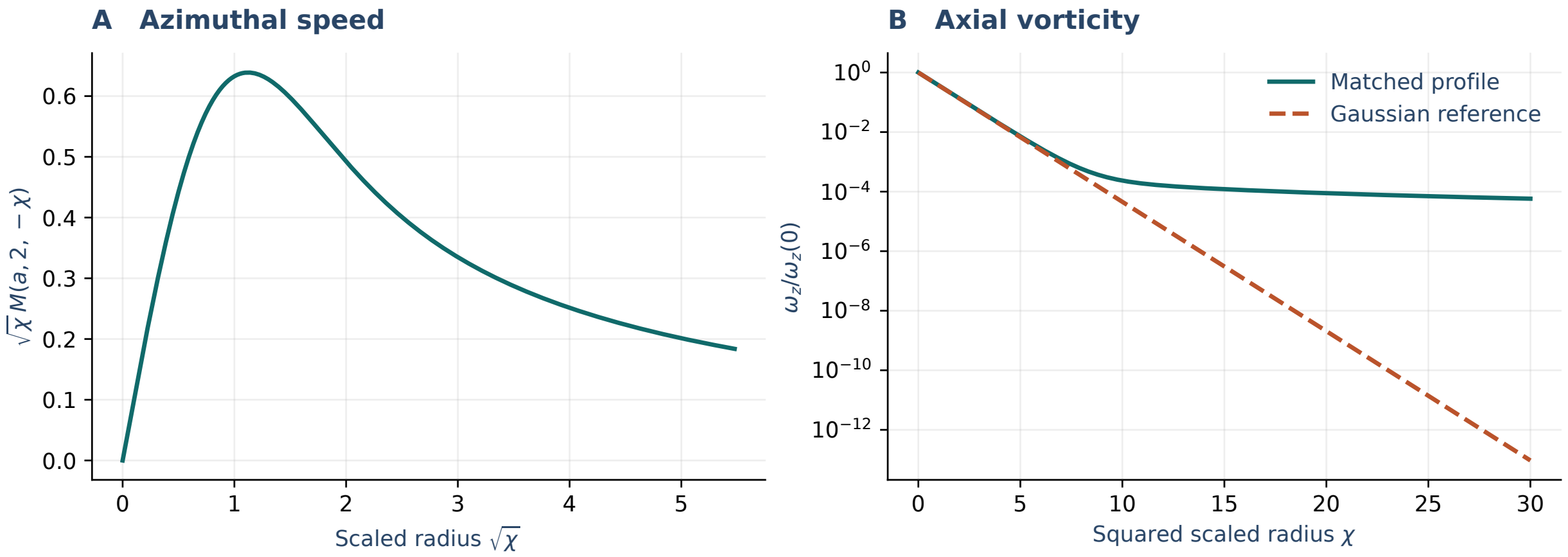

**Figure S6:** Unforced axial comparison for $h = 1/200$ and $j_0 = 1/50$. Panel A gives the normalized azimuthal velocity. Panel B compares the normalized vorticity with the limiting Gaussian at $a = 1$. The imposed linear strain has infinite total energy.

Separate special-function evaluations gave maximum absolute residuals below $1.34\,10^{-15}$ for $F + \chi F' - M(a, 1, -\chi)$ and $1.23\,10^{-15}$ for $\chi F'' + (2 + \chi)F' + aF$. For $0 < a < 1$ the positive integral representation gives $M(a, 1, -\chi) \sim \chi^{-a}/\Gamma(1 - a)$ as $\chi \to \infty$, by splitting the integral at $1/2$ and rescaling near zero. For fixed $\chi$ the profile tends to $e^{-\chi}$ as $a \uparrow 1$. For each $a < 1$ in the test the algebraic tail eventually exceeds the Gaussian, as seen in the logarithmic plot.

For a check over the whole grid, we use the transformation $M(a, b, -\chi) = e^{-\chi}M(b - a, b, \chi)$ and sum the positive-argument series through degree 320. For $(a', b')$ equal to $(a, 1)$, $(a, 2)$, $(a + 1, 3)$ or $(a + 2, 4)$, the ratio of successive terms is

$$\frac{b' - a' + m}{b' + m}\frac{\chi}{m + 1} \leq \frac{80}{321} \qquad (m \geq 320).$$

The positive tail is therefore bounded by the degree-320 term times $80/(321 - 80)$ in exact arithmetic. Over the 18,000 function evaluations the largest relative discrepancy of the two implementations was $1.55\,10^{-13}$ to three significant figures. The series check concerns the comparison column of Appendix M A. Under the hypotheses of Proposition M5.5 the comparison matches the velocity and its gradient along the axial trajectory for $t$ sufficiently close to one.

## S7 Direct evaluation of a compressed force

To evaluate (M2.1) we may supply $d = 1 - t$ directly and form $s_\varepsilon = 1 - d/\varepsilon^2$. This avoids rounding $t$ to one. If $d/\varepsilon^2$ is itself too small to resolve $s_\varepsilon$ in this way, a singular profile must be evaluated directly in terms of $\tau = d/\varepsilon^2$. For the present test we use a smooth force. We take $Jx = (-x_2, x_1, 0)$ and the regular compact swirl $u = a(t)b(|x|^2)Jx$, $p = 0$, with

$$b(v) = \exp(1 - 1/(1 - v)) \;\; (0 \leq v < 1), \qquad a(t) = b(4(t - 3/4)^2),$$

and $b(v) = 0$ for $v \geq 1$. With $v = |x|^2$, the velocity is divergence free since $Jx \cdot \nabla b = 0$ and $\operatorname{tr} J = 0$. The force that produces this flow from rest is

$$f = \left[a'b - \nu a(10b' + 4vb'')\right]Jx - a^2b^2(x_1, x_2, 0).$$

Indeed $\Delta b = 6b' + 4vb''$ and $2(\nabla b \cdot \nabla)Jx = 4b'Jx$. The quadratic term is $a^2b^2J^2x$, which gives the displayed sign.

For $\varepsilon = 2^{-j}$ with $j = 0, 2, 4, 6, 8$, the preterminal support lies in $0 \le r \le \varepsilon$ and $0 \le 1 - t \le 3\varepsilon^2/4$, with $r = |x|$. We use 64 Gauss–Legendre nodes in each of $r$, the polar cosine and $1 - t$, and integrate the azimuth exactly. On the reference cube $[-1, 1]^3$, the radial and time Jacobian factors are $\varepsilon/2$ and $3\varepsilon^2/8$, in addition to the volume factor $r^2$. At $\varepsilon = 1/256$ the ratios to the unit-scale norms are $0.06250000000000004$, $1.0000000000000009$ and $16$ in $L^{10/7}, L^{5/3}, L^2$, respectively. After rescaling, the quadrature nodes and weights coincide with those at unit scale up to the exact powers of $\varepsilon$. Any common multiplicative quadrature bias consequently cancels in the ratios.

## S7.1 Quadrature of the individual norms

An independent calculation removes the angular variables analytically. Put $q = 2(t - 3/4)$, $v = r^2$ with $r = |x|$, and $m = a(t)b(v)$. The azimuthal and centripetal directions are orthogonal. At viscosity one, on the interior of the support, divide the azimuthal coefficient by $m$. Inserting $a'/a = -4q/(1 - q^2)^2$, $b'/b = -(1 - v)^{-2}$ and $b''/b = (1 - v)^{-4} - 2(1 - v)^{-3}$ gives

$$L = \frac{10 - 16v + 2v^2}{(1 - v)^4} - \frac{4q}{(1 - q^2)^2}, \qquad |f| = r \sin\vartheta \, m\sqrt{L^2 + m^2}.$$

The polar angle is $\vartheta$. The restriction $t < 1$ cuts off the upper time limit at $q = 1/2$. Integrating the angular factor and using $\mathrm{d}t = \mathrm{d}q/2$ gives

$$\|f\|_p^p = \pi \, \mathrm{B}(1/2, 1 + p/2) \int_0^1 \int_{-1}^{1/2} r^{2+p} \left[ m\sqrt{L^2 + m^2} \right]^p \, \mathrm{d}q \, \mathrm{d}r.$$

The derivative of $4q/(1 - q^2)^2$ is $4(1 + 3q^2)/(1 - q^2)^3 > 0$. Thus for fixed $r$ the coefficient $L$ has at most one zero in $-1 < q < 1/2$. We split the time quadrature at this zero when it exists. To locate the corresponding radial transition, write $A(v) = (10 - 16v + 2v^2)/(1 - v)^4$. Its derivative is $4(v^2 - 11v + 6)/(1 - v)^5$. Hence $A$ increases to a unique maximum on $(0, 1)$ and then decreases to $-\infty$. Since $A(0) = 10 > 32/9$, the equation $A(r^2) = 32/9$ obtained at $q = 1/2$ has exactly one solution in $(0, 1)$. We split the radial integral there. Both integrations use adaptive Gauss–Kronrod rules with relative tolerance $\zeta$ and absolute tolerance $10^{-3}\zeta$. Reducing $\zeta$ from $10^{-7}$ to $10^{-10}$ changes each computed norm by at most $2.40\,10^{-9}$ in relative terms.

**Table S6:** Preterminal force norms at unit scale. The discrepancy is relative to the adaptive computation at the smaller tolerance.

| $p$ | Adaptive | Tensor rule | Relative discrepancy |
|:---:|---:|---:|---:|
| $10/7$ | 10.54730619664 | 10.54494279837 | $2.24\,10^{-4}$ |
| $5/3$ | 10.02245364031 | 10.02167682995 | $7.75\,10^{-5}$ |
| $2$ | 9.62517291589 | 9.62517291581 | $8.64\,10^{-12}$ |

At $p = 10/7$ the tensor result lies about $0.0224\%$ below the adaptive value despite the agreement of the scale ratios to near machine precision. Table S6 reports differences between rules, without assigning a certified error to the adaptive reference.

# S8 Low frequencies at the time endpoint

The proof of Theorem M1.3 at $q = \infty$ uses an extension $f^\circ$ of the inserted seed force with zero spatial mean at every time. The extension leaves the preterminal force unchanged. The additional cutoff term $H_\varepsilon$ in (M2.9) has zero mean by construction. The reference force being approximated need not have this property. A fixed-time test in $H^{-2}(\mathbb{R}^3)$ isolates the effect of this condition. In the unitary Fourier convention take the Schwartz fields

$$\widehat{A}_\varepsilon = e^{-\varepsilon^2|\xi|^2/2} e_3, \qquad \widehat{B}_\varepsilon = i\sqrt{3/2}\,\varepsilon(\xi \times e_3)e^{-\varepsilon^2|\xi|^2/2}.$$

Both have the form $\widehat{Q}(\varepsilon\xi)$ associated with the spatial scaling $\varepsilon^{-3}Q(x/\varepsilon)$. At $\xi = 0$ the two values are $e_3$ and $0$, respectively. Their squared norms satisfy

$$\begin{aligned}
P(\varepsilon) = \|A_\varepsilon\|_{H^{-2}}^2 &= 4\pi \int_0^\infty \frac{r^2 e^{-\varepsilon^2 r^2}}{(1+r^2)^2}\,\mathrm{d}r \\
&= \pi^2 \left[(1+2\varepsilon^2)e^{\varepsilon^2}\operatorname{erfc}(\varepsilon) - 2\varepsilon/\sqrt{\pi}\right], \\
\|B_\varepsilon\|_{H^{-2}}^2 &= -\tfrac{1}{2}\varepsilon P'(\varepsilon) \sim 2\pi^{3/2}\varepsilon.
\end{aligned}$$

Indeed, writing $(r^2 + a^2)^{-1}$ as a Laplace integral and integrating the Gaussian gives

$$I(a) = \int_0^\infty \frac{e^{-\varepsilon^2 r^2}}{r^2 + a^2}\,\mathrm{d}r = \frac{\pi}{2a} e^{a^2\varepsilon^2}\operatorname{erfc}(a\varepsilon), \qquad a > 0.$$

Since $r^2/(1+r^2)^2 = (1+r^2)^{-1} - (1+r^2)^{-2}$, we have $P = 4\pi[I(1) + I'(1)/2]$, where the prime on $I$ denotes differentiation in $a$. For $B_\varepsilon$ the angular average of $|\xi \times e_3|^2$ is $2r^2/3$, yielding the stated derivative with respect to $\varepsilon$. Differentiation for positive parameters follows by Gaussian domination. In particular $P(0) = \pi^2$ by continuous extension and the derivative of the closed form at $0^+$ is $-4\pi^{3/2}$. These two values give the stated leading terms.

**Table S7:** Gaussian $H^{-2}$ norms from the closed forms, checked by 26 radial quadratures at 44 working digits. The order is $\log_2(\|B_{2\varepsilon}\|_{H^{-2}}/\|B_\varepsilon\|_{H^{-2}})$ using consecutive levels, including the omitted rows.

| $\varepsilon = 2^{-j}$ | Nonzero mean | Zero mean | Order |
|:---:|---:|---:|---:|
| $2^{-1}$ | 1.88324247 | 1.28193891 | — |
| $2^{-4}$ | 2.93023746 | 0.76846908 | 0.38399767 |
| $2^{-7}$ | 3.11406282 | 0.29192294 | 0.48507830 |
| $2^{-10}$ | 3.13813341 | 0.10415107 | 0.49812808 |
| $2^{-13}$ | 3.14115997 | 0.03686481 | 0.49976590 |

The first norm approaches $\pi$ and the second is asymptotic to $\sqrt{2}\,\pi^{3/4}\sqrt{\varepsilon}$. The factor due to the shrinking time support is $\varepsilon^{2/q}$ for the profiles in Section M2.4. At $q = \infty$ it equals one. The two spatial probes illustrate why control of the zero frequency matters in that case. The proof of the cancellation for the compact force is given in Section M2.4.

## S8.1 The transition at Sobolev order $-5/2$

The differential of $\widehat{B}_\varepsilon$ at zero maps $\zeta$ to $i\sqrt{3/2}\,\varepsilon(\zeta \times e_3)$. On any cone separated from the vertical axis its size is comparable to $\varepsilon|\zeta|$. This is the first-moment regime of Lemma M2.2. For this field write $D_s(\varepsilon) = \|B_\varepsilon\|_{H^s}^2$. Angular integration followed by the substitution $x = r^2$ gives the independent representation

$$\begin{aligned}
D_s(\varepsilon) &= 4\pi\varepsilon^2 \int_0^\infty r^4(1+r^2)^s e^{-\varepsilon^2 r^2}\,\mathrm{d}r \\
&= 2\pi\varepsilon^2\Gamma(5/2)\mathrm{U}(5/2, s+7/2, \varepsilon^2).
\end{aligned}$$

Here U denotes Tricomi's function [24]. At $s = -2$ we recover the leading term above. At $s = -3$, dominated convergence gives $D_{-3}(\varepsilon)/\varepsilon^2 \to 4\pi \int_0^\infty r^4(1+r^2)^{-3}\,\mathrm{d}r = 3\pi^2/4$. For the intermediate order set

$$Z(\varepsilon) = \frac{D_{-5/2}(\varepsilon)}{4\pi\varepsilon^2} - \log(1/\varepsilon).$$

In the integral in $x$ put $\phi(x) = x^{3/2}(1+x)^{-5/2} - (1+x)^{-1}$. The function $\phi$ is bounded at zero and is $O(x^{-2})$ at infinity. Dominated convergence therefore gives $\int_0^\infty e^{-\varepsilon^2 x}\phi(x)\,\mathrm{d}x \to \int_0^\infty \phi(x)\,\mathrm{d}x$. With $y = x/(1+x)$ the latter integral becomes

$$\int_0^1 \frac{y^{3/2} - 1}{1 - y}\,\mathrm{d}y = 2\log 2 - 8/3,$$

as follows by putting $y = t^2$ and dividing the polynomials. For $z > 0$ the term added back is $\int_0^\infty e^{-zx}(1+x)^{-1}\,\mathrm{d}x = e^z \int_z^\infty e^{-v}v^{-1}\,\mathrm{d}v = -\log z - \gamma_{\mathrm{E}} + o(1)$ as $z \downarrow 0$, by the expansion of the exponential integral [32]. Taking $z = \varepsilon^2$ and including the factor $1/2$ from the variable change yields

$$Z(\varepsilon) \longrightarrow \log 2 - \frac{4}{3} - \frac{\gamma_{\mathrm{E}}}{2} = -0.928793985224\ldots.$$

Taking square roots gives $\|B_\varepsilon\|_{H^{-5/2}} \sim 2\sqrt{\pi}\,\varepsilon\sqrt{\log(1/\varepsilon)}$. The logarithmic factor in Lemma M2.2 is attained for this Schwartz field. No assertion about a particular first moment of the singular seed is needed.

**Table S8:** Three regimes in the Gaussian first-moment test with $\varepsilon = 2^{-j}$. The limits in the three columns of observables are $2\pi^{3/2}$, $\log 2 - 4/3 - \gamma_{\mathrm{E}}/2$ and $3\pi^2/4$.

| $j$ | $D_{-2}/\varepsilon$ | $Z(\varepsilon)$ | $D_{-3}/\varepsilon^2$ |
| ---: | ---: | ---: | ---: |
| 2 | 5.89284099 | −0.71801040 | 3.59031636 |
| 4 | 9.44871571 | −0.90287530 | 6.14444631 |
| 8 | 11.02167336 | −0.92858736 | 7.31576027 |
| 12 | 11.12942993 | −0.92879276 | 7.39676769 |
| 16 | 11.13620421 | −0.92879398 | 7.40186345 |
| 20 | 11.13662776 | −0.92879399 | 7.40218206 |
| 24 | 11.13665423 | −0.92879399 | 7.40220197 |

For the 21 direct quadratures in Table S8, take $r = e^w$, $L = \log(1/\varepsilon)$ and integrate over $[-30, 0]$, $[0, L]$ and $[L, L+3]$. Before multiplication by $4\pi\varepsilon^2$, the omitted tails satisfy, for $-3 \le s \le -2$,

$$\int_0^{e^{-30}} r^4(1+r^2)^s e^{-\varepsilon^2 r^2}\,\mathrm{d}r \le \frac{e^{-150}}{5}, \qquad \int_{e^3/\varepsilon}^\infty r^4(1+r^2)^s e^{-\varepsilon^2 r^2}\,\mathrm{d}r \le \frac{e^{-e^6}}{2\varepsilon e^3}.$$

The right estimate uses $r^4(1+r^2)^s \le 1$ and the Gaussian tail bound obtained by inserting $\varepsilon r/e^3 \ge 1$ on that interval. At 48 working digits, all relative differences between direct integration and the Tricomi formula for $D_s$ were below $10^{-37}$. These tail estimates control truncation only. The reported discrepancies do not constitute a rigorous bound on roundoff.

## S9 Disjoint smooth pulses

The example in Section M8.3, equations (M8.5)–(M8.6), separates peak growth from growth in the critical velocity norm. We use the cutoff $b$ of Section S7. With $Jx = (-x_2, x_1, 0)$, $\rho = |x|$, $v = 4\rho^2$ and $q = 4(s - 1/2)$ put

$$m = b(q^2)b(v), \qquad W = mJx, \qquad F = (\partial_s - \Delta)W, \qquad H = (W \cdot \nabla)W.$$

Thus $W$ is solenoidal and supported in $\rho \leq 1/2$, $1/4 \leq s \leq 3/4$. For $N$ pulses put $r = 1/N$, $a = N^{-3/5}$. On pulse $j$, $0 \leq j < N$, the variables are $x/r$ and $(t - j/N)/r^2$, and the fields are $W_N = (a/r)W$ and $f_N^* = (a/r^3)(F + aH)$ in these variables. The time supports are disjoint. Thus $W_N$ solves the forced equation from rest with pressure zero and force $f_N^*$. Each pulse contributes a space-time volume factor $r^5$, giving

$$\|W_N\|_5 = N^{-2/5} \|W\|_5, \qquad \|W_N\|_\infty = N^{2/5} \|W\|_\infty, \qquad \|f_N^*\|_p = N^{12/5-4/p} \|F + aH\|_p.$$

The seed speed attains its maximum at $s = 1/2$ on the equator. There it is $\sqrt{v}\, b(v)/2$, whose logarithmic derivative vanishes when $(1 - v)^2 = 2v$. The unique root in $(0, 1)$ is $v = 2 - \sqrt{3}$.

At viscosity one, the calculation in Section S7 gives $F = mLJx$, $H = -m^2(x_1, x_2, 0)$ and

$$L = \frac{4(10 - 16v + 2v^2)}{(1 - v)^4} - \frac{8q}{(1 - q^2)^2}.$$

In particular $F \cdot H = 0$. Angular integration with $\mathrm{d}s = \mathrm{d}q/4$ gives

$$\|F + aH\|_p^p = \frac{\pi}{2} \mathrm{B}(1/2, 1 + p/2) \int_0^{1/2} \int_{-1}^{1} \rho^{p+2} m^p (L^2 + a^2 m^2)^{p/2} \,\mathrm{d}q \,\mathrm{d}\rho.$$

Replacing the last factor by one and setting $p = 5$ gives $\|W\|_5^5$.

**Table S9:** Disjoint pulses. The last column gives the excess $\Delta_N = \|f_N^*\|_{5/3} - \|F\|_{5/3}$ before rounding the two norms. The limiting force norm is approximately $3.960225774900$.

| $N$ | $\|W_N\|_5$ | $\|W_N\|_\infty$ | $\|f_N^*\|_{10/7}$ | $\|f_N^*\|_{5/3}$ | $\Delta_N$ |
| ---: | ---: | ---: | ---: | ---: | ---: |
| 1 | 0.07221418 | 0.17948717 | 3.20381080 | 3.96025131 | $2.55314\,10^{-5}$ |
| 4 | 0.04147615 | 0.31250532 | 1.84009543 | 3.96023061 | $4.83735\,10^{-6}$ |
| 16 | 0.02382179 | 0.54410336 | 1.05685614 | 3.96022669 | $9.16509\,10^{-7}$ |
| 64 | 0.01368203 | 0.94733898 | 0.60700433 | 3.96022595 | $1.73646\,10^{-7}$ |
| 256 | 0.00785826 | 1.64941296 | 0.34863242 | 3.96022581 | $3.28998\,10^{-8}$ |
| 1024 | 0.00451339 | 2.87179477 | 0.20023674 | 3.96022578 | $6.23334\,10^{-9}$ |

**Rate of approach to the critical norm.** Set $p = 5/3$. The scaling exponent $12/5 - 4/p$ vanishes, so $\Delta_N = \|F + aH\|_p - \|F\|_p$. Orthogonality makes $a^2 = N^{-6/5}$ the natural expansion parameter. By concavity of $x^{p/2}$ the difference quotient

$$\frac{(L^2 + a^2 m^2)^{p/2} - |L|^p}{a^2}$$

is nonnegative and bounded for $L \neq 0$ by $(p/2)m^2|L|^{p-2}$, its pointwise limit. For each $\rho < 1/2$, $L$ decreases from $+\infty$ to $-\infty$ with $|\partial_q L| \geq 8$. Thus $\int_{\{|L|<1\}} |L|^{-1/3} \,\mathrm{d}q$ is bounded uniformly in $\rho$ by $\frac{1}{8} \int_{-1}^{1} |y|^{-1/3} \,\mathrm{d}y$. On the remaining set the power is bounded by one. The zero set of $L$ has two-dimensional measure zero by Fubini, and the remaining weight $\rho^{p+2} m^{p+2}$ is bounded. Dominated convergence applies to the integral for the difference quotient. Since $H = 0$ almost everywhere on $\{F = 0\}$, differentiation of the $p$th root at $\|F\|_p^p > 0$ gives

$$\lim_{N \to \infty} N^{6/5} \Delta_N = \frac{1}{2 \|F\|_p^{p-1}} \int_{\{F \neq 0\}} |F|^{p-2} |H|^2 \,\mathrm{d}x \,\mathrm{d}s > 0.$$

The integral is positive because $F$ and $H$ are both nonzero on an open set. For all six rows of Table S9 the unrounded values satisfy $2.55313\,10^{-5} < N^{6/5} \Delta_N < 2.55318\,10^{-5}$.

**Independent quadratures.** The adaptive integration splits the $q$ interval at the zero $c(\rho)$ of $L$. Reducing the relative tolerance from $10^{-9}$ to $10^{-11}$, with absolute tolerance one thousandth as large, changes either force norm by less than $1.42\,10^{-11}$ in relative terms. A separate 512-point Gauss–Legendre rule in each physical variable $\rho$ and $t$ evaluates the derivatives of the scaled cutoff on one pulse. We multiply the resulting integrals by $N$ before taking roots. For the three finite-exponent norms the relative discrepancies from the adaptive results are below $7.21\,10^{-7}$.

To check the subtraction in $\Delta_N$, we also integrate the difference of the two $p$th powers directly. On each side of the zero use $q = c + (\pm 1 - c)u^3$, $0 < u < 1$. For $|L| > am$ we compute the difference of the final factors as

$$|L|^p \operatorname{expm1}\left(\tfrac{p}{2}\log(1 + a^2m^2/L^2)\right),$$

using $\mathrm{log1p}$ for the logarithm. For $|L| \leq am$ we subtract the two factors directly. With $B = \|F\|_p$ and $E = \|F + aH\|_p^p - B^p$ obtained by this integration, we recover

$$\Delta_N = B \operatorname{expm1}\left(\frac{1}{p}\operatorname{log1p}(E/B^p)\right).$$

The radial subdivision has endpoints $0, 0.39, 0.41, 0.42, 0.44, 0.5$ to resolve the sign change of $c(\rho)$ at $4\rho^2 = 4 - \sqrt{11}$. With 160 Gauss–Legendre nodes per subinterval and in $u$, the relative discrepancies from the differences of adaptive norms are below $4.54\,10^{-8}$. Every train ends before time one. Thus the growth of $\|W_N\|_\infty$ occurs along a family of smooth solutions with $\|W_N\|_5 \to 0$, even as the critical force norm tends to a strictly positive limit.